\documentclass[11pt]{amsart}
\usepackage{amsmath,amssymb,amsthm}
\usepackage[margin=0.8in]{geometry}
\usepackage{booktabs}
\usepackage{graphicx}
\usepackage{tikz}

\newtheorem{theorem}{Theorem}[section]
\newtheorem{lemma}[theorem]{Lemma}
\newtheorem{proposition}[theorem]{Proposition}
\newtheorem{corollary}[theorem]{Corollary}
\newtheorem{conjecture}[theorem]{Conjecture}
\newtheorem{question}[theorem]{Question}
\newtheorem{citedtheorem}{Theorem}

\theoremstyle{definition}
\newtheorem{definition}[theorem]{Definition}
\theoremstyle{remark}
\newtheorem{remark}[theorem]{Remark}

\DeclareMathOperator{\supp}{supp}
\DeclareMathOperator{\sgn}{sgn}
\DeclareMathOperator{\Area}{Area}
\DeclareMathOperator{\conv}{conv}
\DeclareMathOperator{\Log}{Log}
\DeclareMathOperator{\Arg}{Arg}

\DeclareMathOperator{\var}{var}
\DeclareMathOperator{\Real}{Re}

\title{Harnack polynomials and Descartes' rule of signs}
\author{Mounir Nisse}
\address{Department of Mathematics, Xiamen University Malaysia, Jalan Sunsuria, Bandar Sunsuria, 43900 Sepang, Selangor, Malaysia}
\email{mounir.nisse@gmail.com, mounir.nisse@xmu.edu.my}
\date{December 4,  2026}



 \thanks{This research is supported in part by Xiamen University Malaysia Research Fund (Grant no. XMUMRF/2025-C15/IMAT/0035).}

\begin{document}
\sloppy

\begin{abstract}
A real polynomial in one variable whose roots are real and of one sign has full support and alternating or constant signs, the equality case of Descartes' rule of signs. We prove a two variable counterpart: if the real zero locus of a real polynomial $f$ with Newton polygon $\Delta$ is a non singular Harnack curve, then $\supp(f)=\Delta\cap\mathbb{Z}^2$ and $\sgn(a_\alpha)=s\chi(\alpha)(-1)^{\alpha_1\alpha_2}$ for a sign $s$ and a character $\chi$. For Harnack curves with isolated real double points the sign rule holds at every non zero coefficient, and the support is full for the triangles $d\Sigma$, for all polygons of lattice width at most three, and in lattice width four outside one configuration. For non singular curves the theorem follows from the realization of Harnack curves by dimer models, the sign formula of Kenyon, Okounkov and Sheffield, and a theorem of Ibeas Mart\'in according to which every lattice point of the Newton polygon of a doubly periodic bipartite graph is the height change of a perfect matching, for which we give a short new proof. Without dimers we prove the theorem in lattice width two, and the support statement and the reality of the line polynomials in lattice width at most four, and we prove a two dimensional Rolle principle for the faces orthogonal to a direction of lattice width two, and of lattice width three under a unimodularity assumption. We show that the signs can be read over the holes of the amoeba, and we characterize the coefficients of Harnack polynomials, in the spirit of the theorem of Aissen, Schoenberg, Whitney and Edrei, for polygons of lattice width one, for polygons with one interior lattice point and for polygons of lattice width two.
\end{abstract}

\maketitle

\section{Introduction}\label{sec:intro}

Descartes' rule of signs bounds the number of positive roots of a real polynomial $p(t)=\sum_{k=0}^dc_kt^k$ by the number of sign changes in the sequence of its non zero coefficients. Its extreme case is rigid: if $p$ has degree $d$, $c_0\neq0$, and $d$ positive roots counted with multiplicity, then no coefficient vanishes and the signs alternate, $\sgn(c_k)=\sgn(c_0)(-1)^k$; more generally, if all the roots of $p$ are real and of one sign $\eta$, then $\supp(p)=\{0,\dots,d\}$ and $\sgn(c_k)=\sgn(c_0)(-\eta)^k$. This statement has three classical proofs: by counting sign changes against roots, by Vieta's formulas, which write $c_k$ as $\pm c_d$ times an elementary symmetric function of positive numbers, and by an induction through the operator $t\frac{d}{dt}$, which preserves the hypothesis by Rolle's theorem and kills the constant coefficient. By the theorem of Aissen, Schoenberg, Whitney and Edrei \cite{ASW,Ed}, the polynomials with only negative roots are moreover characterized by the total nonnegativity of the Toeplitz matrix of their coefficients.

Multivariate generalizations of Descartes' inequality are delicate: the conjecture of Itenberg and Roy \cite{IR} on the number of positive solutions of a polynomial system was disproved by Li and Wang \cite{LW}, and the known positive results concern special supports, such as circuits \cite{BD,BDF}, or the complement of a hypersurface in the positive orthant \cite{FT}. The purpose of this paper is to prove a two variable counterpart of the extreme case, for plane curves whose real part is as large and as well placed as possible, the Harnack curves, and to examine the analogy with the one variable theory in detail, at the level of the statements, of the proofs and of the characterization of the coefficients.

Let $f(z)=\sum_\alpha a_\alpha z^\alpha$ be a reduced real polynomial in two variables with two dimensional Newton polygon $\Delta$, $V$ its zero set in $(\mathbb{C}^*)^2$ and $\mathbb{R}V$ its real part. By Harnack's inequality \cite{Har}, the closure of $\mathbb{R}V$ in the real toric surface of $\Delta$ has at most $g+1$ connected components, $g$ being the number of interior lattice points of $\Delta$. Harnack curves, in the sense of Mikhalkin \cite{Mik}, extended by Mikhalkin and Rullg\aa rd \cite{MR} to curves with ordinary real isolated double points, are those which have $g+1$ components and meet the toric divisors in the maximal and cyclically ordered way (Definition \ref{def:harnack}). They are the two variable counterpart of polynomials with only real roots of one sign: their amoebas have the maximal area $\pi^2\Area(\Delta)$ and the logarithmic map is at most two to one on them \cite{MR}, their logarithmic Gauss map is totally real \cite{Mik}, and along each edge of $\Delta$ the edge polynomial has only real roots of one sign. Our main result is Theorem \ref{thm:main}: \emph{if $\mathbb{R}V$ is a non singular Harnack curve, then $\supp(f)=\Delta\cap\mathbb{Z}^2$ and $\sgn(a_\alpha)=s\chi(\alpha)(-1)^{\alpha_1\alpha_2}$ for a sign $s$ and a homomorphism $\chi:\mathbb{Z}^2\to\{1,-1\}$;} if $\mathbb{R}V$ is a Harnack curve with ordinary real isolated double points, the sign rule holds at every lattice point of the support, and the support is full for the triangles $d\Sigma$, for all polygons of lattice width at most three, and in lattice width four outside one configuration.

Thus the maximal real topology forces the absence of gaps in the support and a rigid pattern of signs, which is the pattern of Viro's patchworking construction of Harnack curves, up to the reflections $z_j\mapsto-z_j$. The one variable alternation $(-1)^k$ becomes the pattern $(-1)^{\alpha_1\alpha_2}$, which is characterized by the rule that the product of the signs at the four vertices of every lattice parallelogram of area one is $-1$. Restricted to a lattice line, the pattern is constant or alternating, so by Descartes' rule the real roots of every line polynomial of a Harnack polynomial have one sign (Corollary \ref{cor:linesigns}); on the edges of $\Delta$ this is the one variable extreme case itself, applied to the edge polynomials. The statement of Theorem \ref{thm:main} was announced by Nisse in connection with the geometry of coamoebas \cite{N1,N2}; we are not aware of a statement of it in the literature. For non singular curves it is a short consequence of known results: the sign part follows from the realization theorems and the sign formula of Kenyon, Okounkov and Sheffield, once one knows that the realization holds up to a real rescaling and a constant factor (Lemma \ref{lem:proportional}), and the support part follows in addition from a theorem of Ibeas Mart\'in \cite[Theorem 10]{IM} (Lemma \ref{lem:latticepoints}). We give the details because the theorem is the starting point of the rest of the paper, and because its analogy with the equality case of Descartes' rule does not seem to have been noticed.

Each of the three one variable proofs has a two variable counterpart, and the paper is organized around them. The proof for all polygons, given in Sections \ref{sec:boundary} to \ref{sec:proof}, follows the second route, Vieta's formulas, in the form provided by dimer models: by Kenyon, Okounkov and Sheffield \cite{KOS}, the characteristic polynomial of a doubly periodic bipartite graph with positive edge weights defines a Harnack curve, and its coefficient at a lattice point $\eta$ is, up to a global sign and a character, $(-1)^{\eta_1\eta_2}$ times the sum of the weights of the perfect matchings of height change $\eta$; by Kenyon and Okounkov \cite{KO} for triangles, and by Boutillier, Cimasoni and de Tili\`ere \cite{BCdT} building on Goncharov and Kenyon \cite{GK} in general, every non singular Harnack curve arises in this way, and for the triangles $d\Sigma$ also every Harnack curve with isolated real double points \cite{KO}. The sums of weights of perfect matchings play the role of the elementary symmetric functions, and the ingredient needed to conclude is that no lattice point of the Newton polygon is missed: every lattice point of the Newton polygon of a doubly periodic bipartite graph is the height change of a perfect matching (Lemma \ref{lem:latticepoints}), the counterpart of the fact that every size between $0$ and $d$ is the size of a subset of $\{1,\dots,d\}$. This is a theorem of Ibeas Mart\'in \cite[Theorem 10]{IM}, who proves it for all doubly periodic bipartite graphs, by a reduction to circulant digraphs. We give a short alternative proof, by turning a fractional perfect matching with integral height change into a quasi periodic height function and using the integrality of the solutions of systems of difference constraints. Related statements are: Kenyon, Okounkov and Sheffield show that every point of the Newton polygon is the slope of an ergodic Gibbs measure \cite{KOS}, and in the literature on brane tilings it is used, and proved for the dimer models considered there, that the lattice points of the toric diagram are the slopes of perfect matchings of the fundamental domain \cite{HK,G}.

The first route, counting sign changes against roots, corresponds to a counting of the gaps between the real roots of the fibres over a real axis against the ovals of the curve. Sections \ref{sec:coamoeba} to \ref{sec:width2general} develop it, after a study of the logarithmic and argument maps of a Harnack curve in which we prove that the support of a Harnack polynomial is primitive (Theorem \ref{thm:C}), that the real converse of the theorem of Mikhalkin and Rullg\aa rd holds (Corollary \ref{cor:realconverse}), and that the coincidences of moduli between consecutive roots of the fibres alternate between the two real half lines (Theorem \ref{thm:alternation}). This gives a proof of Theorem \ref{thm:main} for polygons of lattice width two which does not use dimer models (Theorems \ref{thm:D}, \ref{thm:width2signs}, and Theorem \ref{thm:steep} with $h=2$), the determination of the sign of the middle row by an isotopy invariant (Theorem \ref{thm:middlesign}), and, in Sections \ref{sec:lines}, \ref{sec:steep} and \ref{sec:limits}, the reality of the roots of all the line polynomials in every direction of lattice width at most four (Theorems \ref{thm:steep} and \ref{thm:width4all}), in particular for all plane curves of degree at most four, without dimer models (Remark \ref{rem:width4dimers}); the support statement is proved in this way, for non singular curves and for curves with isolated double points, in lattice width at most three and in lattice width four outside one configuration involving isolated double points, and this gives the support part of Theorem \ref{thm:main} for curves with isolated double points; the density of Harnack polynomials with simple edge roots, needed there, is proved by the adjunction formula (Lemma \ref{lem:density}); the method stops beyond, where a one variable sign lemma fails (Remark \ref{rem:h5}), and in Section \ref{sec:alldirections} we formulate the line conjecture in every direction and reduce it to a sign change property (Remark \ref{thm:conditional}). The third route, the induction through $t\frac{d}{dt}$, corresponds to a two dimensional Rolle principle (Conjecture \ref{conj:rolle}), asserting that the operators $R_Ef=\sum_\alpha(\langle n,\alpha\rangle-c)a_\alpha z^\alpha$ attached to the edges of $\Delta$ preserve the Harnack property; it implies the support statement by an induction on the number of lattice points (Remark \ref{thm:F}), and we prove it for the faces orthogonal to a direction of lattice width two (Theorem \ref{thm:rollewidth2}) and of lattice width three with unimodular height when the two intermediate lattice lines contain at least three lattice points (Theorems \ref{thm:derivative3} and \ref{thm:derivative3all}). The closedness of the Harnack property under limits with a fixed Newton polygon (Lemma \ref{lem:closed}), proved in Section \ref{sec:limits} from the real converse of the theorem of Mikhalkin and Rullg\aa rd, is used repeatedly.

In Section \ref{sec:reading} we prove that the signs of a Harnack polynomial can be read on its real curve: for every interior lattice point $\alpha$, the sign of $f$ at the real points over the hole of order $\alpha$ of the amoeba is $\epsilon^\alpha\sgn(a_\alpha)$ (Theorem \ref{thm:readsigns}). The proof combines the main theorem with the connectedness of the space of non singular Harnack curves with a given Newton polygon, due to Kenyon and Okounkov for triangles \cite{KO} and to Olarte in general \cite{O}, see also Cr\'etois and Lang \cite{CL}; as a consequence, the components of the space of non singular Harnack polynomials are exactly the eight sets defined by the sign patterns (Corollary \ref{cor:components}).

Sections \ref{cn:sec:param} to \ref{cn:sec:stops} examine the analogy with the theorem of Aissen, Schoenberg, Whitney and Edrei, recalled in Section \ref{cn:sec:descartes}. Its parametric side extends to all polygons: Harnack polynomials are, up to symmetries, the signed partition functions of perfect matchings with positive weights (Theorem \ref{cn:thm:param}, a reformulation of the realization theorems and of the sign formula). Its coefficient side extends literally to polygons of lattice width one, where the two rows must be P\'olya frequency sequences (Theorem \ref{thm:width1}). For polygons with interior lattice points no condition along lattice lines suffices (Theorem \ref{thm:circuit}). For polygons with exactly one interior lattice point we prove a complete characterization (Theorem \ref{cn:thm:charg1}): after a normalization of the signs, $\mathcal{B}-c$ with positive boundary coefficients is Harnack if and only if its edge rows are P\'olya frequency sequences and $c\geq m(b)=\min_x\sum_\beta b_\beta e^{\langle\beta,x\rangle}$, an inequality of discriminant type; the existence part is proved by a direct gluing argument for a large interior coefficient (Proposition \ref{cn:prop:large}), without appeal to the patchworking theorem. For every polygon of lattice width two with $g\geq1$ interior lattice points we prove the coupled characterization (Theorem \ref{cn:thm:width2pencil}): under the sign rule and the real rootedness of the edge rows with simple roots, a polynomial is a non singular Harnack polynomial if and only if its negativity sets in the two quadrants $\{z_1>0\}$ have $g$ bounded components with regular boundaries, the hole of order $(k,1)$ lying in the quadrant $\{z_1>0,(-1)^{k+1}z_2>0\}$ (Proposition \ref{cn:prop:holes}); for $[0,3]\times[0,2]$ this is a system of coupled inequalities between the interior coefficients and local minima of functions which are not bounded below (Remark \ref{cn:rem:rect}), and on the rectangles $[0,n]\times[0,2]$ the interior coefficients may grow together along rays, which gives Harnack polynomials with arbitrary admissible boundary rows (Theorem \ref{cn:thm:rectlarge}). Section \ref{cn:sec:stops} discusses the limits of the analogy, and Section \ref{sec:conclusion} lists the open questions. Further results on the coamoeba of a Harnack curve, pictures and the numerical experiments mentioned in the text are collected in the supplementary material \cite{Sup}.

 
\vspace{0.4cm}

\noindent{\it Acknowledgements.} The author acknowledges the use of the AI system Claude (Anthropic) for assistance with the numerical experiments, carried out in Python with NumPy and SciPy. The author takes full responsibility for the content of the paper.


\section{Descartes' rule, its equality case and P\'olya frequency sequences}\label{cn:sec:descartes}

For a finite sequence of real numbers $c=(c_0,\dots,c_d)$, let $\var(c)$ be the number of sign changes in the sequence obtained by deleting the zeros. For $p(t)=\sum_{k=0}^dc_kt^k\in\mathbb{R}[t]$ put $\var(p)=\var(c_0,\dots,c_d)$.

\begin{theorem}[Descartes' rule of signs]\label{cn:thm:descartes}
The number of positive roots of $p$, counted with multiplicity, is at most $\var(p)$, and the difference is even.
\end{theorem}

The rule is an inequality valid for every real polynomial. Its equality case, in its extreme form, is the following statement.

\begin{proposition}\label{cn:prop:equality}
Let $p(t)=\sum_{k=0}^dc_kt^k$ be a real polynomial of degree $d\geq1$ with $c_0\neq0$. If all the complex roots of $p$ are real and of one sign $\eta\in\{1,-1\}$, then $c_k\neq0$ and $\sgn(c_k)=\sgn(c_0)(-\eta)^k$ for $0\leq k\leq d$. In particular $\supp(p)=\{0,1,\dots,d\}$, and the signs are determined by $\eta$ and by one of them.
\end{proposition}

\begin{proof}
Write $p=c_d\prod_{i=1}^d(t-\eta\rho_i)$ with $\rho_i>0$. Then the coefficient $c_k$ equals $c_d(-\eta)^{d-k}e_{d-k}(\rho)$, where $e_r$ is the elementary symmetric polynomial of degree $r$. Since $e_r(\rho)$ is a sum of products of positive numbers, it is positive. Hence $c_k\neq0$, $\sgn(c_k)=\sgn(c_d)(-\eta)^{d-k}$, and dividing by the case $k=0$ gives the formula.
\end{proof}

The statement has two other classical proofs. Counting sign changes: if $\eta=1$, Theorem \ref{cn:thm:descartes} gives $\var(p)\geq d$, which forces all the coefficients to be non zero and their signs to alternate. By Rolle's theorem: the operator $D=t\frac{d}{dt}$ preserves the hypothesis, since $Dp=t\,q(t)$ with $q$ of degree $d-1$ having only positive roots, and it kills $c_0$, so an induction on $d$ applies to $q$, the sign of $c_1/c_0$ being that of $p'(0)/p(0)=-\sum_i1/\rho_i<0$. Each of the three proofs has a two variable counterpart (Section \ref{sec:analogy}).

The operator $D$ used in the proof by Rolle's theorem multiplies the coefficient of $t^k$ by $k$, so it kills the coefficient attached to the end point $0$ of the segment $[0,d]$ and multiplies the others by positive numbers; this is the one variable case of the operators $R_Ef=\sum_\alpha(\langle n,\alpha\rangle-c)a_\alpha z^\alpha$ attached to the edges $E$ of a Newton polygon.

\subsection{P\'olya frequency sequences}

A sequence $(c_k)_{k\in\mathbb{Z}}$ of real numbers, finitely many non zero, is a P\'olya frequency sequence if the infinite Toeplitz matrix $(c_{i-j})_{i,j\in\mathbb{Z}}$ is totally nonnegative, that is all its minors are nonnegative.

\begin{theorem}[Aissen, Schoenberg, Whitney \cite{ASW}; Edrei \cite{Ed}]\label{cn:thm:ASW}
Let $p(t)=\sum_{k=0}^dc_kt^k$ with $c_k\geq0$ and $c_0c_d\neq0$. The following are equivalent: all the roots of $p$ are real, hence negative; $(c_k)$ is a P\'olya frequency sequence; there are $\rho_1,\dots,\rho_d>0$ with $c_k=c_d\,e_{d-k}(\rho_1,\dots,\rho_d)$ for all $k$.
\end{theorem}

The equivalence of the first and third statements is Vieta's formula, and the theorem of Aissen, Schoenberg, Whitney and Edrei is the equivalence with the second. Through the lemma of Lindstr\"om and of Gessel and Viennot \cite{Li,GV} the minors of the Toeplitz matrix of $\prod_i(1+\rho_it)$ are counts of non intersecting lattice paths with positive weights, which explains their positivity. For a polynomial whose roots are real and of one sign $\eta$, the same statements apply to $p(-\eta t)$ after multiplication by the sign of $c_0$; we then say that the coefficient sequence of $p$ is a P\'olya frequency sequence after normalization of the signs. In that form the theorem contains the equality case of Descartes' rule: a P\'olya frequency sequence with $c_0c_d\neq0$ has no internal zero. Indeed, if $c_ac_b\neq0$ and $c_k=0$ for $a<k<b$, with $b-a\geq2$, the $2\times2$ minor of the Toeplitz matrix formed by rows $i<i'$ and columns $j<j'=j+1$ with $i-j=a+1$ and $i'-j=b$ has the entries $c_{a+1}$, $c_a$, $c_b$, $c_{b-1}$, and its value $c_{a+1}c_{b-1}-c_ac_b=-c_ac_b$ would be negative.

\section{Toric surfaces, Harnack curves and the main theorem}\label{sec:statement}

For $z=(z_1,z_2)\in(\mathbb{C}^*)^2$ and $\alpha\in\mathbb{Z}^2$ we write $z^\alpha=z_1^{\alpha_1}z_2^{\alpha_2}$. Let $f(z)=\sum_\alpha a_\alpha z^\alpha$ be a Laurent polynomial with real coefficients which is reduced, that is without multiple factors, let $\supp(f)=\{\alpha:a_\alpha\neq0\}$ and $\Delta=\conv(\supp(f))$, assumed two dimensional, let $V=\{z\in(\mathbb{C}^*)^2:f(z)=0\}$ and $\mathbb{R}V=V\cap(\mathbb{R}^*)^2$, and let $g$ be the number of interior lattice points of $\Delta$. Multiplying $f$ by a monomial does not change anything below, so we may translate $\Delta$ at will.

Let $E_1,\dots,E_m$ be the edges of $\Delta$, numbered counterclockwise, $v_j$ the primitive vector of $E_j$ oriented counterclockwise, $n_j$ the primitive inner normal, $\ell_j$ the lattice length, $w_j$ the initial vertex, so that $E_j\cap\mathbb{Z}^2=\{w_j+kv_j:0\leq k\leq\ell_j\}$. Let $X_\Delta$ be the projective toric surface of $\Delta$, $D_j$ its toric divisor attached to $E_j$, $\overline V$ the closure of $V$ in $X_\Delta$, and $\mathbb{R}X_\Delta$, $\mathbb{R}D_j$, $\mathbb{R}\overline V$ the real parts. Choose $u_j\in\mathbb{Z}^2$ with $\langle n_j,u_j\rangle=1$; then $(v_j,u_j)$ is a basis of $\mathbb{Z}^2$, and the affine chart $U_j$ of $X_\Delta$ attached to $E_j$ has coordinates $(\mu_1,\mu_2)=(z^{v_j},z^{u_j})$, $U_j\cong\mathbb{C}^*\times\mathbb{C}$, with $D_j\cap U_j=\{\mu_2=0\}$. In $U_j$ the curve $\overline V$ is defined by $F_j=z^{-w_j}f=\sum_\alpha a_\alpha\mu_1^{k(\alpha)}\mu_2^{\mathrm{ht}(\alpha)}$, where $\alpha-w_j=k(\alpha)v_j+\mathrm{ht}(\alpha)u_j$ and $\mathrm{ht}(\alpha)=\langle n_j,\alpha-w_j\rangle\geq0$, and $F_j(\mu_1,0)=p_j(\mu_1)$ with
$$p_j(t)=\sum_{k=0}^{\ell_j}a_{w_j+kv_j}t^k ,$$
the edge polynomial, of degree $\ell_j$ with $p_j(0)\neq0$ since the vertices of $\Delta$ are in $\supp(f)$. So $\overline V\cap D_j\cap U_j$ consists of the points $(\rho,0)$ with $p_j(\rho)=0$, the intersection multiplicity of $\overline V$ and $D_j$ there being the multiplicity of $\rho$; and $\overline V$ contains no fixed point of $X_\Delta$, since at the fixed point attached to a vertex $w$ the local equation $z^{-w}f$ takes the value $a_w\neq0$. These are standard facts on toric surfaces \cite{Ful}.

\begin{definition}\label{def:harnack}
The real locus $\mathbb{R}V$ is a Harnack curve, possibly with ordinary real isolated double points, if the singular points of $\overline V$ are finitely many points of $\mathbb{R}V$, each an ordinary isolated real double point, near which $f$ is $\pm(x^2+y^2)$ in suitable real analytic coordinates; if $\mathbb{R}\overline V$ has $g+1$ connected components, isolated points counted; if exactly one component $C$ meets $\bigcup_j\mathbb{R}D_j$; and if $C$ contains pairwise disjoint closed arcs $\theta_1,\dots,\theta_m$, met in this cyclic order along $C$, such that $\theta_j\cap\mathbb{R}D_k=\emptyset$ for $k\neq j$ and the intersection multiplicities of $\overline V$ and $D_j$ at the points of $\theta_j\cap\mathbb{R}D_j$ add up to $\ell_j$.
\end{definition}

This is Mikhalkin's definition \cite{Mik} for non singular curves and the definition of Mikhalkin and Rullg\aa rd \cite{MR} in general, which is also the one used by Kenyon and Okounkov \cite{KO} and by Boutillier, Cimasoni and de Tili\`ere \cite{BCdT}. The hypothesis \emph{$\mathbb{R}V$ is isotopic to a Harnack curve} is understood as the statement that $\mathbb{R}V$ satisfies Definition \ref{def:harnack}, isotopies being isotopies of $\mathbb{R}X_\Delta$ through homeomorphisms preserving each $\mathbb{R}D_j$; all the conditions of the definition are invariant under such isotopies, the singular points being determined by the algebraic curve.

\begin{theorem}\label{thm:main}
Assume that $\mathbb{R}V$ satisfies Definition \ref{def:harnack}.
\begin{enumerate}
\item[(i)] If $\overline V$ is non singular, then $\supp(f)=\Delta\cap\mathbb{Z}^2$, and there are a sign $s\in\{1,-1\}$ and a homomorphism $\chi:\mathbb{Z}^2\to\{1,-1\}$ such that
$$\sgn(a_\alpha)=s\,\chi(\alpha)\,(-1)^{\alpha_1\alpha_2}\qquad\text{for every }\alpha\in\Delta\cap\mathbb{Z}^2 .\eqno{(\ast)}$$
\item[(ii)] If $\overline V$ has isolated real double points, there are $s$ and $\chi$ such that $(\ast)$ holds for every $\alpha\in\supp(f)$. Moreover $\supp(f)=\Delta\cap\mathbb{Z}^2$, so that $(\ast)$ holds on $\Delta\cap\mathbb{Z}^2$, in each of the following cases: $\Delta=d\Sigma=\conv\{(0,0),(d,0),(0,d)\}$; $\Delta$ has lattice width at most three in some direction; $\Delta$ has lattice width four in some direction $n$ and every side edge of $\Delta$ with height increment two and lattice length two along $n$, in the sense of Section \ref{sec:steep}, has an edge polynomial with simple roots.
\end{enumerate}
Whenever $\supp(f)=\Delta\cap\mathbb{Z}^2$ and $(\ast)$ holds, in particular in case (i), the product of the signs of the coefficients at the four vertices of any lattice parallelogram of area one contained in $\Delta$ is $-1$; the signs of all the coefficients are determined by the signs at the three vertices of any lattice triangle of area $1/2$ in $\Delta$; after the change of variables $z_j\mapsto\chi(e_j)z_j$ and multiplication by $s$, the sign of $a_\alpha$ is $(-1)^{\alpha_1\alpha_2}$, so that the signs are determined by the sign of any one coefficient up to the reflections $z_j\mapsto-z_j$. Moreover the signs of the boundary coefficients are determined by the isotopy type of $\mathbb{R}V$ and the sign of one of them, and so are the signs of all the coefficients when the vectors $v_1,\dots,v_m$ span $\mathbb{Z}^2$ modulo two, which is the case for every triangle $d\Sigma$.
\end{theorem}

We do not know whether $\supp(f)=\Delta\cap\mathbb{Z}^2$ for every Harnack curve with isolated double points; this would follow from the proof of case (i) if the realization theorem used there (Theorem \ref{thm:realization}) were known for such curves and arbitrary polygons.

\subsection{Plan of the proof and results from the literature}
The support on the boundary and the alternation of the signs along each edge are elementary and proved in Section \ref{sec:boundary}; the global sign pattern, on the boundary as in the interior, is obtained in Section \ref{sec:proof}. For a non singular curve, we write $f$, after a real rescaling of the variables, as the characteristic polynomial of a dimer model with positive weights (Theorem \ref{thm:realization} below); by the sign formula of Kenyon, Okounkov and Sheffield (Theorem \ref{thm:KOS}), all perfect matchings with a given homology class contribute with the same sign, so the support of this polynomial is the set of classes of perfect matchings, and the theorem of Ibeas Mart\'in (Lemma \ref{lem:latticepoints}, for which we give a new proof in Section \ref{sec:lattice}) shows that this set contains all the lattice points of its convex hull. The signs follow from the same formula. For a curve with isolated double points, the sign rule is obtained by approximation by non singular Harnack curves (Lemmas \ref{lem:density} and \ref{lem:closed}), and the support statement from \cite{KO} for $d\Sigma$ and from Theorem \ref{thm:steep} in lattice width at most four; these results of Section \ref{sec:limits} and \ref{sec:steep} do not use Theorem \ref{thm:main}.

The following results of the literature are used without proof, with precise references at the place where they are used. For the proof of Theorem \ref{thm:main}: the sign formula, Theorem \ref{thm:KOS}, which is \cite[Proposition 3.1]{KOS}; the theorem of Ibeas Mart\'in \cite[Theorem 10]{IM} (Lemma \ref{lem:latticepoints}), of which we give a new proof; the realization theorem, Theorem \ref{thm:realization}, which is the main result of \cite{KO} for the triangles $d\Sigma$ and \cite[Theorem 49]{BCdT} for non singular curves and arbitrary polygons, together with \cite[Proposition 31]{BCdT} for the positivity of the edge weights and \cite[Lemma 2.4, Theorems 2.5 and 3.12]{GK} for the zig-zag paths and the existence of minimal graphs with a prescribed Newton polygon, and for the computation of the Newton polygon of their characteristic polynomial; and standard facts on toric surfaces \cite{Ful,CLS}. For the other results: the theorem of Mikhalkin and Rullg\aa rd on the area of Harnack amoebas and its converse \cite{MR}, the description of the amoebas of Harnack curves by Mikhalkin \cite{Mik}, the upper bound of Passare and Rullg\aa rd for the area of amoebas \cite{PR}, the theorem of Forsberg, Passare and Tsikh on the orders of the components of the complement of an amoeba and the convexity of the Ronkin function \cite{FPT}, Viro's patchworking theorem \cite{Viro84,Viro}, Khovanskii's formula for the genus of a curve in a toric surface \cite{Kh}, Harnack's inequality \cite{Har}, Thom's isotopy lemma \cite{Thom}, the description of the space of Harnack curves by Olarte \cite{O}, Brusotti's theorem on the independence of the conditions imposed by nodes \cite{Brus}, and the theorem of Aissen, Schoenberg, Whitney and Edrei \cite{ASW,Ed}. We have checked the statements of these results against the papers, but we do not reproduce their proofs.

\section{The boundary lattice points}\label{sec:boundary}

In this section we use Proposition \ref{cn:prop:equality} for the edge polynomials $p_j$.

\begin{theorem}\label{thm:boundary}
Assume that $\mathbb{R}V$ satisfies Definition \ref{def:harnack}. Then for every $j$ all the roots of $p_j$ are real and of one sign $\epsilon_j$, every lattice point of $E_j$ belongs to $\supp(f)$, and $\sgn(a_{w_j+kv_j})=\sgn(a_{w_j})(-\epsilon_j)^k$ for $0\leq k\leq\ell_j$. The signs $\epsilon_j$ are invariants of the isotopy type of $\mathbb{R}V$, and the signs of all the boundary coefficients are determined by $\epsilon_1,\dots,\epsilon_m$ and by the sign of any one of them.
\end{theorem}

\begin{proof}
The arc $\theta_j$ avoids $\mathbb{R}D_k$ for $k\neq j$, and $X_\Delta\setminus\bigcup_{k\neq j}D_k=U_j$, so $\theta_j\subset\mathbb{R}U_j=\mathbb{R}^*\times\mathbb{R}$. Its points on $D_j$ are points $(\rho,0)$ with $\rho\in\mathbb{R}^*$ a root of $p_j$, the intersection multiplicity there being the multiplicity of $\rho$. These multiplicities add up to $\ell_j=\deg p_j$, the number of roots of $p_j$ in $\mathbb{C}^*$ counted with multiplicity, so every root of $p_j$ is real. The set $\mathbb{R}^*\times\mathbb{R}$ has the two components $\{\mu_1>0\}$ and $\{\mu_1<0\}$, and the connected arc $\theta_j$ lies in one of them, say $\{\epsilon_j\mu_1>0\}$; so all the roots of $p_j$ have the sign $\epsilon_j$. Proposition \ref{cn:prop:equality} applied to $p_j$ gives the statement on the coefficients. An isotopy of $\mathbb{R}X_\Delta$ starting at the identity and preserving each $\mathbb{R}D_k$ fixes the two fixed points $\mathbb{R}D_j\cap\mathbb{R}D_{j\pm1}$, which separate $\mathbb{R}D_j$ into the two halves $\{\mu_1>0\}$ and $\{\mu_1<0\}$, so it preserves each half, and $\epsilon_j$ is an invariant. Finally $\sgn(a_{w_{j+1}})=\sgn(a_{w_j})(-\epsilon_j)^{\ell_j}$, since $w_{j+1}=w_j+\ell_jv_j$, so going along the edges from any boundary lattice point determines all the boundary signs.
\end{proof}

Theorem \ref{thm:boundary} is elementary and is implicitly used in the literature on Harnack curves; we include its proof for completeness. Note that it gives the alternation of the signs along each edge, but not the compatibility between different edges required by the formula of Theorem \ref{thm:main}, which comes from Section \ref{sec:proof}.

\section{Dimer models}\label{sec:dimers}

\subsection{Graphs, matchings and Kasteleyn matrices}
Let $T=\mathbb{R}^2/\mathbb{Z}^2$, $\pi:\mathbb{R}^2\to T$ the projection, and $G$ a finite bipartite graph embedded in $T$ whose faces are open discs, with vertices coloured black and white, each edge joining a white vertex to a black one; we orient each edge from its white end to its black end. A weight is a function $\nu:E(G)\to(0,\infty)$. A perfect matching is a set $M$ of edges such that each vertex lies on exactly one edge of $M$; its weight is $\nu(M)=\prod_{e\in M}\nu(e)$. A fractional perfect matching is a function $x:E(G)\to[0,1]$ with $\sum_{e\ni v}x(e)=1$ at every vertex $v$; indicator functions $1_M$ of perfect matchings are fractional perfect matchings, and fractional perfect matchings form a convex set.

A real $1$-chain is a function $y:E(G)\to\mathbb{R}$, identified with $\sum_ey(e)e$; it is a cycle if at each vertex the sum of the values of $y$ on the incident edges is $0$, all the edges at a white vertex leaving it and all the edges at a black vertex entering it. The difference of two fractional perfect matchings is a cycle.

Fix two oriented closed curves $\gamma_1,\gamma_2$ in $T$, transverse to $G$, avoiding its vertices, whose classes form a basis of $H_1(T;\mathbb{Z})$. For an oriented edge $e$ let $e\cdot\gamma_i\in\mathbb{Z}$ be its algebraic number of crossings with $\gamma_i$, and for a chain $y$ put $y\cdot\gamma_i=\sum_ey(e)\,e\cdot\gamma_i$. For a cycle this is the algebraic intersection number of its homology class with that of $\gamma_i$, so $y\mapsto(y\cdot\gamma_1,y\cdot\gamma_2)$ induces an isomorphism $H_1(T;\mathbb{R})\to\mathbb{R}^2$ which maps $H_1(T;\mathbb{Z})$ onto $\mathbb{Z}^2$, the intersection pairing of $T$ being unimodular. For a fractional perfect matching $x$ put $e(x)=(x\cdot\gamma_1,x\cdot\gamma_2)\in\mathbb{R}^2$, and $e(M)=e(1_M)\in\mathbb{Z}^2$. The map $x\mapsto e(x)$ is affine, in fact linear in $x$. Fixing a perfect matching $M_0$, the height change of $x$ is $h(x)=e(x)-e(M_0)=\bigl((x-1_{M_0})\cdot\gamma_1,(x-1_{M_0})\cdot\gamma_2\bigr)$, the image of the homology class of the cycle $x-1_{M_0}$. Let $S=\{e(M):M\text{ a perfect matching of }G\}\subset\mathbb{Z}^2$.

A Kasteleyn sign is a function $\kappa:E(G)\to\{1,-1\}$ such that, for every face of $G$ with $2k$ edges, the product of the values of $\kappa$ on its edges is $(-1)^{k+1}$. The Kasteleyn matrix $K_{\kappa,\nu}(z,w)$ has rows indexed by the white vertices and columns by the black ones, and its entry at $(v_w,v_b)$ is $\sum_e\kappa(e)\nu(e)z^{e\cdot\gamma_1}w^{e\cdot\gamma_2}$, the sum over the edges joining $v_w$ to $v_b$. The characteristic polynomial is the Laurent polynomial $P_{\kappa,\nu}(z,w)=\det K_{\kappa,\nu}(z,w)$, defined when $G$ has as many white as black vertices, which holds when $G$ has a perfect matching.

Expanding the determinant, $P_{\kappa,\nu}(z,w)=\sum_M\pm\nu(M)z^{e_1(M)}w^{e_2(M)}$, the sum over the perfect matchings, which are the bijections between white and black vertices along edges, the sign of $M$ being the sign of the corresponding permutation times $\prod_{e\in M}\kappa(e)$.

\begin{lemma}[Kasteleyn; see \cite{Ke,CR}]\label{lem:kasteleyn}
If $\kappa$ and $\kappa'$ are two Kasteleyn signs on $G$, there are $\epsilon_0,\epsilon_1,\epsilon_2\in\{1,-1\}$ such that $P_{\kappa',\nu}(z,w)=\epsilon_0P_{\kappa,\nu}(\epsilon_1z,\epsilon_2w)$ for every weight $\nu$.
\end{lemma}

\begin{proof}
This is classical. The function $\kappa\kappa'$ has product $1$ over the edges of every face, so it is a $1$-cocycle with values in $\{1,-1\}$ on the cell structure of $T$ given by $G$; since $H^1(T;\mathbb{Z}/2)$ is generated by the classes of $e\mapsto(-1)^{e\cdot\gamma_1}$ and $e\mapsto(-1)^{e\cdot\gamma_2}$, it is the product of a coboundary $\phi(v_w(e))\phi(v_b(e))$ and of $(-1)^{c_1e\cdot\gamma_1+c_2e\cdot\gamma_2}$. The coboundary multiplies $K_{\kappa,\nu}$ on both sides by diagonal matrices of signs, and the second factor replaces $(z,w)$ by $((-1)^{c_1}z,(-1)^{c_2}w)$; taking determinants gives the claim.
\end{proof}

\begin{citedtheorem}[Kenyon, Okounkov, Sheffield {\cite[Proposition 3.1]{KOS}}]\label{thm:KOS}
For every finite bipartite graph $G$ in $T$ whose faces are discs and which has a perfect matching, there are a Kasteleyn sign $\kappa_0$ and integers $x_0,y_0$, depending only on $G$, $\gamma_1$, $\gamma_2$ and $M_0$, such that for every weight $\nu$
$$P_{\kappa_0,\nu}(z,w)=z^{-x_0}w^{-y_0}\sum_M\nu(M)\,(-1)^{h_1(M)h_2(M)+h_1(M)+h_2(M)}\,z^{h_1(M)}w^{h_2(M)} ,$$
where $(h_1(M),h_2(M))=h(M)$ is the height change of $M$.
\end{citedtheorem}

In \cite{KOS} the formula is written with the horizontal and vertical height changes of the matching, defined through the flux of its difference with the reference matching across two curves, $z$ and $w$ being attached to the edges crossing these curves as above. Comparing with the expansion of the determinant shows that $(-x_0,-y_0)=e(M_0)$. If the orientation conventions of \cite{KOS} differ from ours, their height change is obtained from ours by changing the signs of some coordinates, $(h_1,h_2)\mapsto(\pm h_1,\pm h_2)$; since $(-h_1)h_2=-h_1h_2\equiv h_1h_2$ modulo two and $-h_i\equiv h_i$, the sign $(-1)^{h_1h_2+h_1+h_2}$ is unchanged, so the formula holds with our conventions.

\begin{corollary}\label{cor:suppP}
For every Kasteleyn sign $\kappa$ and every weight $\nu$ there are $s'\in\{1,-1\}$, a homomorphism $\chi':\mathbb{Z}^2\to\{1,-1\}$ and $q_*\in\mathbb{Z}^2$ such that the coefficient of $(z,w)^{q_*+\beta}$ in $P_{\kappa,\nu}$ is the product of the sign $s'\chi'(\beta)(-1)^{\beta_1\beta_2}$ and of the sum of the weights $\nu(M)$ of the perfect matchings $M$ with $h(M)=\beta$, for every $\beta\in\mathbb{Z}^2$. In particular $\supp(P_{\kappa,\nu})=q_*+h(\text{perfect matchings})$ and its Newton polygon is $q_*+\conv\{h(M)\}$; the latter statement is also in \cite[Section 3.1.4]{KOS}.
\end{corollary}

\begin{proof}
By Theorem \ref{thm:KOS} the coefficient of $(z,w)^{(-x_0,-y_0)+\beta}$ in $P_{\kappa_0,\nu}$ is $(-1)^{\beta_1\beta_2+\beta_1+\beta_2}$ times the sum of the weights of the matchings of height change $\beta$. By Lemma \ref{lem:kasteleyn}, $P_{\kappa,\nu}(z,w)=\epsilon_0P_{\kappa_0,\nu}(\epsilon_1z,\epsilon_2w)$, which multiplies the coefficient of $(z,w)^\mu$ by $\epsilon_0\epsilon_1^{\mu_1}\epsilon_2^{\mu_2}$. With $\mu=(-x_0,-y_0)+\beta$ this is $s'\chi'(\beta)(-1)^{\beta_1\beta_2}$ with $s'=\epsilon_0\epsilon_1^{-x_0}\epsilon_2^{-y_0}$ and $\chi'(\beta)=(-\epsilon_1)^{\beta_1}(-\epsilon_2)^{\beta_2}$, and $q_*=(-x_0,-y_0)$. All the weights being positive, the sum vanishes exactly when there is no matching of height change $\beta$.
\end{proof}

\section{Every lattice point is a height change}\label{sec:lattice}

Let $\mathcal{H}=\{h(M):M\text{ a perfect matching of }G\}$, a translate of $S$. The following lemma is a theorem of Ibeas Mart\'in \cite[Theorem 10]{IM}, who proves it for all doubly periodic bipartite graphs with a perfect matching, not necessarily connected nor cellularly embedded, by means of transition graphs, a reduction by a homeomorphism of the torus to a model graph, and circulant digraphs. We give a short alternative proof for the graphs considered here, based on height functions and on the integrality of the solutions of systems of difference constraints.

\begin{lemma}[Ibeas Mart\'in {\cite[Theorem 10]{IM}}]\label{lem:latticepoints}
The set $\mathcal{H}$ of height changes of perfect matchings of $G$ is the set of all lattice points of its convex hull: $\mathcal{H}=\conv(\mathcal{H})\cap\mathbb{Z}^2$. Consequently $S=\conv(S)\cap\mathbb{Z}^2$.
\end{lemma}

\begin{proof}
Let $\beta\in\conv(\mathcal{H})\cap\mathbb{Z}^2$. Write $\beta=\sum_k\lambda_kh(M_k)$ with $\lambda_k\geq0$, $\sum_k\lambda_k=1$ and perfect matchings $M_k$; the function $x=\sum_k\lambda_k1_{M_k}$ is a fractional perfect matching, and $h(x)=\beta$ because $h$ is affine. We construct a perfect matching $M$ with $h(M)=\beta$; the statement for $S$ follows since $S=\mathcal{H}+e(M_0)$.

Let $\hat G=\pi^{-1}(G)$, a planar bipartite graph invariant under the translations by $\mathbb{Z}^2$, whose faces are discs mapped homeomorphically onto the faces of $G$. Every edge $\hat e$ of $\hat G$, oriented from white to black, has a face $L(\hat e)$ on its left and a face $R(\hat e)$ on its right. The function $y=x-1_{M_0}$ is a real cycle of $G$; let $\hat y$ be its lift to $\hat G$. For a path $\delta$ in the plane, transverse to $\hat G$ and avoiding its vertices, from a point of a face $F$ to a point of a face $F'$, put $\Phi(\delta)=\sum\pm\hat y(\hat e)$, the sum over the crossings of $\delta$ with edges $\hat e$, with the sign $+$ when $\delta$ crosses $\hat e$ from $L(\hat e)$ to $R(\hat e)$ and $-$ otherwise. If $\delta$ is closed, the algebraic number of crossings of $\delta$ with an edge $\hat e$, counted positively from $L(\hat e)$ to $R(\hat e)$, is $\pm\bigl(\mathrm{wind}(\delta,v_w)-\mathrm{wind}(\delta,v_b)\bigr)$, where $v_w$ and $v_b$ are the white and black ends of $\hat e$ and the sign depends only on the orientation conventions; hence $\Phi(\delta)=\pm\sum_v\mathrm{wind}(\delta,v)\,\mathrm{div}\,\hat y(v)$, where $\mathrm{div}\,\hat y(v)$ is the sum of $\hat y$ over the edges at $v$, with the sign $+$ at white vertices and $-$ at black ones. It vanishes because $\hat y$ is a cycle (the sum is finite, $\delta$ being compact). Hence $\Phi(\delta)$ depends only on the faces $F$ and $F'$, and fixing a face $F_*$ we obtain a function $\psi(F)=\Phi(\delta)$ for any $\delta$ from $F_*$ to $F$, which satisfies $\psi(R(\hat e))-\psi(L(\hat e))=\hat y(\hat e)\in[-1_{M_0}(e),1-1_{M_0}(e)]$ for every edge $\hat e$ of $\hat G$ over the edge $e$ of $G$, since $0\leq x(e)\leq1$.

For $\lambda\in\mathbb{Z}^2$ and a face $F$, a path $\delta$ from $F$ to $F+\lambda$ projects to a closed curve in $T$ of homology class $\bar\lambda$, the class of the image of a segment from $0$ to $\lambda$, and $\psi(F+\lambda)-\psi(F)=\Phi(\delta)$ is, up to a sign fixed by the conventions, the algebraic intersection number of the class of $y$ with $\bar\lambda$. It does not depend on $F$, it is a linear function $\varpi(\lambda)$ of $\lambda$, and it depends only on the homology class of $y$, which is determined by $h(x)=\beta$ through the isomorphism above. Since $\beta$ is integral, the class of $y$ is integral, and $\varpi$ takes integral values, the intersection pairing of $H_1(T;\mathbb{Z})$ being integral.

We now look for an integral function $\psi'$ on the faces of $\hat G$ with the same properties: $\psi'(F+\lambda)=\psi'(F)+\varpi(\lambda)$ for all $F$ and $\lambda$, and $\psi'(R(\hat e))-\psi'(L(\hat e))\in[-1_{M_0}(e),1-1_{M_0}(e)]$ for every edge. For every face $F$ of $G$ choose a lift $\hat F$, so that the faces of $\hat G$ are the $\hat F+\lambda$, $\lambda\in\mathbb{Z}^2$, each once. For every edge $e$ of $G$, with left face $L$ and right face $R$ in $G$, choose the lift $\hat e$ with $L(\hat e)=\hat L$; then $R(\hat e)=\hat R+\mu_e$ for a unique $\mu_e\in\mathbb{Z}^2$. A function of the form $\psi'(\hat F+\lambda)=u(F)+\varpi(\lambda)$, where $u$ is a function on the faces of $G$, satisfies the periodicity condition, and since the translates of $\hat e$ give the same difference, it satisfies the edge conditions if and only if $-1_{M_0}(e)\leq u(R)-u(L)+\varpi(\mu_e)\leq1-1_{M_0}(e)$ for every edge $e$ of $G$. This is a finite system of difference constraints $u(j)-u(i)\leq c_{ij}$ with integral right hand sides, because $\varpi$ is integral. It has the real solution $u(F)=\psi(\hat F)$. Consider the directed graph whose nodes are the faces of $G$, with an arc from $i$ to $j$ of weight $c_{ij}$ for each constraint; adding the constraints along a directed cycle shows, with the real solution, that every directed cycle has non negative total weight. Add a node $o$ with arcs of weight $0$ from $o$ to every face, and let $d(i)$ be the smallest weight of a directed path from $o$ to $i$; it is finite since there is no cycle of negative weight, it is an integer since the weights are integers, and $d(j)\leq d(i)+c_{ij}$ for every arc. So $u=d$ is an integral solution, and $\psi'$ exists.

Put $x'(e)=1_{M_0}(e)+\psi'(R(\hat e))-\psi'(L(\hat e))$ for any lift $\hat e$ of $e$; this does not depend on the lift by the periodicity of $\psi'$, and since it is an integer in $[0,1]$, it is $0$ or $1$. Around a vertex $\hat v$ of $\hat G$, the faces and the edges at $\hat v$ alternate in the cyclic order, and the sum of the jumps of $\psi'$ along a small loop around $\hat v$ is zero. If $\hat v$ is white, its edges leave it, and the counterclockwise loop crosses each of them from its right side to its left side, so that $\sum_{\hat e\ni\hat v}\bigl(x'(e)-1_{M_0}(e)\bigr)=0$; since $M_0$ is a perfect matching, $\sum_{e\ni v}x'(e)=1$. If $\hat v$ is black the same holds with the opposite orientation. Hence $x'=1_M$ for a perfect matching $M$. Finally $1_M-1_{M_0}$ has the jump function $\psi'$, whose increments $\psi'(F+\lambda)-\psi'(F)=\varpi(\lambda)$ are those of $\psi$; therefore its algebraic intersection numbers with all integral classes coincide with those of $y$, in particular with the classes of $\gamma_1$ and $\gamma_2$, and $h(M)=h(x)=\beta$.
\end{proof}

\section{Realization of Harnack curves}\label{sec:realization}

\begin{citedtheorem}[Kenyon, Okounkov \cite{KO}; Boutillier, Cimasoni, de Tili\`ere \cite{BCdT}; Goncharov, Kenyon \cite{GK}]\label{thm:realization}
Let $f$ be a real polynomial with Newton polygon $\Delta$ such that $\mathbb{R}V$ satisfies Definition \ref{def:harnack}, and assume that $\overline V$ is non singular, or that $\Delta=d\Sigma$. Then there are a finite bipartite graph $G$ in $T$ whose faces are discs, a weight $\nu$ with positive values, a Kasteleyn sign $\kappa$ and $(a,b)\in(\mathbb{R}^*)^2$ such that the Newton polygon of $P_{\kappa,\nu}$ is a translate of $\Delta$ and $P_{\kappa,\nu}$ and $f^{a,b}(z,w)=f(az,bw)$ have the same zero set in $(\mathbb{C}^*)^2$.
\end{citedtheorem}

The graph $G$ provided by \cite[Theorem 49]{BCdT} is minimal in the sense of Goncharov and Kenyon \cite[Definition 2.1]{GK}, its zig-zag paths having no self intersection in the universal cover and forming no parallel bigon; this is used in Theorem \ref{cn:thm:param}.

For $\Delta=d\Sigma$ this is the main theorem of \cite{KO}: every Harnack curve of degree $d$, isolated real points being treated as degenerate ovals, is, modulo the action of $(\mathbb{R}^*)^2$ by rescaling of the coordinates, the spectral curve of the hexagonal lattice with a $d\times d$ fundamental domain and positive weights, whose characteristic polynomial has Newton polygon $d\Sigma$. For an arbitrary polygon, \cite[Theorem 49]{BCdT} realizes every non singular Harnack curve endowed with a standard divisor as the spectral curve of Fock's weights on a minimal graph whose zig-zag paths have the homology classes given by the primitive vectors of the edges of $\Delta$, with multiplicities the lattice lengths; such a graph exists by \cite[Theorem 2.5]{GK}, its zig-zag paths having the classes of the primitive edge vectors by \cite[Lemma 2.4]{GK}, the resulting operator is a Kasteleyn operator with positive edge weights by \cite[Proposition 31]{BCdT} (see also \cite[Proposition 2]{BCdT} for the conditions under which Fock's operator defines a dimer model), and the Newton polygon of the characteristic polynomial of a minimal graph is the polygon determined by its zig-zag paths, here $\Delta$ up to translation, by \cite[Theorem 3.12]{GK}. Every non singular Harnack curve has a standard divisor, obtained by choosing one point on each oval, so the hypothesis on the divisor is no restriction. The proof of \cite[Theorem 49]{BCdT} uses that the curve, being Harnack, is an M-curve of genus $g$, and constructs Fock's weights from it; we use this theorem only for non singular curves. For the triangles $d\Sigma$, the theorem of \cite{KO} includes the Harnack curves with isolated real double points, treated as degenerate ovals. We do not know a reference for the realization by positive weights of Harnack curves with isolated double points for arbitrary polygons, and we do not use it.

\begin{lemma}\label{lem:proportional}
In Theorem \ref{thm:realization}, $P_{\kappa,\nu}=\lambda_*(z,w)^mf^{a,b}$ for some $\lambda_*\in\mathbb{R}^*$ and $m\in\mathbb{Z}^2$.
\end{lemma}

\begin{proof}
The ring of Laurent polynomials is factorial and its units are the non zero multiples of monomials. Write $f^{a,b}=\prod_if_i$ with pairwise non associated irreducible factors, none of them a unit; there is no repeated factor because $f$, hence $f^{a,b}$, is reduced. Every irreducible factor $q$ of $P_{\kappa,\nu}$ vanishes on an irreducible component of $\{P_{\kappa,\nu}=0\}=\{f^{a,b}=0\}$, which is the zero set of some $f_i$, so $q$ is associated with $f_i$ by the Nullstellensatz; and every $f_i$ divides $P_{\kappa,\nu}$ for the same reason. Hence $P_{\kappa,\nu}=\lambda_*(z,w)^m\prod_if_i^{k_i}$ with $k_i\geq1$ and $\lambda_*$ a non zero constant. Newton polygons of products are Minkowski sums, so the Newton polygon of $P_{\kappa,\nu}$ is the translate by $m$ of $\Delta^{a,b}+\sum_i(k_i-1)\Delta_i$, where $\Delta^{a,b}=\Delta$ is the Newton polygon of $f^{a,b}$ and $\Delta_i$ that of $f_i$, which is not a point since $f_i$ is not a unit. If some $k_i\geq2$, this polygon contains a translate of $\Delta+[0,u]$ for a non zero vector $u\in\Delta_i-\Delta_i$, whose area is $\Area(\Delta)+|u|\,w_u(\Delta)>\Area(\Delta)$, where $w_u(\Delta)>0$ is the width of the two dimensional polygon $\Delta$ in the direction orthogonal to $u$; this contradicts the fact that the Newton polygon of $P_{\kappa,\nu}$ is a translate of $\Delta$. So all $k_i=1$. Finally $\lambda_*$ is real because $P_{\kappa,\nu}$ and $f^{a,b}$ have real coefficients.
\end{proof}

\section{Proof of Theorem \ref{thm:main}}\label{sec:proof}

\subsection*{Case (i), and case (ii) for $d\Sigma$} Assume that $\overline V$ is non singular, or that $\Delta=d\Sigma$. Take $G$, $\nu$, $\kappa$ and $(a,b)$ as in Theorem \ref{thm:realization}, and $\lambda_*$, $m$ as in Lemma \ref{lem:proportional}. The coefficient of $(z,w)^{\alpha+m}$ in $P_{\kappa,\nu}$ is $\lambda_*a^{\alpha_1}b^{\alpha_2}a_\alpha$, so $\supp(P_{\kappa,\nu})=m+\supp(f)$. By Corollary \ref{cor:suppP}, $\supp(P_{\kappa,\nu})=q_*+\mathcal{H}$ for some $q_*\in\mathbb{Z}^2$, where $\mathcal{H}$ is the set of height changes of perfect matchings. Hence $\supp(f)=p+\mathcal{H}$ with $p=q_*-m$, and $\Delta=\conv(\supp(f))=p+\conv(\mathcal{H})$. By Lemma \ref{lem:latticepoints}, $\mathcal{H}=\conv(\mathcal{H})\cap\mathbb{Z}^2$, so $\supp(f)=p+(\conv(\mathcal{H})\cap\mathbb{Z}^2)=\Delta\cap\mathbb{Z}^2$, which is the support statement.

For $\alpha\in\Delta\cap\mathbb{Z}^2$ put $\beta=\alpha-p\in\mathcal{H}$. By Corollary \ref{cor:suppP}, the coefficient of $(z,w)^{q_*+\beta}=(z,w)^{\alpha+m}$ in $P_{\kappa,\nu}$ has the sign $s'\chi'(\beta)(-1)^{\beta_1\beta_2}$, so
$$\sgn(a_\alpha)=\sgn(\lambda_*)\,\sgn(a)^{\alpha_1}\sgn(b)^{\alpha_2}\,s'\,\chi'(\alpha-p)\,(-1)^{(\alpha_1-p_1)(\alpha_2-p_2)} .$$
Since $(\alpha_1-p_1)(\alpha_2-p_2)=\alpha_1\alpha_2-p_2\alpha_1-p_1\alpha_2+p_1p_2$, this is $s\,\chi(\alpha)(-1)^{\alpha_1\alpha_2}$, with the sign $s=\sgn(\lambda_*)s'\chi'(-p)(-1)^{p_1p_2}$ and with $\chi(\alpha)=\sgn(a)^{\alpha_1}\sgn(b)^{\alpha_2}\chi'(\alpha)$ times $(-1)^{p_2\alpha_1+p_1\alpha_2}$, a homomorphism $\mathbb{Z}^2\to\{1,-1\}$. This proves the sign formula.

\subsection*{Case (ii): the sign rule} Assume that $\overline V$ has isolated double points. By Lemma \ref{lem:density}, whose proof uses neither dimer models nor Theorem \ref{thm:main}, there are real polynomials $f_n\to f$ with Newton polygon $\Delta$ whose real loci are non singular Harnack curves. By case (i), $\sgn(a^{(n)}_\alpha)=s_n\chi_n(\alpha)(-1)^{\alpha_1\alpha_2}$ for every $\alpha\in\Delta\cap\mathbb{Z}^2$, where $a^{(n)}_\alpha$ are the coefficients of $f_n$. There are eight pairs $(s_n,\chi_n)$, so after passing to a subsequence $(s_n,\chi_n)=(s,\chi)$ does not depend on $n$. For $\alpha\in\supp(f)$, the coefficient $a_\alpha=\lim_na^{(n)}_\alpha$ is non zero, hence has the sign $s\chi(\alpha)(-1)^{\alpha_1\alpha_2}$ of the $a^{(n)}_\alpha$.

\subsection*{Case (ii): the support} If $\Delta=d\Sigma$, the support statement has been proved above. If $\Delta$ has lattice width $h\leq4$ in a direction $n$, with the simplicity assumption when $h=4$, Theorem \ref{thm:steep} gives $\supp(f)=\Delta\cap\mathbb{Z}^2$; its proof, in Sections \ref{sec:slices} to \ref{sec:steep}, uses neither dimer models nor Theorem \ref{thm:main}. When $h\leq1$ all the lattice points of $\Delta$ are boundary points and Theorem \ref{thm:boundary} suffices.

\subsection*{Consequences} Assume now that $\supp(f)=\Delta\cap\mathbb{Z}^2$ and that $(\ast)$ holds. Let $\alpha,\alpha+u,\alpha+v,\alpha+u+v$ be the vertices of a lattice parallelogram of area one in $\Delta$, so $\det(u,v)=\pm1$. In the product of the four signs, $s$ appears four times, $\chi$ contributes $\chi(\alpha)^4\chi(u)^2\chi(v)^2=1$, and with $q(\gamma)=\gamma_1\gamma_2$ the exponent of $-1$ is $q(\alpha)+q(\alpha+u)+q(\alpha+v)+q(\alpha+u+v)$, which is congruent modulo two to $q(\alpha+u+v)-q(\alpha+u)-q(\alpha+v)+q(\alpha)=u_1v_2+u_2v_1\equiv u_1v_2-u_2v_1=\det(u,v)\equiv1$. So the product is $-1$. If $\alpha$, $\alpha+u$, $\alpha+v$ are the vertices of a triangle of area $1/2$, then $\det(u,v)=\pm1$ and $u,v$ generate $\mathbb{Z}^2$; the signs at the three vertices give $s\chi(\alpha)$, $\chi(u)$ and $\chi(v)$, hence $\chi$ on all of $\mathbb{Z}^2$, and $s$; so all the signs are determined. The change of variables $z_j\mapsto\chi(e_j)z_j$, where $e_1,e_2$ is the standard basis, multiplies $a_\alpha$ by $\chi(\alpha)$, and multiplication by $s$ then gives the signs $(-1)^{\alpha_1\alpha_2}$. These changes of variables map Harnack curves to Harnack curves, since $z_j\mapsto-z_j$ extends to a homeomorphism of $\mathbb{R}X_\Delta$ preserving each $\mathbb{R}D_j$ and mapping $\mathbb{R}V$ onto the real locus of the transformed polynomial. So the signs are determined by one of them, up to these reflections.

By Theorem \ref{thm:boundary}, the boundary signs are determined by the isotopy invariants $\epsilon_j$ and by the sign of one boundary coefficient. For consecutive lattice points $\alpha$ and $\alpha+v_j$ of $E_j$ the sign formula gives $\sgn(a_{\alpha+v_j})\sgn(a_\alpha)=\chi(v_j)(-1)^{q(\alpha+v_j)-q(\alpha)}$, so the boundary signs determine the values $\chi(v_j)$, $1\leq j\leq m$, and then $s$. A homomorphism $\chi:\mathbb{Z}^2\to\{1,-1\}$ factors through $\mathbb{Z}^2/2\mathbb{Z}^2$; if the classes of the $v_j$ modulo two span $(\mathbb{Z}/2)^2$, $\chi$ is determined, and so are all the signs. For $d\Sigma$, $(1,0)$ and $(0,1)$ are edge vectors. This completes the proof of Theorem \ref{thm:main}. \qed

\section{Remarks}\label{sec:remarks}

\begin{remark}\label{rem:quadratic}
The function $(-1)^{\alpha_1\alpha_2}$ is the only intrinsic part of the sign rule: under an affine automorphism of $\mathbb{Z}^2$, the form $\alpha_1\alpha_2$ modulo two becomes $\alpha_1\alpha_2$ plus a linear form, so the class of patterns $s\chi(\alpha)(-1)^{\alpha_1\alpha_2}$ does not depend on the coordinates, and Theorem \ref{thm:main} says that the coefficients follow the parallelogram rule and that the support is full. The boundary signs determine $\chi$ on the primitive edge vectors $v_j$; when these do not span $\mathbb{Z}^2$ modulo two, as for the triangle with vertices $(0,0)$, $(2,0)$, $(1,2)$, one bit of $\chi$ is not seen by the boundary. Its determination by the isotopy type is proved in lattice width two in Theorem \ref{thm:middlesign} and Remark \ref{rem:middlesignother}, where an example shows that this bit is in general not determined by the boundary coefficients, and that it is detected by the quadrant containing an oval, in accordance with Theorem \ref{thm:readsigns}; it is open in general.
\end{remark}

\begin{corollary}\label{cor:linesigns}
Assume that $\supp(f)=\Delta\cap\mathbb{Z}^2$ and that the sign formula $(\ast)$ of Theorem \ref{thm:main} holds, as is the case in Theorem \ref{thm:main}(i) and in the cases listed in Theorem \ref{thm:main}(ii). Let $\beta+\mathbb{Z}v$, with $v$ primitive, be a lattice line meeting $\Delta$ in at least two lattice points $\beta+kv$, $k_0\leq k\leq k_1$. Then the coefficients $a_{\beta+kv}$ are all non zero and $\sgn(a_{\beta+kv})=\sgn(a_{\beta+k_0v})\,\theta^{k-k_0}$ with $\theta\in\{1,-1\}$. Consequently all the real roots of the line polynomial $\sum_ka_{\beta+kv}t^{k-k_0}$ have the sign $-\theta$; in particular Conjecture \ref{conj:lines} is reduced to the reality of the roots.
\end{corollary}

\begin{proof}
By Theorem \ref{thm:main}, $\sgn(a_{\beta+kv})=s\chi(\beta)\chi(v)^k(-1)^{q(\beta+kv)}$ and $q(\beta+kv)=q(\beta)+k(\beta_1v_2+\beta_2v_1)+k^2v_1v_2\equiv q(\beta)+k(\beta_1v_2+\beta_2v_1+v_1v_2)$ modulo two, since $k^2\equiv k$. So the sign is a constant times $\theta^k$. By Descartes' rule of signs, a polynomial whose coefficients all have the same sign has no positive root, and one whose coefficients alternate has no negative root.
\end{proof}

\section{The analogy with the one variable equality case}\label{sec:analogy}

Proposition \ref{cn:prop:equality} and Theorem \ref{thm:main} have the same structure: a maximality hypothesis on the real zero set implies that the support is full and that the signs follow a rigid rule, determined by one of them up to the symmetries $t\mapsto-t$ in one variable and $z_j\mapsto-z_j$ in two variables. We make the correspondence precise, term by term; this section contains no new result, but it explains the organization of the rest of the paper.

In one variable the conclusion is $\supp(p)=[0,d]\cap\mathbb{Z}$ and $\sgn(c_{k+1})\sgn(c_k)=-\eta$ for all $k$: the first difference of the sign function is constant. In two variables the conclusion is $\supp(f)=\Delta\cap\mathbb{Z}^2$ and the parallelogram rule: for every $\alpha$ and every pair $u,v$ with $\det(u,v)=\pm1$ such that the four points lie in $\Delta$,
$$\sgn(a_\alpha)\sgn(a_{\alpha+u})\sgn(a_{\alpha+v})\sgn(a_{\alpha+u+v})=-1 .$$
Writing $\sgn(a_\alpha)=(-1)^{\sigma(\alpha)}$ with $\sigma$ valued in $\mathbb{Z}/2$, the one variable rule says that the first difference $\sigma(k+1)-\sigma(k)$ is constant, and the two variable rule says that the mixed second difference $\sigma(\alpha+u+v)-\sigma(\alpha+u)-\sigma(\alpha+v)+\sigma(\alpha)$ equals $1$ on every unimodular parallelogram. The functions $\sigma(\alpha)=\alpha_1\alpha_2+\lambda(\alpha)+\sigma_0$, with $\lambda$ linear modulo two, satisfy this, because the mixed second difference of $\alpha_1\alpha_2$ along $u,v$ is $u_1v_2+u_2v_1\equiv\det(u,v)\equiv1$ and that of an affine function vanishes; Theorem \ref{thm:main} says that the sign function of a Harnack polynomial is one of them. The one variable sign pattern $(-\eta)^k$ is recovered on every lattice line, by Corollary \ref{cor:linesigns}.

So Theorem \ref{thm:main} says exactly that, on every lattice line, the coefficients of a Harnack polynomial look like those of a polynomial in the equality case of Descartes' rule. The missing part of the analogy is the reality of all the roots of the line polynomials, which is the line conjecture; it is proved in Theorem \ref{thm:width4all} for every direction in which $\Delta$ has lattice width at most four, in Theorem \ref{thm:D} for the middle line in lattice width two, and on the edges of $\Delta$, where it is the boundary theorem, it is exactly Proposition \ref{cn:prop:equality} applied to the edge polynomials.

The first proof of Proposition \ref{cn:prop:equality} counts sign changes against roots. Its two variable counterpart counts, in adapted coordinates $f=\sum_jP_j(y_1)y_2^j$, the gaps between consecutive real roots of the fibres over a real half line against the ovals and isolated double points of the curve; the maximality of the number of components forces the line polynomials $P_j$ to have the maximal number of roots of the right sign, hence, by Proposition \ref{cn:prop:equality}, full support and alternating signs on each line. This is carried out in Sections \ref{sec:slices} to \ref{sec:width2general} for lattice width two (Theorems \ref{thm:D}, \ref{thm:width2signs}, and Theorem \ref{thm:steep} with $h=2$) and in Sections \ref{sec:lines}, \ref{sec:steep} and \ref{sec:limits} for the line polynomials in lattice widths three and four (Theorems \ref{thm:steep} and \ref{thm:width4all}); the count fails beyond lattice width four, where a one variable sign lemma is missing (Remark \ref{rem:h5}).

The second proof writes the coefficients by Vieta's formulas as sums of products of positive numbers with an explicit sign. Its two variable counterpart is the dimer proof of Sections \ref{sec:dimers} to \ref{sec:proof}, in which the sums of weights of perfect matchings with a given height change replace the elementary symmetric functions, which are partition functions of subsets of given size; the fact that no coefficient vanishes corresponds, in one variable, to the fact that every size between $0$ and $d$ is the size of a subset, and in two variables to Lemma \ref{lem:latticepoints}. Kenyon and Okounkov compare their parametrization of Harnack curves by positive dimer weights to the classical parametrization of totally positive matrices \cite{KO}, which is the parametric side of Theorem \ref{cn:thm:ASW}.

The third proof is an induction through the operator $D=t\frac{d}{dt}$, which preserves the hypothesis by Rolle's theorem and kills one end coefficient. Its two variable counterpart is the two dimensional Rolle principle of Section \ref{sec:rolle}: the operators $R_E$ should preserve the Harnack property, and Remark \ref{thm:F} shows that this principle implies the support statement of Theorem \ref{thm:main} by an induction on the number of lattice points; the principle is proved for the faces orthogonal to a direction of lattice width two (Theorem \ref{thm:rollewidth2}) and of width three with unimodular height when the two intermediate lattice lines have at least three lattice points (Theorems \ref{thm:derivative3} and \ref{thm:derivative3all}).

\section{Amoebas, coamoebas and a proof without dimers in lattice width two}\label{app:width2}

This section and the next five develop the first route of Section \ref{sec:analogy}, the counting of gaps against ovals. They give a proof of Theorem \ref{thm:main} for polygons of lattice width two, for non singular curves and for curves with isolated real double points, which does not use dimer models, and its extension to the line polynomials in lattice widths three and four, which is also independent of dimer models (Remark \ref{rem:width4dimers}). They use Definition \ref{def:harnack}, the boundary theorem (Theorem \ref{thm:boundary}), the following theorem of Mikhalkin and Rullg\aa rd, and the geometry of the logarithmic and argument maps. We keep the notation of Section \ref{sec:statement}, writing $(u_1,u_2)$ for the coordinates $(\mu_1,\mu_2)$ of the chart $U_j$; $\Gamma=[z_1\partial_1f:z_2\partial_2f]$ is the logarithmic Gauss map and $V_{\rm reg}$ the regular part of $V$. The extension of the method to lattice widths three and four requires a finer analysis of the ends of the gaps between real roots and a one variable sign lemma; it is given in Sections \ref{sec:lines}, \ref{sec:steep} and \ref{sec:limits}. We state here the three theorems which organize the argument; Theorems \ref{thm:C} and \ref{thm:D} are proved in Section \ref{sec:twotoone}.

\begin{theorem}[Mikhalkin \cite{Mik}, Mikhalkin--Rullg\aa rd \cite{MR}]\label{thm:MR}
If $\mathbb{R}V$ satisfies Definition \ref{def:harnack}, then $\Log|_V$ is at most two to one and $\Area(\Log(V))=\pi^2\Area(\Delta)$, where $\Log(z)=(\log|z_1|,\log|z_2|)$. Conversely, if $f$ is a polynomial with two dimensional Newton polygon $\Delta$ and $\Area(\Log(V))=\pi^2\Area(\Delta)$, there are $a\in(\mathbb{C}^*)^2$ and $\lambda\in\mathbb{C}^*$ such that $\lambda f(a_1z_1,a_2z_2)$ has real coefficients and its real locus satisfies Definition \ref{def:harnack}, possibly with isolated double points.
\end{theorem}

For every polynomial with Newton polygon $\Delta$ one has $\Area(\Log(V))\leq\pi^2\Area(\Delta)$, by Passare and Rullg\aa rd \cite{PR}. The converse part of Theorem \ref{thm:MR} is used, through Corollary \ref{cor:realconverse} below, in Lemma \ref{lem:closed}.

\begin{theorem}\label{thm:C}
Under the hypothesis of Theorem \ref{thm:main}, the differences $\alpha-\beta$ with $\alpha,\beta\in\supp(f)$ generate $\mathbb{Z}^2$.
\end{theorem}

\begin{theorem}\label{thm:D}
Assume the hypothesis of Theorem \ref{thm:main} and that $\Delta$ has lattice width two in the direction of a primitive vector $n$, that is $\max_\Delta\langle n,\cdot\rangle-\min_\Delta\langle n,\cdot\rangle=2$. Then the polynomial carried by the middle lattice line $\{\langle n,\cdot\rangle=\min_\Delta\langle n,\cdot\rangle+1\}$ is not zero and all its roots in $\mathbb{C}^*$ are real.
\end{theorem}

\section{The logarithmic and argument maps}\label{sec:coamoeba}

Let $\Arg(z)=(\arg z_1,\arg z_2)\in T=(\mathbb{R}/2\pi\mathbb{Z})^2$, let $co\mathcal{A}=\Arg(V)$ be the coamoeba and $\mathcal{A}=\Log(V)$ the amoeba, with coordinates $x$ on $\mathbb{R}^2$ and $\theta$ on $T$, area forms $\omega_{\mathbb{R}}=dx_1\wedge dx_2$ and $\omega_T=d\theta_1\wedge d\theta_2$. Let $V_{\rm reg}$ be the set of non singular points of $V$ and $\Gamma(z)=[z_1\partial_1f:z_2\partial_2f]$ the logarithmic Gauss map on $V_{\rm reg}$.

\begin{lemma}\label{lem:forms}
On $V_{\rm reg}$ one has $\Log^*\omega_{\mathbb{R}}=\Arg^*\omega_T$; in a local holomorphic coordinate $s=\sigma+i\tau$, with $a=d\log z_1/ds$ and $b=d\log z_2/ds$, both forms equal $\operatorname{Im}(a\bar b)\,d\sigma\wedge d\tau$.
\end{lemma}

\begin{proof}
With $w_k=\log z_k=x_k+i\theta_k$ we have $dw_1=a\,ds$, $dw_2=b\,ds$, $dx_k=\frac12(dw_k+d\bar w_k)$ and $d\theta_k=\frac1{2i}(dw_k-d\bar w_k)$. Expanding, $dx_1\wedge dx_2$ and $d\theta_1\wedge d\theta_2$ are both equal to $\frac14(a\bar b-\bar ab)\,ds\wedge d\bar s$, and $\frac14(a\bar b-\bar ab)\,ds\wedge d\bar s=\operatorname{Im}(a\bar b)\,d\sigma\wedge d\tau$ because $a\bar b-\bar ab=2i\operatorname{Im}(a\bar b)$ and $ds\wedge d\bar s=-2i\,d\sigma\wedge d\tau$.
\end{proof}

\begin{corollary}\label{cor:crit}
The critical points of $\Log|_{V_{\rm reg}}$ and of $\Arg|_{V_{\rm reg}}$ coincide and form $\Gamma^{-1}(\mathbb{RP}^1)$.
\end{corollary}

\begin{proof}
Both critical sets are the zero set of $\operatorname{Im}(a\bar b)$, that is the set where $(a,b)\neq(0,0)$ is proportional to a real vector. Since $z_1\partial_1f\,a+z_2\partial_2f\,b=0$, we have $[a:b]=[-z_2\partial_2f:z_1\partial_1f]$, which is real exactly when $\Gamma(z)$ is real.
\end{proof}

Lemma \ref{lem:forms} and Corollary \ref{cor:crit} are due to Mikhalkin \cite{Mik}; we include the short proofs to fix the notation.

\section{The coamoeba of a Harnack curve}\label{sec:coamoeba-harnack}

In this section $\mathbb{R}V$ satisfies Definition \ref{def:harnack}.

\begin{proposition}[Mikhalkin {\cite{Mik}}]\label{prop:totallyreal}
Every critical point of $\Log|_{V_{\rm reg}}$, equivalently of $\Arg|_{V_{\rm reg}}$, is real; thus $\Gamma^{-1}(\mathbb{RP}^1)\subset\mathbb{R}V$ and $\Arg$ is a local diffeomorphism on $V_{\rm reg}\setminus\mathbb{R}V$.
\end{proposition}

\begin{proof}
Let $p\in V_{\rm reg}\setminus\mathbb{R}V$ be critical. Take a coordinate $s$ centred at $p$ on a disc $D$ with $z$ injective on $D$ and $z(D)\cap\overline{z(D)}=\emptyset$, and, exchanging coordinates if needed, $a\neq0$ on $D$. With $\lambda=b/a$ we get $\operatorname{Im}(a\bar b)=-|a|^2\operatorname{Im}\lambda$, so the Jacobian $J$ of $F=\Log\circ z$ has the sign of $-\operatorname{Im}\lambda$, and $\operatorname{Im}\lambda(0)=0$. If $\operatorname{Im}\lambda$ vanished near $0$, $\lambda$ would be a real constant $c$ on the component $V'$ of $V$ through $p$, so $\log|z_2|-c\log|z_1|$ would be constant on $V'$ and $\Log$ would map the surface $V'_{\rm reg}$ into a line, with infinite fibres, contradicting Theorem \ref{thm:MR}. Hence the harmonic function $\operatorname{Im}\lambda$ takes both signs near $0$, and so does $J$. If $F$ were injective on a disc $D'\subset D$ around $0$, it would be a homeomorphism onto an open set by invariance of domain, with constant local degree $\pm1$; but the local degree is $1$ where $J>0$ and $-1$ where $J<0$. So there are $s_1\neq s_2$ with $F(s_1)=F(s_2)$, and the four distinct points $z(s_1)$, $z(s_2)$, $\overline{z(s_1)}$, $\overline{z(s_2)}$ of $V$ have the same image under $\Log$, a contradiction. The rest follows from Corollary \ref{cor:crit}.
\end{proof}

The reality of the logarithmic Gauss map of a non singular Harnack curve is due to Mikhalkin \cite{Mik}; the proof above, which uses only the two to one property, covers the curves with isolated double points as well.

\section{Two consequences of the two to one property}\label{sec:twotoone}

\subsection{Primitivity of the support}

\begin{proof}[Proof of Theorem \ref{thm:C}]
Suppose that the differences of elements of $\supp(f)$ generate a sublattice $L\neq\mathbb{Z}^2$; it has rank two because $\Delta$ is two dimensional, hence finite index $k\geq2$. The finite group $\mathbb{Z}^2/L$ has a non trivial character, which is of the form $\gamma\mapsto t^\gamma$ for some $t=(t_1,t_2)$ with $|t_1|=|t_2|=1$, $t\neq(1,1)$, and $t^\gamma=1$ for $\gamma\in L$. Fix $\alpha_0\in\supp(f)$. Then $f(tz)=\sum_\alpha a_\alpha t^\alpha z^\alpha=t^{\alpha_0}f(z)$, so $V$ is invariant under $z\mapsto tz$, and $\Log(tz)=\Log(z)$. Since $f$ is real, $V$ is also invariant under conjugation. For $z\in V$ the points $z$, $tz$ and $\bar z$ therefore lie in $V$ and in one fibre of $\Log$. We have $tz\neq z$ since $t\neq(1,1)$. The set of $z\in V$ with $\bar z=z$ is $\mathbb{R}V$, and the set of $z\in V$ with $\bar z=tz$ is contained in $\Arg^{-1}$ of the finite set $\{\theta:-2\theta\equiv\arg t\}$. Neither set contains a non empty open subset of $V$: on an open subset of $V_{\rm reg}$ where $\Arg$ is constant, the holomorphic functions $z_1$ and $z_2$ have constant arguments, hence are constant by the open mapping theorem, which is absurd for a curve. Hence for $z$ in a non empty open subset of $V$ the three points $z$, $tz$, $\bar z$ are distinct, which contradicts the fact that $\Log|_V$ is at most two to one.
\end{proof}

For the curves for which $\supp(f)=\Delta\cap\mathbb{Z}^2$, Theorem \ref{thm:C} also follows from Theorem \ref{thm:main}, since $\Delta$ has a unimodular triangulation; the point of the proof above is that it uses only the two to one property. Theorem \ref{thm:C} shows for instance that the pull back $f(z_1^k,z_2)$, $k\geq2$, of a Harnack polynomial never defines a Harnack curve, although its amoeba is the image of a Harnack amoeba by a linear map.

\begin{corollary}\label{cor:realconverse}
Let $f$ be a real polynomial with two dimensional Newton polygon $\Delta$ such that $\Area(\Log(V))=\pi^2\Area(\Delta)$. Then $\mathbb{R}V$ satisfies Definition \ref{def:harnack}, possibly with isolated double points.
\end{corollary}

\begin{proof}
By the converse part of Theorem \ref{thm:MR} there are $a\in(\mathbb{C}^*)^2$ and $\lambda\in\mathbb{C}^*$ such that $\hat f(z)=\lambda f(a_1z_1,a_2z_2)$ is a real Harnack polynomial. Its coefficients are $\lambda a^\alpha a_\alpha$, with $a_\alpha$ and $\lambda a^\alpha a_\alpha$ real for $\alpha\in\supp(f)=\supp(\hat f)$, so $a^{\alpha-\beta}$ is real for $\alpha,\beta\in\supp(f)$. By Theorem \ref{thm:C} applied to $\hat f$, these differences generate $\mathbb{Z}^2$, so $a^\gamma$ is real for every $\gamma\in\mathbb{Z}^2$, and $a_1$, $a_2$ are real. Then $\lambda$ is real, and $f$ is obtained from the Harnack polynomial $\hat f$ by the real rescaling $z\mapsto(a_1^{-1}z_1,a_2^{-1}z_2)$ and a real constant; a real rescaling extends to a homeomorphism of $\mathbb{R}X_\Delta$ preserving each $\mathbb{R}D_j$, composed of reflections and of a map isotopic to the identity, and Definition \ref{def:harnack} is invariant under such homeomorphisms.
\end{proof}

\subsection{Polygons of lattice width two}

\begin{proof}[Proof of Theorem \ref{thm:D}]
Let $c_n=\min_\Delta\langle n,\cdot\rangle$, choose $u\in\mathbb{Z}^2$ with $\langle n,u\rangle=1$ and let $v$ be primitive and orthogonal to $n$; then $(v,u)$ is a basis of $\mathbb{Z}^2$. The map $\Phi:(\mathbb{C}^*)^2\to(\mathbb{C}^*)^2$, $z\mapsto y=(z^v,z^u)$, is an isomorphism defined over $\mathbb{R}$, and $\Log\circ\Phi=M\circ\Log$ for an invertible integral matrix $M$, so $\Phi$ maps fibres of $\Log$ onto fibres of $\Log$ and $\Phi(V)$ is again a curve on which $\Log$ is at most two to one. Choosing $\alpha_*\in\Delta\cap\mathbb{Z}^2$ with $\langle n,\alpha_*\rangle=c_n$, we can write $z^{-\alpha_*}f(z)=A(y_1)+B(y_1)y_2+C(y_1)y_2^2$, where $A$, $B$, $C$ are Laurent polynomials in $y_1$ collecting the coefficients of $f$ on the lattice lines $\langle n,\cdot\rangle=c_n$, $c_n+1$ and $c_n+2$. The polynomials $A$ and $C$ are the truncations of $f$ to the two faces of $\Delta$ orthogonal to $n$. If such a face is an edge $E_j$, the corresponding polynomial is $y_1^kp_j(y_1^{\pm1})$ for some $k$, whose roots in $\mathbb{C}^*$ are real by Theorem \ref{thm:boundary}; if it is a vertex, the polynomial is a monomial without root in $\mathbb{C}^*$. In both cases every root of $A$ or of $C$ in $\mathbb{C}^*$ is real.

If $B\equiv0$, then $\supp(f)$ is contained in the union of the lines $\langle n,\cdot\rangle=c_n$ and $\langle n,\cdot\rangle=c_n+2$, so all differences lie in the sublattice $\{\gamma:\langle n,\gamma\rangle\in2\mathbb{Z}\}$ of index two, contradicting Theorem \ref{thm:C}. So $B\not\equiv0$. Let $\zeta\in\mathbb{C}^*\setminus\mathbb{R}$ with $B(\zeta)=0$. Then $A(\zeta)\neq0$ and $C(\zeta)\neq0$ by the previous paragraph, and the equation $A(\zeta)+C(\zeta)y_2^2=0$ has two roots $\pm\omega$ with $\omega\neq0$. The four points $(\zeta,\omega)$, $(\zeta,-\omega)$, $(\bar\zeta,\bar\omega)$, $(\bar\zeta,-\bar\omega)$ lie on $\Phi(V)$, the last two because $A$, $B$, $C$ have real coefficients; they are pairwise distinct since $\zeta\neq\bar\zeta$ and $\omega\neq-\omega$; and they have the same image under $\Log$. This contradicts the two to one property. Hence every root of $B$ in $\mathbb{C}^*$ is real.
\end{proof}

\section{Fibres over circles, real points, and polygons of lattice width two}\label{sec:slices}

In this section $\mathbb{R}V$ satisfies Definition \ref{def:harnack}. We fix a primitive vector $n\in\mathbb{Z}^2$, put $c_n=\min_\Delta\langle n,\cdot\rangle$ and $h=\max_\Delta\langle n,\cdot\rangle-c_n\geq1$, the lattice width of $\Delta$ in the direction $n$, and we choose $u$, $v$, $\alpha_*$ and the isomorphism $\Phi(z)=(z^v,z^u)$ as in the proof of Theorem \ref{thm:D}. We write $y=(y_1,y_2)$ for the new coordinates and
$$\tilde f(y)=z^{-\alpha_*}f(z)=\sum_{j=0}^hP_j(y_1)\,y_2^j ,$$
where $P_j$ is the real Laurent polynomial collecting the coefficients of $f$ on the lattice line $\langle n,\cdot\rangle=c_n+j$. The polynomials $P_0$ and $P_h$ are the truncations of $f$ to the two faces $F_0$ and $F_h$ of $\Delta$ orthogonal to $n$. All the properties of $V$ used below are preserved by $\Phi$, because $\Phi$ is defined over $\mathbb{R}$, maps real points to real points and $\Log\circ\Phi=M\circ\Log$ for an invertible integral matrix $M$; we therefore keep the letter $V$ for $\Phi(V)=\{\tilde f=0\}$. In particular $\Log|_V$ is at most two to one, the critical points of $\Log|_{V_{\rm reg}}$ are real (Proposition \ref{prop:totallyreal}) and the singular points are real. By Theorem \ref{thm:boundary}, the roots of $P_0$ in $\mathbb{C}^*$ are real; if $F_0$ is an edge they have a common sign, which we denote by $\epsilon_0$, and if $F_0$ is a vertex $P_0$ is a monomial. The same holds for $P_h$, with sign $\epsilon_h$. For $\epsilon\in\{1,-1\}$ we put $\varphi(1)=0$ and $\varphi(-1)=\pi$.

\subsection{Real points have distinct images}

\begin{lemma}\label{lem:localreal}
Let $p\in\mathbb{R}V$ and $x=\Log(p)$.

If $p$ is a non singular point, there are a neighbourhood $D_p$ of $p$ in $V$, invariant under conjugation, a neighbourhood $N$ of $x$, and a smooth arc $\gamma_p$ through $x$ cutting $N$ into two components $N^+$ and $N^-$, such that $\Log(D_p)\cap N=N^+\cup\gamma_p$, every point of $N^+$ has exactly two preimages in $D_p$, which are exchanged by conjugation, and $\gamma_p=\Log(D_p\cap\mathbb{R}V)\cap N$.

If $p$ is an isolated double point, there are a neighbourhood $D_p$ of $p$ in $V$ and a neighbourhood $N$ of $x$ such that every point of $N\setminus\{x\}$ has at least two preimages in $D_p$.
\end{lemma}

\begin{proof}
Let $p$ be non singular. Since $V$ is defined over $\mathbb{R}$ and $\mathbb{R}V$ is a smooth real curve near $p$, there is a holomorphic coordinate $s=\sigma+i\tau$ on a conjugation invariant disc $D_p$ centred at $p$ in which conjugation reads $s\mapsto\bar s$ and $\mathbb{R}V\cap D_p=\{\tau=0\}$. With the notation of Lemma \ref{lem:forms}, $a$ and $b$ are real on the real axis and do not vanish simultaneously; exchanging the coordinates we may assume $a\neq 0$ on $D_p$, and $\lambda=b/a$ is holomorphic and real on the real axis. By Proposition \ref{prop:totallyreal}, the Jacobian $J=-|a|^2\operatorname{Im}\lambda$ of $F=\Log\circ z$ does not vanish off the real axis. Write $\lambda(s)=\lambda(0)+\kappa s^k+O(s^{k+1})$ with $\kappa\in\mathbb{R}^*$ and $k\geq1$; $\lambda$ is not constant, as in the proof of Proposition \ref{prop:totallyreal}. Then $\lambda-\lambda(0)=\psi^k$ for a holomorphic function $\psi$ with $\psi(0)=0$, $\psi'(0)\neq0$, and the zero set of $\operatorname{Im}\lambda$ near $0$ is the inverse image under $\psi$ of the $2k$ rays $\{\arg\zeta\in\frac{\pi}{k}\mathbb{Z}\}$. For $k\geq2$ one of these arcs enters the half disc $\{\tau>0\}$, which is excluded. Hence $k=1$ and $\partial_\tau\operatorname{Im}\lambda(0)=\kappa\neq0$, so $J$ vanishes exactly on the real axis, to first order. Moreover $dF(0)$ maps $\partial_\sigma$ to the non zero real vector $(a(0),b(0))$ and $\partial_\tau$ to $-(\operatorname{Im}a(0),\operatorname{Im}b(0))=0$, so its kernel is transverse to the critical curve. Thus $0$ is a Whitney fold of $F$, and by the normal form theorem for folds (see \cite[Chapter III]{GG}) there are local diffeomorphisms bringing $F$ to $(\sigma,\tau)\mapsto(\sigma,\tau^2)$. This gives $N$, $\gamma_p=F(\{\tau=0\})$ and $N^+$, with exactly two preimages for each point of $N^+$; since $F(\bar s)=F(s)$ and $\bar s\neq s$ off the real axis, these two preimages are exchanged by conjugation.

Let $p$ be an isolated double point. Near $p$, $V$ is the union of two smooth branches $V_1$ and $V_2=\overline{V_1}$ meeting transversally at $p$. The tangent line of $V_1$ at $p$ is not defined over $\mathbb{R}$, since otherwise it would also be the tangent line of $V_2$. The computation of Corollary \ref{cor:crit}, applied to the smooth curve $V_1$, shows that $\Log|_{V_1}$ is a local diffeomorphism at $p$. Hence $\Log(V_1\cap D_p)$ contains a neighbourhood $N$ of $x$, and every $y\in N\setminus\{x\}$ has a preimage $q\in V_1\setminus\{p\}$ and the preimage $\bar q\in V_2\setminus\{p\}$, which is distinct from $q$ because $V_1\cap V_2=\{p\}$ near $p$.
\end{proof}

\begin{lemma}\label{lem:injective}
The restriction of $\Log$ to $\mathbb{R}V$ is injective.
\end{lemma}

\begin{proof}
Let $p\neq q$ be real points with $\Log(p)=\Log(q)=x$, and take $D_p$, $D_q$ as in Lemma \ref{lem:localreal}, disjoint. If $p$ is an isolated double point, the image $\Log(D_q)$ contains points arbitrarily close to $x$ and distinct from $x$, in an open set (the set $N^+$ attached to $q$ if $q$ is non singular, a punctured neighbourhood if $q$ is singular); such points have at least two preimages in $D_p$ and one in $D_q$, which contradicts Theorem \ref{thm:MR}. The same argument applies if $q$ is singular. Assume now that $p$ and $q$ are non singular, with arcs $\gamma_p$, $\gamma_q$ and open half neighbourhoods $N_p^+$, $N_q^+$ of $x$. If $N_p^+\cap N_q^+\neq\emptyset$, a point of the intersection has two preimages in $D_p$ and two in $D_q$, a contradiction. Two half neighbourhoods bounded by smooth arcs through $x$ which are transverse at $x$, or tangent at $x$ with the half neighbourhoods on the same side, intersect. Hence $\gamma_p$ and $\gamma_q$ are tangent at $x$ and $N_p^+$, $N_q^+$ lie on opposite sides.

Suppose first that $\gamma_p$ and $\gamma_q$ coincide near $x$. Let $Q_\sigma$ and $Q_{\sigma'}$ be the quadrants containing $p$ and $q$. If $\sigma=\sigma'$, the injectivity of $\Log$ on $Q_\sigma$ gives $D_p\cap\mathbb{R}V=D_q\cap\mathbb{R}V$ near $p$, so $p=q$. Otherwise let $\tau=\sigma\sigma'\neq(1,1)$, acting by coordinatewise multiplication; since $\Log(\tau z)=\Log(z)$ and $\Log$ is injective on $Q_{\sigma'}$, the arc $\tau\cdot(D_p\cap\mathbb{R}V)$ coincides near $q$ with $D_q\cap\mathbb{R}V$. Thus $V$ and $\tau V$ have infinitely many common points, hence a common irreducible component $V'$. For $z\in V'$ the points $z$, $\tau z$ and $\bar z$ lie on $V$ and have the same image under $\Log$; as in the proof of Theorem \ref{thm:C}, they are pairwise distinct for $z$ in a non empty open subset of $V'$, which contradicts Theorem \ref{thm:MR}.

Suppose now that $\gamma_p$ and $\gamma_q$ are distinct; being real analytic and tangent at $x$, they meet only at $x$ near $x$. Since $\Log|_V$ is proper, the preimage of a compact set being compact in $(\mathbb{C}^*)^2$ and $V$ being closed, there is a neighbourhood $N$ of $x$ with $\Log^{-1}(N)\cap V\subset D_p\cup D_q$, so that $\mathcal{A}\cap N=(N_p^+\cup\gamma_p\cup N_q^+\cup\gamma_q)\cap N$ and $U=N\setminus\mathcal{A}$ is the non empty open set of points lying between the two tangent arcs. Since $\mathbb{R}^2\setminus\mathcal{A}$ has finitely many components, all convex (Gelfand, Kapranov and Zelevinsky \cite[Chapter 6]{GKZ}, Forsberg, Passare and Tsikh \cite{FPT}), there is a component $E$ with $x\in\overline{E}$ and $E\cap N\subset U$. Choose $e\in E$ and $r>0$ with $B(e,r)\subset E$. By convexity $E$ contains the open cone with vertex $x$ spanned by $B(e,r)$, whose intersection with the circle $\partial B(x,t)$ is an arc of length at least $\beta t$ for some $\beta>0$ and all small $t$. On the other hand, the arcs $\gamma_p$ and $\gamma_q$ have the same tangent line $L$ at $x$, so the points of $\partial B(x,t)$ lying between them make an angle $\alpha(t)$ with $L$, with $\alpha(t)\to0$; hence $U\cap\partial B(x,t)$ has length at most $4\alpha(t)t$. This contradicts $E\cap N\subset U$ for small $t$.
\end{proof}

For non singular Harnack curves, Lemma \ref{lem:injective} is part of Mikhalkin's description of their amoebas \cite{Mik}; the proof above covers isolated double points as well.

\subsection{The fibres over a circle}

\begin{lemma}\label{lem:nonreal}
If $\zeta\in\mathbb{C}\setminus\mathbb{R}$, the polynomial $y_2\mapsto\tilde f(\zeta,y_2)$ has degree $h$ and $h$ distinct roots, all in $\mathbb{C}^*$.
\end{lemma}

\begin{proof}
The roots of $P_0$ and $P_h$ are real, so $P_0(\zeta)P_h(\zeta)\neq0$ and the roots lie in $\mathbb{C}^*$. Suppose $\omega$ is a multiple root and let $p=(\zeta,\omega)\in V$. The point $p$ is not real, hence non singular, and $\partial\tilde f/\partial y_2(p)=0$, so $\partial\tilde f/\partial y_1(p)\neq0$ and the tangent line of $V$ at $p$ is $\{dy_1=0\}$. In logarithmic coordinates its direction is $(0,1)$, which is real, so $p$ is a critical point of $\Log$ by Corollary \ref{cor:crit}, and $p$ is real by Proposition \ref{prop:totallyreal}, a contradiction.
\end{proof}

Fix $x\in\mathbb{R}$. For $\varphi\in(0,\pi)$ let $r_1(\varphi),\dots,r_h(\varphi)$ be the roots of $\tilde f(e^{x+i\varphi},\cdot)$, numbered so that $|r_1(\varphi)|\leq\dots\leq|r_h(\varphi)|$.

\begin{lemma}\label{lem:slice}
The moduli $|r_k(\varphi)|$, $1\leq k\leq h$, $\varphi\in(0,\pi)$, are pairwise distinct: the map $(\varphi,k)\mapsto|r_k(\varphi)|$ is injective on $(0,\pi)\times\{1,\dots,h\}$. Consequently each $r_k$ is a continuous function on $(0,\pi)$, each $|r_k|$ is strictly monotone, and the images of the functions $|r_k|$ are pairwise disjoint open intervals, ordered by $k$. Each $|r_k|$ extends continuously to $[0,\pi]$ with values in $[0,+\infty]$; the value $0$ is taken only by $|r_1|$, at the endpoint $\varphi$ with $P_0(e^{x+i\varphi})=0$, and the value $+\infty$ only by $|r_h|$, at the endpoint with $P_h(e^{x+i\varphi})=0$. For an endpoint $\varphi_*\in\{0,\pi\}$, no three of the limits $|r_k(\varphi_*)|$ coincide, and when $|r_k(\varphi_*)|=|r_{k+1}(\varphi_*)|$ the common value is finite and positive and $r_k(\varphi_*)$, $r_{k+1}(\varphi_*)$ are either complex conjugate or equal and real.
\end{lemma}

\begin{proof}
If two distinct pairs $(\varphi,k)$ and $(\varphi',k')$ gave the same modulus, the points $(e^{x+i\varphi},r_k(\varphi))$, $(e^{x+i\varphi'},r_{k'}(\varphi'))$ and their conjugates, whose first coordinates have arguments in $(\pi,2\pi)$, would be four distinct points of $V$ in one fibre of $\Log$, which is impossible. Hence the moduli are distinct, the ordering by modulus is strict, and by Lemma \ref{lem:nonreal} the roots depend continuously on $\varphi$; an injective continuous function on an interval is strictly monotone, and the images are disjoint intervals, ordered by $k$ because $|r_k|<|r_{k+1}|$ pointwise. At an endpoint $\varphi_*$ the roots of $\tilde f(e^{x+i\varphi_*},\cdot)$, counted with multiplicity and including the value $0$ when $P_0(e^{x+i\varphi_*})=0$ and the value $\infty$ when $P_h(e^{x+i\varphi_*})=0$, are the limits of the $r_k$, so each $|r_k|$ extends continuously to $[0,\pi]$ with values in $[0,+\infty]$. If three of the functions $|r_k|$ had the same limit at $\varphi_*$, their images would be three pairwise disjoint open intervals with a common endpoint, which is impossible since at most one of them can lie on each side of that endpoint. If two of them had the limit $0$, both images would lie on the right of $0$ and contain a common interval $(0,\delta)$, which is impossible; similarly for the limit $\infty$. Hence the value $0$ is taken by at most one function, which is $|r_1|$, and only at the endpoint where $P_0$ vanishes, and similarly for $\infty$ and $|r_h|$. Finally, at $\varphi_*$ the polynomial $\tilde f(e^{x+i\varphi_*},\cdot)$ is real, so two adjacent roots of equal finite positive modulus are either complex conjugate, or equal and real, or real and opposite; the last case gives two distinct real points of $V$ with the same image under $\Log$, which is excluded by Lemma \ref{lem:injective}.
\end{proof}

\begin{lemma}\label{lem:noboth}
For every $x$ and $k$, the equalities $|r_k(0)|=|r_{k+1}(0)|$ and $|r_k(\pi)|=|r_{k+1}(\pi)|$ do not hold simultaneously.
\end{lemma}

\begin{proof}
If they did, the strictly monotone functions $|r_k|$ and $|r_{k+1}|$ would have the same limits $\rho_0$ at $0$ and $\rho_\pi$ at $\pi$, with $\rho_0\neq\rho_\pi$, so both images would be the interval between $\rho_0$ and $\rho_\pi$, contradicting Lemma \ref{lem:slice}.
\end{proof}

For $1\leq k\leq h-1$ and $\varphi_*\in\{0,\pi\}$ let $Z_k^{\varphi_*}$ be the set of $x\in\mathbb{R}$ for which $|r_k(\varphi_*)|=|r_{k+1}(\varphi_*)|$, and put $Z_0^{\varphi_*}=Z_h^{\varphi_*}=\emptyset$. Since the sorted moduli of the roots of $\tilde f(\pm e^x,\cdot)$ depend continuously on $x$, and these sets are semi algebraic in $e^x$, each $Z_k^{\varphi_*}$ is a finite union of points and closed intervals. By Lemma \ref{lem:noboth}, $Z_k^0\cap Z_k^\pi=\emptyset$, and by Lemma \ref{lem:slice}, $Z_{k-1}^{\varphi_*}\cap Z_k^{\varphi_*}=\emptyset$. For $x$ outside $Z_{k-1}^0\cup Z_{k-1}^\pi\cup Z_k^0\cup Z_k^\pi$, the values $|r_k(0)|$ and $|r_k(\pi)|$ are distinct, by strict monotonicity, and we put
$$\sigma_k(x)=\sgn\big(|r_k(\pi)|-|r_k(0)|\big)\in\{1,-1\},$$
with the conventions $\sgn(\rho-0)=1$ and $\sgn(\rho-\infty)=-1$ for $0<\rho<\infty$.

\begin{lemma}\label{lem:sigma}
The function $\sigma_k$ is locally constant on its domain. Near a boundary point of $Z_k^0$ or of $Z_{k-1}^\pi$, outside these sets, $\sigma_k=-1$; near a boundary point of $Z_k^\pi$ or of $Z_{k-1}^0$, outside these sets, $\sigma_k=1$. For $k=1$, near a point $x$ with $P_0(e^x)=0$ one has $\sigma_1=1$, and near a point with $P_0(-e^x)=0$ one has $\sigma_1=-1$. For $k=h$, near a point with $P_h(e^x)=0$ one has $\sigma_h=-1$, and near a point with $P_h(-e^x)=0$ one has $\sigma_h=1$.
\end{lemma}

In fact $\sigma_k$ is defined and continuous on all of $\mathbb{R}$: the limits at $0$ and $\pi$ of the strictly monotone function $|r_k|$ are always distinct, and they are the $k$-th smallest moduli of the roots of $\tilde f(\pm e^x,\cdot)$, which depend continuously on $x$. The formulation above is all we need.

\begin{proof}
On the domain of $\sigma_k$, the endpoint values $|r_k(0)|$ and $|r_k(\pi)|$ are continuous functions of $x$ with values in $[0,\infty]$ which never coincide, so their difference has locally constant sign. Let $x_*$ be a boundary point of $Z_k^0$. At $x_*$ the functions $|r_k|$ and $|r_{k+1}|$ have the same finite limit at $\varphi=0$ and disjoint images; since $|r_k|<|r_{k+1}|$, the function $|r_k|$ decreases and $|r_{k+1}|$ increases. Hence $|r_k(\pi)|<|r_k(0)|$ at $x_*$, the endpoint values at $\pi$ being distinct from those of the neighbours by Lemma \ref{lem:noboth}, and by continuity $\sigma_k=-1$ near $x_*$, outside $Z_k^0$. At a boundary point of $Z_{k-1}^\pi$ the functions $|r_{k-1}|<|r_k|$ have the same limit at $\pi$, so $|r_k|$ decreases and again $\sigma_k=-1$. The two other cases are symmetric. If $P_0(e^x)=0$, then $|r_1(0)|=0<|r_1(\pi)|$, so $\sigma_1=1$, and this persists nearby since $|r_1(0)|$ is small and $|r_1(\pi)|$ stays away from $0$; the other cases are similar.
\end{proof}

\begin{theorem}[Alternation of coincidences]\label{thm:alternation}
For each $k\in\{1,\dots,h-1\}$ one of the sets $Z_k^0$, $Z_k^\pi$ is empty. If $Z_k$ and $Z_{k+1}$ are both non empty, where $Z_k=Z_k^0\cup Z_k^\pi$, they are of opposite kinds: $Z_k=Z_k^0$ and $Z_{k+1}=Z_{k+1}^\pi$, or $Z_k=Z_k^\pi$ and $Z_{k+1}=Z_{k+1}^0$. If $F_0$ is an edge and $Z_1\neq\emptyset$, then $Z_1=Z_1^{\varphi(-\epsilon_0)}$; if $F_h$ is an edge and $Z_{h-1}\neq\emptyset$, then $Z_{h-1}=Z_{h-1}^{\varphi(-\epsilon_h)}$.
\end{theorem}

\begin{proof}
Fix $k$ and put $Y^-=Z_k^0\cup Z_{k-1}^\pi$ and $Y^+=Z_k^\pi\cup Z_{k-1}^0$. These two closed sets are disjoint: $Z_k^0\cap Z_k^\pi$, $Z_k^0\cap Z_{k-1}^0$, $Z_{k-1}^\pi\cap Z_k^\pi$ and $Z_{k-1}^\pi\cap Z_{k-1}^0$ are empty by Lemmas \ref{lem:slice} and \ref{lem:noboth}. Their union $Y=Y^-\cup Y^+$ is a finite union of points and closed intervals, and each connected component of $Y$ lies in $Y^-$ or in $Y^+$. By Lemma \ref{lem:sigma}, $\sigma_k$ is constant on each connected component $I$ of $\mathbb{R}\setminus Y$, and its value there equals $-1$ near each endpoint of $I$ lying in $Y^-$ and $1$ near each endpoint lying in $Y^+$. Since consecutive components of $Y$ along $\mathbb{R}$ are the two endpoints of a component of $\mathbb{R}\setminus Y$, consecutive components of $Y$ lie both in $Y^-$ or both in $Y^+$, so that $Y^-=\emptyset$ or $Y^+=\emptyset$. Moreover, for $k=1$, let $x_a$ be a point with $P_0(\epsilon_0e^{x_a})=0$. If $x_a\notin Y$, it lies in a component $I$ of $\mathbb{R}\setminus Y$, on which $\sigma_1=\epsilon_0$ by Lemma \ref{lem:sigma}, so every endpoint of $I$ in $Y$ lies in $Y^{\epsilon_0}$, where $Y^1=Y^+$ and $Y^{-1}=Y^-$. If $x_a\in Y$, then $x_a$ does not belong to $Z_1^{\varphi(\epsilon_0)}$, because $|r_1(\varphi(\epsilon_0))|=0<|r_2(\varphi(\epsilon_0))|$ at $x_a$, so $x_a\in Z_1^{\varphi(-\epsilon_0)}$, which is $Y^{\epsilon_0}$. In both cases, if $Y\neq\emptyset$, then $Y^{\epsilon_0}\neq\emptyset$. The same holds for $k=h$ with the roots of $P_h$, the value of $\sigma_h$ being $-\epsilon_h$ and the relevant set being $Y^{-\epsilon_h}$.

Applying this with $k=1$, where $Y^-=Z_1^0$ and $Y^+=Z_1^\pi$, gives that one of $Z_1^0$, $Z_1^\pi$ is empty, and, if $F_0$ is an edge with roots of sign $\epsilon_0$ and $Z_1\neq\emptyset$, that $Z_1\subset Y^{\epsilon_0}$; since $Y^+=Z_1^\pi=Z_1^{\varphi(-1)}$ and $Y^-=Z_1^0=Z_1^{\varphi(1)}$, this is $Z_1=Z_1^{\varphi(-\epsilon_0)}$. Assume, by induction on $k\geq2$, that $Z_{k-1}$ is contained in $Z_{k-1}^0$ or in $Z_{k-1}^\pi$. If $Z_{k-1}=\emptyset$, then $Y^-=Z_k^0$ and $Y^+=Z_k^\pi$ and one of them is empty. If $Z_{k-1}=Z_{k-1}^0\neq\emptyset$, then $Y^+\neq\emptyset$, so $Y^-=\emptyset$, that is $Z_k^0=\emptyset$ and $Z_k=Z_k^\pi$; symmetrically if $Z_{k-1}=Z_{k-1}^\pi\neq\emptyset$. This proves the first two assertions. The assertion about $F_h$ follows in the same way from the case $k=h$, where $Y^-=Z_{h-1}^\pi$ and $Y^+=Z_{h-1}^0$: the roots of $P_h$ of sign $\epsilon_h$ force $Z_{h-1}\subset Y^{-\epsilon_h}$, and $Y^{-\epsilon_h}=Z_{h-1}^{\varphi(-\epsilon_h)}$ in both cases $\epsilon_h=\pm1$.
\end{proof}

\subsection{Lattice width two}

We now take $h=2$ and write $\tilde f=A(y_1)+B(y_1)y_2+C(y_1)y_2^2$, so that $A=P_0$, $B=P_1$, $C=P_2$, and $Z=Z_1$. By Theorem \ref{thm:D}, $B\neq0$ and $B=y_1^bq(y_1)$ with $q(0)\neq0$ and only real roots.

\begin{lemma}\label{lem:Broots}
Let $\zeta\in\mathbb{R}^*$ with $B(\zeta)=0$. Then $A(\zeta)C(\zeta)>0$, the two roots of $\tilde f(\zeta,\cdot)$ are the non real conjugate numbers $\pm i\sqrt{A(\zeta)/C(\zeta)}$, and $\log|\zeta|\in Z^{\varphi(\sgn\zeta)}$.
\end{lemma}

\begin{proof}
If $A(\zeta)=0$, then $\tilde f(\zeta,y_2)=C(\zeta)y_2^2$. If moreover $C(\zeta)=0$, then $y_1-\zeta$ divides $\tilde f$ and $V$ contains the curve $\{y_1=\zeta\}$, on which the fibres of $\Log$ are circles, contradicting Theorem \ref{thm:MR}. Otherwise both roots tend to $0$ at the endpoint $\varphi(\sgn\zeta)$ for $x=\log|\zeta|$, which is excluded by Lemma \ref{lem:slice}. In the same way $C(\zeta)\neq0$. If $A(\zeta)C(\zeta)<0$, the roots $\pm\sqrt{-A(\zeta)/C(\zeta)}$ are real and opposite, and give two distinct real points of $V$ with the same image under $\Log$, contradicting Lemma \ref{lem:injective}. Hence $A(\zeta)C(\zeta)>0$, the roots are $\pm i\sqrt{A(\zeta)/C(\zeta)}$, they have the same modulus, and $\log|\zeta|\in Z^{\varphi(\sgn\zeta)}$.
\end{proof}

\begin{theorem}\label{thm:width2}
Assume that $\mathbb{R}V$ satisfies Definition \ref{def:harnack} and that $\Delta$ has lattice width two in the direction $n$. Then all roots of the middle polynomial $q$ are real and have the same sign $\varsigma$. If $q$ is not constant, then every root of $A$ and of $C$ in $\mathbb{C}^*$ has the sign $-\varsigma$. Consequently the coefficients of $f$ at the lattice points of the middle line lying between the extreme points of the support on that line are all non zero, and the ratio of two consecutive ones has the sign $-\varsigma$.
\end{theorem}

\begin{proof}
The roots of $q$ are real by Theorem \ref{thm:D}. By Lemma \ref{lem:Broots}, a positive root lies in $Z^0$ and a negative root in $Z^\pi$; by Theorem \ref{thm:alternation} one of these sets is empty, so all roots have the same sign $\varsigma$. If $q$ is not constant, $Z=Z^{\varphi(\varsigma)}$ is non empty, and Theorem \ref{thm:alternation} gives $\varphi(\varsigma)=\varphi(-\epsilon_0)$ when $F_0$ is an edge and $\varphi(\varsigma)=\varphi(-\epsilon_2)$ when $F_2$ is an edge, that is $\epsilon_0=\epsilon_2=-\varsigma$; when a face is a vertex there is no root. The last assertion is Proposition \ref{cn:prop:equality} applied to $q$.
\end{proof}

\section{Gaps, objects and line polynomials}\label{sec:lines}

We keep the setting of Section \ref{sec:slices}: $\mathbb{R}V$ satisfies Definition \ref{def:harnack}, $n$ is primitive, $h\geq2$ is the lattice width in the direction $n$, and $\tilde f=\sum_{j=0}^hP_j(y_1)y_2^j$ in adapted coordinates. For $1\leq j\leq h-1$ we call $P_j$ the polynomial of the $j$-th lattice line, and we write $P_j=y_1^{b_j}q_j$ with $q_j(0)\neq0$ when $P_j\neq0$. Let $\bar\ell_j$ be the lattice length of the segment $\Delta\cap\{\langle n,\cdot\rangle=c_n+j\}$ between its extreme lattice points, so that $\deg q_j\leq\bar\ell_j$.

For $1\leq k\leq h-1$ with $Z_k\neq\emptyset$, Theorem \ref{thm:alternation} gives a sign $\varsigma_k$ with $Z_k=Z_k^{\varphi(\varsigma_k)}$; we let $H_k=\{\zeta\in\mathbb{R}^*:\sgn\zeta=\varsigma_k\}$ be the corresponding half line and we parametrize it by $t=|\zeta|\in(0,\infty)$. By Theorem \ref{thm:alternation}, $\varsigma_{k+1}=-\varsigma_k$ when both are defined, $\varsigma_1=-\epsilon_0$ when $F_0$ is an edge, and $\varsigma_{h-1}=-\epsilon_h$ when $F_h$ is an edge.

\subsection{Gaps and objects}

\begin{definition}
Let $1\leq k\leq h-1$ with $Z_k\neq\emptyset$. A gap of level $k$ is a connected component of the open set of $t\in(0,\infty)$ for which the roots $r_k$ and $r_{k+1}$ of $\tilde f(\varsigma_kt,\cdot)$ are non real and complex conjugate. A piece of level $k$ is a connected component of the set of $t$ for which $r_k$ and $r_{k+1}$ are real and distinct; it is interior if its closure is a compact subset of $(0,\infty)$. A node of level $k$ is an isolated double point of $V$ of the form $(\varsigma_kt,\omega)$ with $\omega$ a double root equal to $r_k=r_{k+1}$. The objects of level $k$ are its interior pieces and its nodes; their number is denoted by $o_k$, and we put $o_k=0$ when $Z_k=\emptyset$.
\end{definition}

The roots $r_1,\dots,r_h$ at a real point are labelled by increasing modulus, which is possible by Lemma \ref{lem:slice}: at a real point no three roots have the same modulus and two roots of equal modulus are conjugate or equal. Hence, on $H_k$, the roots $r_k$ and $r_{k+1}$ are either conjugate, or real and distinct, or equal, and the last case occurs at isolated values of $t$, the endpoints of gaps and pieces. On the half line $-H_k$ the roots $r_k$ and $r_{k+1}$ never have the same modulus, since $Z_k^{\varphi(-\varsigma_k)}=\emptyset$.

\begin{lemma}\label{lem:labels}
On $H_k$, the roots $r_k$ and $r_{k+1}$ pass from real and distinct to non real only through a double root $r_k=r_{k+1}$, beyond which they are conjugate, and they never vanish nor become infinite.
\end{lemma}

\begin{proof}
Since $Z_{k-1}$ and $Z_{k+1}$, when non empty, lie on $-H_k$ by Theorem \ref{thm:alternation}, the pairs $(r_{k-1},r_k)$ and $(r_{k+1},r_{k+2})$ never have equal moduli on $H_k$. Hence the moduli of $r_k$ and $r_{k+1}$ stay distinct from those of the other roots, and at a point where $r_k$, $r_{k+1}$ stop being real and distinct they become equal. A double root of $\tilde f(\zeta,\cdot)$ at a non singular real point is a point where $V$ has a vertical tangent; in a local real analytic parametrization $\zeta-\zeta_0=\kappa(w-w_0)^m+\dots$ with $m\geq2$ the multiplicity of the root, and $m=2$ since a triple root would give three roots of equal modulus. So it is a fold, beyond which the two roots are conjugate. At an isolated double point they are conjugate on both sides. The root $r_1$ vanishes only at roots of $P_0$, which are not on $H_1$ when $F_0$ is an edge, and $r_h$ is infinite only at roots of $P_h$, not on $H_{h-1}$; intermediate roots never vanish nor become infinite, by Lemma \ref{lem:slice}.
\end{proof}

\begin{lemma}\label{lem:gaparg}
Let $\gamma$ be a gap of level $k$, and for $t\in\gamma$ let $\varrho(t)$ be the root among $r_k$, $r_{k+1}$ with positive imaginary part. Then $t\mapsto\arg\varrho(t)\in(0,\pi)$ is a smooth function with non vanishing derivative. At an endpoint of $\gamma$ in $(0,\infty)$, $\varrho(t)$ tends to a real double root, so that $\arg\varrho(t)$ tends to $0$ or $\pi$.
\end{lemma}

\begin{proof}
Along $\gamma$ the root $\varrho$ is simple, because its modulus differs from those of the other roots and $\bar\varrho\neq\varrho$, so it depends smoothly on $t$, and the curve $\Gamma=\{(\varsigma_kt,\varrho(t)):t\in\gamma\}$ is contained in $V\setminus\mathbb{R}V$, in fact in $V_{\rm reg}$ since singular points are real. It is an open subset of $V\cap\Arg^{-1}(\{\theta_1\equiv\arg\varsigma_k\})\setminus\mathbb{R}V$, which is a smooth curve because $\Arg$ is a local diffeomorphism on $V_{\rm reg}\setminus\mathbb{R}V$ (Proposition \ref{prop:totallyreal}), and $\Arg$ restricted to this curve is a local diffeomorphism onto the circle $\{\theta_1\equiv\arg\varsigma_k\}$. Hence $\theta_2=\arg\varrho$ has non vanishing derivative along $\Gamma$. At an endpoint $t_0\in(0,\infty)$ of $\gamma$ the roots $r_k$, $r_{k+1}$ stop being conjugate; they cannot become real and distinct without becoming equal first, and their common limit is real, because the polynomial is real and the limit of a conjugate pair is conjugate to itself.
\end{proof}

\begin{lemma}\label{lem:objects}
Every oval of $\mathbb{R}V$ contains an interior piece of some level, distinct ovals contain distinct interior pieces, and every isolated double point is a node of some level. Consequently $\sum_ko_k\geq g$.
\end{lemma}

\begin{proof}
Let $O$ be an oval, that is a compact component of $\mathbb{R}V$ which is a circle disjoint from $\mathbb{R}D$; it lies in one quadrant, and $|y_1|$ attains on $O$ a minimum $t_0>0$ at a point $p$. At $p$ the tangent line of $O$ is vertical, so $p$ is a multiple root of $\tilde f(y_1(p),\cdot)$, hence a double root $r_k=r_{k+1}$ for some $k$, by Lemma \ref{lem:slice}. Near $p$ the circle $O$ consists of two arcs over $t>t_0$, made of the roots $r_k$ and $r_{k+1}$, which are real and distinct for $t$ slightly larger than $t_0$; and for $t$ slightly smaller than $t_0$ the two roots are conjugate, since $O$ has no point there, so that $t_0$ is the endpoint of a gap of level $k$ and $y_1(p)\in H_k$. Follow the two arcs for increasing $t$: they stay on $O$ and, by Lemma \ref{lem:labels}, they remain the real roots $r_k$ and $r_{k+1}$, finite and non zero, until these become equal. Since $O$ is compact, $t$ is bounded on $O$, so they meet again at some $t_1<\infty$ in a double root $r_k=r_{k+1}$. Hence $(t_0,t_1)$ is an interior piece of level $k$ contained in the projection of $O$. Distinct ovals are disjoint, so they give distinct pieces. An isolated double point is a double root of $\tilde f(y_1,\cdot)$ at a real point, so it is $r_k=r_{k+1}$ for some $k$, and the roots $r_k$, $r_{k+1}$ are conjugate at nearby real points because there are no real points of $V$ nearby; hence it is a node of level $k$. Since $\mathbb{R}\overline V$ has $g$ components besides the one meeting $\mathbb{R}D$, each being an oval or an isolated double point, $\sum_ko_k\geq g$.
\end{proof}

\begin{lemma}\label{lem:gapcount}
If $o_k\geq1$, the half line $H_k$ contains at least $o_k+1$ gaps of level $k$ whose closures contain an object of level $k$.
\end{lemma}

\begin{proof}
By Lemma \ref{lem:labels}, the endpoints of an interior piece are double roots $r_k=r_{k+1}$ beyond which the two roots are conjugate, and the same holds on both sides of a node. Hence each object has a gap on each side. Order the objects along $(0,\infty)$. The gap adjacent on the left to the first object and the gaps adjacent on the right to each object are pairwise distinct, since two of them are separated by an object. This gives $o_k+1$ gaps.
\end{proof}

\subsection{Ends of gaps}

We say that $\Delta$ is unimodular in height along $n$ if every edge $E$ of $\Delta$ which is not orthogonal to $n$ has primitive vector $v_E$ with $|\langle n,v_E\rangle|=1$. Then every edge crosses every intermediate lattice line in a lattice point, so that the extreme lattice points of $\Delta$ on each line $\{\langle n,\cdot\rangle=c_n+j\}$, $1\leq j\leq h-1$, are boundary points, and the number of interior lattice points on that line is $\max(\bar\ell_j-1,0)$.

\begin{lemma}\label{lem:ends}
Assume that $\Delta$ is unimodular in height along $n$. If a gap of level $k$ is unbounded at $t\to0$ or at $t\to\infty$, then $\arg\varrho$ has a limit in $\{0,\pi\}$ at that end.
\end{lemma}

\begin{proof}
Consider $t\to0$, the case $t\to\infty$ being symmetric. By the Newton--Puiseux theorem, the roots of $\tilde f(y_1,\cdot)$ behave, as $y_1\to0$, like $y_1^{-d}\tau(1+o(1))$, where $(d,1)$ runs over the primitive vectors of the edges of the left boundary chain of $\Delta$ in the adapted coordinates, and $\tau$ over the roots of the corresponding edge polynomials, each edge of lattice length $m$ contributing $m$ roots. These edge polynomials have only real roots by Theorem \ref{thm:boundary}. Two roots with different exponents $-d$ have moduli of different orders, so they are not conjugate for small $t$. Two roots attached to simple real roots $\tau\neq\tau'$ of the same edge polynomial are, for small real $y_1$, real, by the implicit function theorem applied to the real function $\tau\mapsto y_1^{-m_0}\tilde f(y_1,y_1^{-d}\tau)$, which converges to the edge polynomial as $y_1\to0$. Hence if $r_k$ and $r_{k+1}$ are conjugate for arbitrarily small $t$, they are attached to a multiple real root $\tau_0$ of an edge polynomial, and $\varrho=y_1^{-d}\tau_0(1+o(1))$ has argument tending to $\arg(\varsigma_k^{-d}\tau_0)\in\{0,\pi\}$.
\end{proof}

\subsection{A one variable sign lemma}

\begin{lemma}\label{lem:signchange}
Let $\rho>0$, $\alpha\in[0,\pi]$, and let ${\mathcal{T}}$ be a multiset of elements of $\mathbb{C}\cup\{\infty\}$, invariant under conjugation, none of modulus $\rho$. Put ${\mathcal{T}}_\alpha={\mathcal{T}}\cup\{\rho e^{i\alpha},\rho e^{-i\alpha}\}$.

If all elements of ${\mathcal{T}}$ are non zero, of modulus larger than $\rho$, and at most two in number, then $\sum_{\tau\in {\mathcal{T}}_\alpha}\tau^{-1}=\frac2\rho\cos\alpha+Y$ with $Y=\sum_{\tau\in {\mathcal{T}}}\tau^{-1}$ real and $|Y|<\frac2\rho$.

If all elements of ${\mathcal{T}}$ are finite, of modulus smaller than $\rho$, and at most two in number, then $\sum_{\tau\in {\mathcal{T}}_\alpha}\tau=2\rho\cos\alpha+Y$ with $Y=\sum_{\tau\in {\mathcal{T}}}\tau$ real and $|Y|<2\rho$.

If ${\mathcal{T}}=\{s,R\}$ with $|s|<\rho<|R|\leq\infty$, then $s$ and $R$ are real, and the second elementary symmetric function of ${\mathcal{T}}_\alpha$, divided by $R$, equals $2\rho\cos\alpha\,(1+s/R)+\rho^2/R+s$, with $1+s/R>0$ and $|\rho^2/R+s|<2\rho(1+s/R)$, the value for $R=\infty$ being $2\rho\cos\alpha+s$.
\end{lemma}

\begin{proof}
In the first case $Y$ is real because ${\mathcal{T}}$ is invariant under conjugation, and $|Y|\leq\sum_{\tau\in {\mathcal{T}}}|\tau|^{-1}<2/\rho$ because ${\mathcal{T}}$ has at most two elements, each of modulus larger than $\rho$; moreover $(\rho e^{i\alpha})^{-1}+(\rho e^{-i\alpha})^{-1}=2\cos\alpha/\rho$. The second case is identical with $\tau$ instead of $\tau^{-1}$. In the third case $s$ and $R$ are real because ${\mathcal{T}}$ is invariant under conjugation and they have distinct moduli. With $r_2=\rho e^{i\alpha}$, $r_3=\rho e^{-i\alpha}$ we get $e_2({\mathcal{T}}_\alpha)=(s+R)(r_2+r_3)+r_2r_3+sR=2\rho\cos\alpha\,(s+R)+\rho^2+sR$, and dividing by $R$ gives the formula, with $1+s/R>0$. The inequality $|\rho^2/R+s|<2\rho(1+s/R)$ is, after multiplication by $|R|$ and since $|R|(1+s/R)=|R+s|$, the inequality $|\rho^2+sR|<2\rho|R+s|$, and by homogeneity we may take $\rho=1$. Then
$$4(s+R)^2-(1+sR)^2=(1-s^2)(R^2-1)+3(s+R)^2>0 ,$$
as one checks by expanding both sides; the limiting cases $s=0$ and $R=\infty$ read $\rho/|R|<2$ and $|s|<2\rho$.
\end{proof}

\begin{remark}\label{rem:h5}
The analogue of Lemma \ref{lem:signchange} needed in width $h\geq5$, namely that the coefficient of $w^k$ of $\prod_{\tau\in {\mathcal{T}}_\alpha}(w-\tau)$ has opposite signs at $\alpha=0$ and $\alpha=\pi$ when ${\mathcal{T}}$ has $k-1$ elements of modulus smaller than $\rho$ and $h-k-1$ elements of modulus larger than $\rho$, fails: in random samples of $20000$ configurations, with ${\mathcal{T}}$ real or invariant under conjugation, the coefficient of $w^k$ of $\prod_{\tau\in {\mathcal{T}}_\alpha}(w-\tau)$ had the same sign at $\alpha=0$ and $\alpha=\pi$ for $4$ to $20$ percent of the samples, for every $k$ and $5\leq h\leq9$, while no failure occurred for $h\leq4$, see the supplementary material \cite{Sup}. The fibres of a Harnack curve may well satisfy additional constraints which restore the conclusion, but we do not know them.
\end{remark}

\begin{lemma}\label{lem:rootingap}
Assume $h\leq4$ and that $\Delta$ is unimodular in height along $n$. Let $\gamma$ be a gap of level $k$. Then $P_k$ has at least one root $\varsigma_kt$ with $t\in\gamma$.
\end{lemma}

\begin{proof}
By Lemma \ref{lem:gaparg}, $\alpha=\arg\varrho$ runs monotonically over $(0,\pi)$ along $\gamma$, from $0$ to $\pi$ or from $\pi$ to $0$. At $\zeta=\varsigma_kt$, $t\in\gamma$, the roots of $\tilde f(\zeta,\cdot)$ are $\rho e^{\pm i\alpha}$, with $\rho=|\varrho|$, and the set ${\mathcal{T}}$ of the other roots, which is invariant under conjugation and consists of $k-1$ roots of modulus smaller than $\rho$ and $h-k-1$ roots of modulus larger than $\rho$. If $F_0$ is an edge, the roots of $P_0$ lie on $-H_1$ by Theorem \ref{thm:alternation}, so $r_1\neq0$ on $H_1$; if $F_h$ is an edge, $r_h\neq\infty$ on $H_{h-1}$; and if a face is a vertex, $P_0$ or $P_h$ has no root at all. For $k=1$, Vieta's formulas give $P_1/P_0=-\sum_\tau\tau^{-1}$ over all roots, with $P_0\neq0$ on $H_1$, and ${\mathcal{T}}$ has $h-2\leq2$ elements of modulus larger than $\rho$, possibly infinite (then $\tau^{-1}=0$). For $k=h-1$, $P_{h-1}/P_h=-\sum_\tau\tau$, with $P_h\neq0$ on $H_{h-1}$, and ${\mathcal{T}}$ has at most two elements of modulus smaller than $\rho$, possibly zero. For $h=4$ and $k=2$, ${\mathcal{T}}=\{r_1,r_4\}$ and $P_2=P_4\,e_2(r_1,\dots,r_4)=(P_4r_4)\cdot e_2/r_4$, where $P_4r_4$ is continuous and without zero on $\gamma$: where $P_4\neq0$ the root $r_4$ is finite and non zero, and where $P_4=0$ the product $P_4r_4$ is to be read as its limit $-P_3$, which does not vanish since two roots cannot tend to infinity at once (Lemma \ref{lem:slice}). In each case Lemma \ref{lem:signchange} writes $P_k$, on $\gamma$, as the product of a continuous function without zero by $Q=X\cos\alpha+Y$, where $X>0$ and $Y$ are the continuous functions given by the lemma ($X=2/\rho$, $Y=\sum_{\mathcal{T}}\tau^{-1}$ for $k=1$; $X=2\rho$, $Y=\sum_{\mathcal{T}}\tau$ for $k=h-1$; $X=2\rho(1+s/R)$, $Y=\rho^2/R+s$ for $h=4$, $k=2$), and $|Y|<X$ on $\gamma$. By Lemmas \ref{lem:gaparg} and \ref{lem:ends}, at each end of $\gamma$ the angle $\alpha$ tends to $\alpha_e\in\{0,\pi\}$; put $\sigma_e=\cos\alpha_e$. We claim that $Q$ has the sign $\sigma_e$ near that end. Normalize by $\rho$: as $t$ tends to the end, the quotients $\tau/\rho$, $\tau\in {\mathcal{T}}$, converge in $\mathbb{C}\cup\{\infty\}$, by continuity at a finite end and by the Newton--Puiseux expansion of Lemma \ref{lem:ends} at an infinite end, to limits $\vartheta$ with $|\vartheta|\leq1$ for the $k-1$ small roots and $|\vartheta|\geq1$ for the others. At a finite end no limit has $|\vartheta|=1$, by Lemma \ref{lem:slice}. At an infinite end a limit with $|\vartheta|=1$ comes from a root attached to the same multiple root $\tau_0$ of the same edge polynomial as $\varrho$, because the roots of an edge polynomial are real of one sign, so that $\vartheta=\sigma_e$. Consider the limit of $Q/X$, which is $\sigma_e+\lim Y/X$. For $k=1$, $Y/X=\frac\rho2\sum_{\mathcal{T}}\tau^{-1}$ tends to $\frac12\sum\vartheta^{-1}$, a sum of at most two terms, each equal to $\sigma_e/2$ when $\vartheta=\sigma_e$ and of absolute value smaller than $1/2$ otherwise; so $\sigma_e\lim Q/X>0$. The case $k=h-1$ is identical. For $h=4$, $k=2$, let $u=\lim\rho/R$ and $v=\lim s/\rho$, both in $[-1,1]$; then $\lim Q/\rho=2\sigma_e(1+uv)+u+v$ and
$$\sigma_e\lim Q/\rho=(1+\sigma_eu)(1+\sigma_ev)+(1+uv) .$$
Both terms are non negative, and they vanish simultaneously only if $uv=-1$ and one of $u$, $v$ equals $-\sigma_e$, which is excluded since limits of modulus one equal $\sigma_e$. This proves the claim. Since $\alpha$ is monotone, the two ends of $\gamma$ have $\sigma_e=1$ and $\sigma_e=-1$, so $Q$ takes both signs on $\gamma$. By the intermediate value theorem $P_k$ vanishes in $\gamma$.
\end{proof}

\section{Lattice width two in general: isolated double points and the middle row}\label{sec:width2general}

In this section $h=2$, $\tilde f=A+By_2+Cy_2^2$ as in Section \ref{sec:slices}, and $\Delta$ is arbitrary. Let $a,b,c$ be the smallest exponents of $A,B,C$ and $A_0,B_0,C_0$ the corresponding coefficients, and let $k_{\min}$ be the smallest first coordinate of a lattice point of $\Delta$ on the middle line, in the adapted coordinates. The left end of the middle line is of boundary type if the point $(k_{\min},1)$ lies on $\partial\Delta$, and of interior type otherwise. In the interior case the left boundary of $\Delta$ near the middle line is a single edge from $(a,0)$ to $(c,2)$ with $a+c$ odd and $k_{\min}=(a+c+1)/2$; this edge has primitive vector $(c-a,2)$ and lattice length one. The right end is treated symmetrically.

\begin{lemma}\label{lem:width2ends}
Assume $Z\neq\emptyset$ and let $H=H_1$. If the left end is of interior type, then $B^2-4AC<0$ for small $t$ on $H$, $B^2-4AC>0$ for small $t$ on $-H$, and on $H$ the argument of the root $\varrho$ tends to $\pi/2$ as $t\to0$. If the left end is of boundary type, then either $r_1$ and $r_2$ are real for small $t$ on $H$, or they are conjugate for small $t$ and $\arg\varrho$ tends to $0$ or $\pi$.
\end{lemma}

\begin{proof}
In the interior case $2b\geq2k_{\min}=a+c+1$, so the discriminant $D=B^2-4AC$ equals $-4A_0C_0 y_1^{a+c}(1+o(1))$, which has opposite signs on the two half lines since $a+c$ is odd; it is negative on $H$ because $Z\subset H$ by Theorem \ref{thm:alternation}. On $H$ the roots are $(-B\pm i\sqrt{-D})/(2C)$, and $|B|/\sqrt{|D|}$ is of order $t^{b-(a+c)/2}\to0$, so $\arg\varrho\to\pi/2$. In the boundary case, either $(k_{\min},1)$ is a vertex, so that $2b<a+c$ and $D=B_0^2y_1^{2b}(1+o(1))>0$, or it lies inside an edge from $(a,0)$ to $(c,2)$ of lattice length two, so that $2b=a+c$ and $D=(B_0^2-4A_0C_0)y_1^{2b}(1+o(1))$, where $A_0+B_0\tau+C_0\tau^2$ is the edge polynomial; it has real roots, so $B_0^2-4A_0C_0\geq0$, with equality only for a double root $\tau_0$, in which case both roots are $y_1^{(a-c)/2}\tau_0(1+o(1))$ and $\arg\varrho\to\arg(\varsigma^{(a-c)/2}\tau_0)\in\{0,\pi\}$.
\end{proof}

\begin{theorem}\label{thm:middlesign}
Assume that $\mathbb{R}V$ satisfies Definition \ref{def:harnack}, possibly with isolated double points, and that $\Delta$ has lattice width two in the direction $n$. Assume moreover that both ends of the middle line are of interior type, that $g\geq1$, and that $F_0$ is an edge. Let $\varsigma$ be the sign of $H$, let $p_L$ be the unique point of $\mathbb{R}\overline V$ on the toric divisor of the left edge, and let $s_L\in\{1,-1\}$ be the sign of the second coordinate $y_2$ on the arc of $\mathbb{R}\overline V$ which joins $p_L$ to the toric divisor of $F_0$ without meeting other toric divisors. Then
$$\sgn(B_0)=s_L\,\sgn(C_0)\,(-\varsigma)^{b+c} .$$
The sign $s_L$ is an invariant of the isotopy type of $\mathbb{R}\overline V$, while the boundary coefficients do not determine $\sgn(B_0)$: the polynomial $\tilde f(y_1,-y_2)$ also defines a Harnack curve, has the same boundary coefficients, the opposite middle row, and the opposite invariant $s_L$.
\end{theorem}

\begin{proof}
By Lemma \ref{lem:width2ends}, for small $t$ on $-H$ the discriminant is positive and dominated by $-4AC$, so the roots are $m\pm R$ with $m=-B/(2C)$ real and $R=\sqrt D/(2|C|)>|m|$. The root of smaller modulus is $r_1=m-\sgn(m)R$, whose sign is $-\sgn(m)=\sgn(B/C)$. For small $t$ on $-H$, $\sgn B=(-\varsigma)^b\sgn B_0$ and $\sgn C=(-\varsigma)^c\sgn C_0$, so $\sgn r_1=(-\varsigma)^{b+c}\sgn(B_0C_0)$. The roots of $A$ lie on $-H$ by Theorem \ref{thm:alternation}, since $Z\neq\emptyset$ and $F_0$ is an edge; let $t_1$ be the smallest modulus of a root of $A$. On $(0,t_1)\cap(-H)$ the root $r_1$ is real (since $Z\cap(-H)=\emptyset$), finite and non zero, so it has a constant sign, and it tends to $0$ at $t_1$ while it tends to $p_L$ as $t\to0$, because both roots tend to the unique point of $\overline V$ on the divisor of the left edge, which has lattice length one. The curve $\{(-\varsigma t,r_1(-\varsigma t)):0<t<t_1\}$ is therefore the arc of $\mathbb{R}\overline V$ joining $p_L$ to the divisor of $F_0$, and $s_L=\sgn r_1$, which gives the formula. This arc lies in one quadrant and joins two consecutive points of $\mathbb{R}\overline V\cap\mathbb{R}D$ along the component $C$ of Definition \ref{def:harnack}; an isotopy of $\mathbb{R}X_\Delta$ preserving each $\mathbb{R}D_j$ preserves the quadrants, the divisors and the order of these points along $C$, hence $s_L$. Finally $(y_1,y_2)\mapsto(y_1,-y_2)$ preserves the real torus, the logarithmic map and each toric divisor, so it maps Harnack curves to Harnack curves; it changes the sign of the middle row and of $s_L$ and, since all boundary lattice points lie on the lines $\langle n,\cdot\rangle\in\{c_n,c_n+2\}$, it does not change the boundary coefficients.
\end{proof}

\begin{remark}\label{rem:middlesignother}
If $F_0$ is a vertex, then $F_2$ is an edge, since the two side edges are distinct, and the same argument with the root $r_2$ and the arc joining $p_L$ to the divisor of $F_2$ gives $\sgn(B_0)=-s'_L\sgn(C_0)(-\varsigma)^{b+c}$, where $s'_L$ is the sign of $y_2$ on that arc. In the interior case the signs are not determined by the boundary coefficients alone, which shows that the isotopy type is a necessary part of the hypothesis in the last assertion of Theorem \ref{thm:main}.

If one end of the middle line is of boundary type, the middle row contains a boundary lattice point, and by Theorem \ref{thm:width2} the signs of the middle row are $\sgn(a_{k1})=\sigma_1(-\varsigma)^k$, where $\varsigma$ is the sign of $H$; so they are determined by the boundary signs and by $\varsigma$. The sign $\varsigma$ is determined by the boundary signs when $F_0$ or $F_2$ is an edge, since then $\epsilon_0=-\varsigma$ or $\epsilon_2=-\varsigma$ by Theorem \ref{thm:width2}, or when the middle row has an even number of lattice points, since the ratio of its two extreme coefficients is $(-\varsigma)^{k_{\max}-k_{\min}}$. It is not determined by the boundary coefficients in general. For instance, for $\Delta=\conv\{(\pm1,0),(0,\pm1)\}$, of lattice width two in the direction $(0,1)$, with faces $F_0=\{(0,-1)\}$ and $F_2=\{(0,1)\}$, and $c>4$, the polynomials
$$z_1+z_1^{-1}+z_2+z_2^{-1}-c\qquad\text{and}\qquad z_1+z_1^{-1}+z_2+z_2^{-1}+c$$
are both non singular Harnack polynomials, the first by Theorem \ref{cn:thm:nonempty}, with $m(b)=4$, and the second because it is the image of the first under $z\mapsto-z$ followed by multiplication by $-1$. They have the same boundary coefficients, hence the same edge polynomials and the same signs $\epsilon_j$, and opposite interior coefficients.

However, $\varsigma$ is always an invariant of the isotopy type of $\mathbb{R}\overline V$ when $g\geq1$. Indeed, by Lemma \ref{lem:objects} every oval and every isolated double point of $\mathbb{R}\overline V$ gives an object of level one, which lies over $H$; so $\varsigma$ is the sign of $y_1$ on any oval or isolated double point. The map $\Phi$ maps the quadrants of $(\mathbb{R}^*)^2$ bijectively onto the quadrants, and an isotopy of $\mathbb{R}X_\Delta$ preserving each $\mathbb{R}D_j$ preserves each quadrant, so the quadrant containing an oval, hence $\varsigma$, is an isotopy invariant. In the example above the oval lies in the quadrant $\{z_1>0,z_2>0\}$ for the first polynomial and in $\{z_1<0,z_2<0\}$ for the second, in accordance with Theorem \ref{thm:readsigns}. Together with Theorem \ref{thm:width2signs}, its proof, Theorem \ref{thm:middlesign} and the first part of this remark, this shows that, in lattice width two with $g\geq1$, the signs of all the coefficients are determined by the isotopy type of $\mathbb{R}\overline V$ and by the sign of one coefficient: the face rows have the signs $\sigma_0\varsigma^k$, and the middle row is determined by a boundary coefficient and $\varsigma$ when it contains a boundary lattice point, and by Theorem \ref{thm:middlesign} or the first part of this remark otherwise.
\end{remark}

The results above give the support statement and the signs along every lattice line parallel to the faces $F_0$ and $F_2$. To obtain the global sign formula one also needs the compatibility of the signs of the two face rows, which we now prove.

\begin{lemma}\label{lem:facesigns}
Assume that $\mathbb{R}V$ satisfies Definition \ref{def:harnack}, possibly with isolated double points, that $\Delta$ has lattice width two in the direction $n$, and that $g\geq1$. Let $\varsigma$ be the sign of the half line $H=H_1$. Then $A(\zeta)C(\zeta)>0$ for every $\zeta\in H$. Equivalently, writing $A=\sum_ka_{k0}y_1^k$ and $C=\sum_ka_{k2}y_1^k$, one has $\sgn(a_{k0}a_{k'2})=\varsigma^{k'-k}$ for all $k$, $k'$ in the supports of $A$ and $C$.
\end{lemma}

\begin{proof}
Since $g\geq1$, Lemma \ref{lem:objects} gives an object of level one, so $Z=Z_1\neq\emptyset$ and $H$ is defined. The roots of $A$ and $C$ in $\mathbb{C}^*$ are real, and they lie on $-H$: when $F_0$ is an edge its roots have the sign $\epsilon_0=-\varsigma$ by Theorem \ref{thm:alternation}, and similarly for $F_2$, while a face which is a vertex gives a monomial. So $A$ and $C$ do not vanish on $H$ and have a constant sign there. Moreover, by Proposition \ref{cn:prop:equality} applied to the polynomials $y_1^{-a}A$ and $y_1^{-c}C$, whose roots have the sign $-\varsigma$, the ratio of two consecutive coefficients of $A$ or of $C$ has the sign $\varsigma$, so that all the terms of $A(\varsigma t)=\sum_ka_{k0}\varsigma^kt^k$ have the sign of $a_{k0}\varsigma^k$, for any $k$, and the same holds for $C$. It therefore suffices to find one point of $H$ where $AC>0$.

Let $o$ be an object of level one on $H$, which exists by Lemma \ref{lem:objects} since $o_1\geq g\geq1$. If $o$ is an interior piece $(t_0,t_1)$, then for $t\in(t_0,t_1)$ the roots $r_1$ and $r_2$ of $\tilde f(\varsigma t,\cdot)$ are real, distinct, finite and non zero by Lemma \ref{lem:labels}; they are equal at $t_0$, so they have the same sign near $t_0$, and since they never vanish nor become infinite on the piece, they have the same sign on all of it. Hence $A(\varsigma t)/C(\varsigma t)=r_1r_2>0$ there. If $o$ is a node at $\varsigma t$, the polynomial $\tilde f(\varsigma t,\cdot)$ has a real double root, so its discriminant vanishes, $B(\varsigma t)^2=4A(\varsigma t)C(\varsigma t)$, and since $A$ and $C$ do not vanish on $H$ this gives $A(\varsigma t)C(\varsigma t)>0$. In both cases $AC>0$ at a point of $H$, hence on $H$, and $\sgn(a_{k0}\varsigma^k)\sgn(a_{k'2}\varsigma^{k'})=1$, which is the second formulation.
\end{proof}

\begin{theorem}\label{thm:width2signs}
Assume that $\mathbb{R}V$ satisfies Definition \ref{def:harnack}, possibly with isolated double points, that $\Delta$ has lattice width two in the direction $n$, and that $g\geq1$. Then there are a sign $s$ and a homomorphism $\chi:\mathbb{Z}^2\to\{1,-1\}$ such that $\sgn(a_\alpha)=s\chi(\alpha)(-1)^{\alpha_1\alpha_2}$ for every $\alpha\in\Delta\cap\mathbb{Z}^2$.
\end{theorem}

\begin{proof}
By Theorem \ref{thm:steep}, $\supp(f)=\Delta\cap\mathbb{Z}^2$. We first observe that the class of sign distributions of the form $s\chi(\alpha)(-1)^{\alpha_1\alpha_2}$ is invariant under the affine automorphisms of $\mathbb{Z}^2$. Indeed, for $M=\begin{pmatrix}a&b\\c&d\end{pmatrix}\in GL_2(\mathbb{Z})$ we have $(M\alpha)_1(M\alpha)_2=ac\alpha_1^2+(ad+bc)\alpha_1\alpha_2+bd\alpha_2^2$, which is congruent modulo two to $\alpha_1\alpha_2+ac\alpha_1+bd\alpha_2$, since $\alpha_i^2\equiv\alpha_i$ and $ad+bc\equiv ad-bc=\pm1$; and $(\alpha_1+p_1)(\alpha_2+p_2)=\alpha_1\alpha_2+p_2\alpha_1+p_1\alpha_2+p_1p_2$. In both cases the difference is an affine function modulo two, which is absorbed in $s$ and $\chi$. So we may work in the adapted coordinates of Section \ref{sec:slices}, in which the lattice points are $(k,j)$, $j\in\{0,1,2\}$, and the coefficient at $(k,j)$ is the coefficient of $y_1^ky_2^j$ in $\tilde f$.

Let $\varsigma$ be the sign of $H$, as in Lemma \ref{lem:facesigns}. By that lemma and its proof there is a sign $\sigma_0$ with $\sgn(a_{k0})=\sigma_0\varsigma^k$ and $\sgn(a_{k2})=\sigma_0\varsigma^k$ for all $k$ in the supports. On the middle row, if $q$ is not constant its roots have the sign $\varsigma$ by Theorem \ref{thm:width2} and Lemma \ref{lem:Broots}, so by Proposition \ref{cn:prop:equality} there is a sign $\sigma_1$ with $\sgn(a_{k1})=\sigma_1(-\varsigma)^k$ for all $k$ in the support of $B$; if $q$ is constant the middle row has a single non zero coefficient, at $k_1$ say, and we put $\sigma_1=\sgn(a_{k_11})(-\varsigma)^{k_1}$, so that the same formula holds. Put $s=\sigma_0$ and $\chi(k,j)=\varsigma^k(\sigma_0\sigma_1)^j$, a homomorphism. Then $s\chi(k,0)=\sigma_0\varsigma^k$, $s\chi(k,2)(-1)^{2k}=\sigma_0\varsigma^k$, and $s\chi(k,1)(-1)^k=\sigma_1(-\varsigma)^k$, which are the signs found above.
\end{proof}

\begin{remark}\label{rem:width2complete}
Theorems \ref{thm:steep} and \ref{thm:width2signs} prove Theorem \ref{thm:main}, without dimer models, for all polygons of lattice width two in some direction with at least one interior lattice point, for non singular curves and for curves with isolated double points, and Theorem \ref{thm:boundary}, Theorem \ref{thm:middlesign} and Remark \ref{rem:middlesignother} give the determination of the signs by the isotopy type and one sign in that case. A polygon without interior lattice point has lattice width one, a case treated by Theorem \ref{thm:width1}, whose sign conditions are of the form $s\chi(\alpha)(-1)^{\alpha_1\alpha_2}$ since the two rows alternate with opposite ratios, or is equivalent to $2\Sigma$, for which the statement concerns real conics in maximal position with respect to three lines and is also covered by Section \ref{sec:proof}.
\end{remark}

\section{Widths three and four without the height condition}\label{sec:steep}

We keep the notation of Sections \ref{sec:slices} and \ref{sec:lines}. In the adapted coordinates, the left boundary chain of $\Delta$ is the union of the edges whose inner normal has positive first coordinate, together with the vertices at their ends; an edge of this chain going from height $j_0$ to height $j_1>j_0$ has primitive vector $(d,m)$ with $m\geq1$, its height increment, and lattice length $(j_1-j_0)/m$. The right boundary chain is defined symmetrically. For $1\leq j\leq h-1$, the line $\{\langle n,\cdot\rangle=c_n+j\}$ meets $\Delta$ in a segment; if it contains lattice points, its leftmost lattice point is of boundary type when it lies on $\partial\Delta$ and of interior type otherwise, and similarly on the right. We let $\beta_j\in\{0,1,2\}$ be the number of extreme lattice points of boundary type, and $I_j$ the number of interior lattice points of $\Delta$ on the line, so that $I_j=\bar\ell_j+1-\beta_j$. A point of interior type occurs exactly when the chain crosses the line inside an edge of height increment $m\geq2$, at a point which is not a lattice point.

\begin{lemma}\label{lem:puiseux}
As $y_1\to0$, the roots of $\tilde f(y_1,\cdot)$ split into groups attached to the edges of the left chain: an edge with primitive vector $(d,m)$ and edge polynomial $p_E(\tau)$ contributes, for each root $\tau_i$ of $p_E$ counted with multiplicity, $m$ roots $w$ with $w^m=\tau_iy_1^{-d}(1+o(1))$, all of modulus $|\tau_i|^{1/m}|y_1|^{-d/m}(1+o(1))$. Groups attached to different edges have moduli of different orders, ordered as the heights of the edges.
\end{lemma}

\begin{proof}
Along an edge from $(k_0,j_0)$ with primitive vector $(d,m)$, the monomials are $y_1^{k_0+ds}y_2^{j_0+ms}$, so the truncation is $y_1^{k_0}y_2^{j_0}p_E(y_1^dy_2^m)$. This is the classical Newton--Puiseux theorem applied to the Newton polygon of $\tilde f$ with respect to $y_1$; the order of a group is the slope of its edge.
\end{proof}

\begin{lemma}\label{lem:boundaryend}
Let $1\leq k\leq h-1$ and assume that the leftmost lattice point of $\Delta$ on the line $k$ is of boundary type. Assume moreover that if this point lies in the relative interior of an edge with height increment $m\geq2$, the edge polynomial of that edge has only simple roots. Then on $H_k$ either the roots $r_k$, $r_{k+1}$ are real and distinct for small $t$, or they are conjugate for small $t$, the gap reaching $t=0$ comes from a multiple root $\tau_0$ of the edge polynomial of an edge with height increment one, and $\arg\varrho\to\arg(\varsigma_k^{-d}\tau_0)\in\{0,\pi\}$.
\end{lemma}

\begin{proof}
By Lemma \ref{lem:puiseux}, if the point is a vertex of the chain, $r_k$ is the last root of the group of the edge below it and $r_{k+1}$ the first root of the group of the edge above, so their moduli are of different orders and they are not conjugate for small $t$; by Lemma \ref{lem:labels} they are then real. If the point lies inside an edge of height increment $m$, the heights of the lattice points of the edge are congruent to $j_0$ modulo $m$, so $r_k$ is the last root of the subgroup attached to a root $\tau_i$ and $r_{k+1}$ the first root of the subgroup attached to the next root $\tau_{i+1}$ in the order of moduli. If $\tau_i\neq\tau_{i+1}$, these roots of $p_E$ are real of one sign by Theorem \ref{thm:boundary}, so $|\tau_i|\neq|\tau_{i+1}|$, the moduli of $r_k$, $r_{k+1}$ are asymptotically distinct, and they are real. If $\tau_i=\tau_{i+1}$, the assumption forces $m=1$, and Lemma \ref{lem:ends} applies.
\end{proof}

\begin{theorem}\label{thm:steep}
Assume that $\mathbb{R}V$ satisfies Definition \ref{def:harnack}, possibly with isolated double points, and that $\Delta$ has lattice width $h\leq4$ in the direction $n$. If $h=4$, assume that every side edge of $\Delta$ with height increment two and lattice length two has an edge polynomial with simple roots. Then $\supp(f)=\Delta\cap\mathbb{Z}^2$, and for every line $1\leq k\leq h-1$ containing an interior lattice point of $\Delta$, that is with $I_k\geq1$, the polynomial $q_k$ has degree $\bar\ell_k$ and $\bar\ell_k$ simple real roots, all of the sign $\varsigma_k$, with $\varsigma_{k+1}=-\varsigma_k$ when both lines $k$ and $k+1$ contain interior lattice points. A line with $I_k=0$ consists of at most two boundary lattice points.
\end{theorem}

\begin{proof}
Edges with height increment $m\geq2$ and lattice length at least two have height at least $2m\geq4$, so in width $h\leq4$ the only such edges have $m=2$, length two and $h=4$; for all other edges the simplicity assumption of Lemma \ref{lem:boundaryend} is empty or is the assumption of the theorem. Fix $k$ with $o_k\geq1$. On $H_k$, by Lemma \ref{lem:labels}, the roots $r_k$ and $r_{k+1}$ are everywhere real or conjugate, so along $(0,\infty)$ there is, starting from $t=0$, an end region which is either a piece reaching $t=0$ or a gap reaching $t=0$, then the objects of level $k$ separated by gaps, and an end region at $t=\infty$; pieces which are not interior can only reach $0$ or $\infty$. The $o_k-1$ gaps between consecutive objects have finite ends with limits of $\arg\varrho$ in $\{0,\pi\}$, so each contains a root of $P_k$ by Lemma \ref{lem:rootingap}, whose proof only uses the ends. If the left end of the line $k$ is of boundary type, Lemma \ref{lem:boundaryend} shows that the gap adjacent on the left to the first object has limits in $\{0,\pi\}$ at both ends: its left end is either the fold ending a piece which reaches $t=0$, or $t=0$ itself with a limit given by a multiple root of an edge polynomial of height increment one, the case covered by the proof of Lemma \ref{lem:rootingap}. So it contains a root of $P_k$. The same holds at the right end. Therefore $q_k$ has at least $o_k-1+\beta_k$ distinct real roots of sign $\varsigma_k$, and since $\deg q_k\leq\bar\ell_k$, we obtain $o_k\leq\bar\ell_k+1-\beta_k=I_k$. This also holds when $o_k=0$. For a line without lattice points, $P_k\equiv0$, and there is no object: an object of level $k$ has an adjacent gap with a finite end at the object, and by the proof of Lemma \ref{lem:rootingap}, near that end $P_k$ is the product of a continuous function without zero and of a function $Q$ with the non zero sign $\sigma_e$, so that $P_k$ does not vanish identically. All interior lattice points of $\Delta$ lie on the lines $1\leq k\leq h-1$, so $g=\sum_kI_k$, and Lemma \ref{lem:objects} gives $g\leq\sum_ko_k\leq\sum_kI_k=g$. Hence $o_k=I_k$ for every $k$. For a line with $I_k\geq1$, $q_k$ has at least $I_k-1+\beta_k=\bar\ell_k\geq\deg q_k$ distinct real roots of sign $\varsigma_k$; thus $\deg q_k=\bar\ell_k$, the extreme exponents of $P_k$ are the extreme lattice points of the line, all roots are real, simple and of sign $\varsigma_k$, and Proposition \ref{cn:prop:equality} shows that every lattice point of the line is in the support. A line with $I_k=0$ consists of at most two boundary lattice points, which are in the support by Theorem \ref{thm:boundary}.
\end{proof}

\begin{remark}\label{rem:unimodsigns}
Assume moreover that $\Delta$ is unimodular in height along $n$. Then the extreme lattice points of every line are boundary points, every line with $\bar\ell_k\geq2$ contains an interior lattice point, and Theorem \ref{thm:steep} says that $q_k$ has $\bar\ell_k$ simple real roots of the sign $\varsigma_k$, so that the ratio of two consecutive coefficients on the line $k$ has the sign $-\varsigma_k$. Since the extreme lattice points are boundary points, $\bar\ell_k$ is the length of the segment $\Delta\cap\{\langle n,\cdot\rangle=c_n+k\}$ in the adapted coordinates, a concave function of $k\in[0,h]$; hence the indices $k$ with $\bar\ell_k\geq2$ form an interval, and $\varsigma_{k+1}=-\varsigma_k$ for consecutive such lines. Consequently the signs of all the coefficients of $f$ are determined by the sign of any one of them, by the signs $\epsilon_1,\dots,\epsilon_m$ of Theorem \ref{thm:boundary} and by the line signs $\varsigma_k$. If $F_0$ is an edge and some line has $\bar\ell_k\geq2$, then $\bar\ell_1\geq2$, by concavity and integrality, since the length of $F_0$ is at least one, and $\varsigma_1=-\epsilon_{F_0}$ by Theorem \ref{thm:alternation}, where $\epsilon_{F_0}$ is the sign of Theorem \ref{thm:boundary} attached to the edge $F_0$; similarly for $F_h$. If $\bar\ell_k$ is odd for some $k$ with $\bar\ell_k\geq2$, the ratio of the two extreme coefficients of the line $k$, which are boundary coefficients, is $(-\varsigma_k)^{\bar\ell_k}=-\varsigma_k$. In these cases the line signs, hence the signs of all the coefficients, are determined by the sign of one coefficient and by $\epsilon_1,\dots,\epsilon_m$; this is not so in general (Remark \ref{rem:middlesignother}).
\end{remark}

\section{The derivative in lattice width three}\label{sec:derivative3}

In this section $h=3$, $\Delta$ is unimodular in height along $n$, and we assume that the polynomials of the side edges of $\Delta$ have only simple roots and that $\bar\ell_1\geq2$ and $\bar\ell_2\geq2$; then Theorem \ref{thm:steep} applies to both intermediate lines, $q_1$ and $q_2$ have $\bar\ell_1$ and $\bar\ell_2$ simple real roots, on $H_1$ and $H_2=-H_1$, the roots of $P_0$ lie on $H_2$ when $F_0$ is an edge, and those of $P_3$ on $H_1$ when $F_3$ is an edge. We write $W$ for the curve defined by
$$p_W(y_1,y_2)=y_2^{-1}R_{F_0}\tilde f=P_1+2P_2y_2+3P_3y_2^2 ,$$
whose Newton polygon is $\Delta_W=\conv(\Delta\cap\mathbb{Z}^2\setminus F_0)$ translated, by Theorem \ref{thm:steep}; it has lattice width two, its middle polynomial is $2P_2$, its faces carry $P_1$ and $3P_3$, and its side edges are the parts of the side chains of $\Delta$ between the heights one and three. The interior lattice points of $\Delta_W$ are those of $\Delta$ on the line two, so $g_W=I_2=\bar\ell_2-1\geq1$. The cases $\bar\ell_1=1$ or $\bar\ell_2=1$, in which Theorem \ref{thm:steep} gives no information on the location of the root of $P_1$ or $P_2$, are not covered by the arguments of this section. For a real $\zeta$, the roots of $p_W(\zeta,\cdot)$ are the critical points of the cubic $\tilde f(\zeta,\cdot)$.

\begin{lemma}[Laguerre; see \cite{RS}]\label{lem:laguerre}
Let $p(\tau)$ be a real polynomial of degree $d\geq1$ with $p(0)\neq0$ whose roots are real and of one sign $\sigma$, and let $c>0$. Then $\tau p'(\tau)+cp(\tau)$ has degree $d$ and only real roots of sign $\sigma$, which are simple if those of $p$ are. Also $p'$ has only real roots of sign $\sigma$, simple if those of $p$ are.
\end{lemma}

\begin{proof}
Put $\tau=\sigma u$ and $\tilde p(u)=p(\sigma u)$, with roots $0<u_1\leq\dots\leq u_d$. The function $F(u)=u^c\tilde p(u)$ on $[0,\infty)$ vanishes at $0$ and at the $u_i$, so by Rolle's theorem and the count of multiplicities $F'$ has $d$ zeros in $(0,u_d]$, and $uF'(u)u^{-c}=u\tilde p'(u)+c\tilde p(u)$ has degree $d$ with leading coefficient $(d+c)$ times that of $\tilde p$. The statement on $p'$ is Rolle's theorem.
\end{proof}

\begin{lemma}\label{lem:Wsides}
The polynomials of the side edges of $\Delta_W$ have only simple real roots of one sign, and so does the face polynomial $P_1$; the face polynomial $P_3$ has only real roots of one sign, possibly multiple. Consequently $\overline W$ meets the toric boundary of $X_{\Delta_W}$ only at real points, transversally on the side divisors and on the bottom divisor, and $\overline W$ is smooth at its points on the top divisor.
\end{lemma}

\begin{proof}
A side edge of $\Delta_W$ is contained in a side edge $E$ of $\Delta$, with polynomial $p_E(\tau)=\sum_s a_s\tau^s$, $s$ indexing the lattice points of $E$ of heights $j_0+s$. The coefficients of $R_{F_0}f$ on $E$ are $(j_0+s)a_s$, so the polynomial of the corresponding edge of $\Delta_W$ is $\tau p_E'+j_0p_E$ if $j_0\geq1$ and $p_E'$ if $j_0=0$, up to a power of $\tau$. Lemma \ref{lem:laguerre} applies. The roots of $P_1$ are simple and real of one sign by Theorem \ref{thm:steep}, since $\bar\ell_1\geq2$, and those of $P_3$ are real of one sign by Theorem \ref{thm:boundary}. At a point of $\overline W$ on the top divisor, with local coordinate $w=1/y_2$ and equation $P_1w^2+2P_2w+3P_3=0$, the derivative with respect to $w$ at $w=0$ is $2P_2$, which does not vanish at the roots of $P_3$, since these lie on $H_1$ and the roots of $P_2$ on $H_2$; so $\overline W$ is smooth there.
\end{proof}

\begin{lemma}\label{lem:WatP2}
Let $\zeta\in H_2$ be a root of $P_2$. Then $P_1(\zeta)/P_3(\zeta)>0$, so the two roots of $p_W(\zeta,\cdot)$ are non real and conjugate.
\end{lemma}

\begin{proof}
By the proof of Theorem \ref{thm:steep}, $\zeta$ lies in a gap of level two, so the roots of $\tilde f(\zeta,\cdot)$ are $r_1$ real with $|r_1|<\rho$ (possibly $r_1=0$) and $\rho e^{\pm i\alpha}$ with $\alpha\in(0,\pi)$; $P_3(\zeta)\neq0$ since the roots of $P_3$ are on $H_1$. By Vieta, $P_2/P_3=-(r_1+2\rho\cos\alpha)=0$, so $r_1=-2\rho\cos\alpha$ and $|\cos\alpha|<1/2$, and $P_1/P_3=e_2=2\rho r_1\cos\alpha+\rho^2=\rho^2(1-4\cos^2\alpha)>0$. At $\zeta$ the middle coefficient of $p_W$ vanishes and $p_W(\zeta,y_2)=P_1+3P_3y_2^2$, whose roots are $\pm i\sqrt{P_1/(3P_3)}$.
\end{proof}

\begin{lemma}\label{lem:Wirred}
The polynomial $p_W$ is irreducible and $\mathbb{R}\overline W$ has at most $g_W+1$ connected components, isolated points included.
\end{lemma}

\begin{proof}
A factorization of a polynomial of degree two in $y_2$ either has a factor depending on $y_1$ only, which would be a common root of $P_1$ and $P_2$, impossible since their roots lie on opposite half lines, or splits $p_W$ into two factors of degree one in $y_2$; then both roots of $p_W(\zeta,\cdot)$ are real for every real $\zeta$, contradicting Lemma \ref{lem:WatP2} ($\bar\ell_2\geq2$ gives a root of $P_2$). It remains to exclude a factorization $p_W=\lambda h\bar h$ over $\mathbb{C}$ with $h$ of degree one in $y_2$ and not real. In that case $\mathbb{R}W\subset V(h)\cap V(\bar h)$ would be finite; but by Lemma \ref{lem:Wsides}, $\overline W$ meets the side divisors at real points which are simple roots of the side edge polynomials, through which pass smooth real branches of $\overline W$, so that $\mathbb{R}W$ is infinite. For an irreducible real curve whose closure has arithmetic genus $p_a$, the number of components of the real part is at most $g_{\rm geo}+1$ plus the number of isolated real singular points, by Harnack's inequality applied to the normalization, and each singular point lowers the geometric genus by at least one, so the total is at most $p_a+1$; by Khovanskii's theorem $p_a=g_W$.
\end{proof}

\begin{theorem}\label{thm:derivative3}
Assume $h=3$, that $\Delta$ is unimodular in height along $n$, that the side edge polynomials of $\Delta$ have simple roots, that $\bar\ell_1\geq2$ and $\bar\ell_2\geq2$, and that $\mathbb{R}V$ satisfies Definition \ref{def:harnack}, possibly with isolated double points. Then the real zero locus of $R_{F_0}f$ is a non singular Harnack curve with Newton polygon $\Delta_{F_0}$. The same holds for $R_{F_3}f$. In particular Conjecture \ref{conj:rolle} holds for the faces of $\Delta$ orthogonal to $n$.
\end{theorem}

\begin{proof}
We first produce $g_W$ ovals of $W$ over $H_2$. On $H_2$ the cubic $\tilde f(\zeta,\cdot)$ has only real roots outside the gaps of level two, because $Z_1\cap H_2=\emptyset$; there its critical points are real, by Rolle's theorem, so the gaps of $W$ on $H_2$, where the roots of $p_W$ are conjugate, are contained in the gaps of level two of $\tilde f$. By the proof of Theorem \ref{thm:steep}, the gaps of level two of $\tilde f$ are the $o_2+1=\bar\ell_2$ intervals separated by the $o_2=I_2=\bar\ell_2-1$ objects of level two, each of them containing a root of $P_2$, at which $W$ has conjugate roots by Lemma \ref{lem:WatP2}. Hence each object of level two of $\tilde f$ lies in a maximal interval of $H_2$ on which the roots of $p_W$ are real, and this interval is bounded on both sides by gaps of $W$, so that its ends are double roots of $p_W$. On this interval the roots of $p_W$ are finite and non zero, since the roots of $P_1$ and $P_3$ lie on $H_1$, and the real points of $W$ over its closure form a closed curve disjoint from the toric boundary; when the object is an isolated double point of $V$, the critical point equal to the double root and the other critical point are distinct real numbers, so the interval has positive length. The real points of $W$ over the closure of such an interval form a compact connected set, which is a union of connected components of $\mathbb{R}\overline W$, possibly with singular points at double roots of $p_W$ inside the interval; these are excluded at the end of this paragraph, by the count of components. Distinct objects are separated by a gap of $W$, so we obtain $g_W$ distinct ovals, and moreover a component of $\mathbb{R}\overline W$ meeting the toric boundary, since $\overline W$ meets it in real points by Lemma \ref{lem:Wsides}. By Lemma \ref{lem:Wirred}, these are all the components, there is no isolated real point, and $\overline W$ is non singular in the torus: a singular point would lower the bound of Lemma \ref{lem:Wirred} below the number of components already found.

We now show that $W$ has no gap on $H_1$. If it had one, the component structure would be as follows. Near $t=0$ and $t=\infty$, the roots of $p_W$ on both half lines are real, by Lemmas \ref{lem:Wsides} and \ref{lem:puiseux}, and the side divisors of $\Delta_W$, whose edges have height increment one, are crossed by $\mathbb{R}\overline W$ at points where the sign of $y_1$ changes, since their inner normals have odd first coordinate. Let $t_-$ be the smallest modulus of a point of a gap of $W$ on $H_1$ and $s_-$ the smallest modulus of a point of a gap of $W$ on $H_2$, which exists since $\bar\ell_2\geq2$. The real points of $W$ over $\{t<t_-\}\cap H_1$ and over $\{t<s_-\}\cap H_2$ form two end pieces, each made of two real roots joined by the fold at $t_-$, respectively $s_-$, and glued to each other through the points of $\mathbb{R}\overline W$ on the left side divisors; they form a closed curve $K_-$, which is a component of $\mathbb{R}\overline W$. Symmetrically, with the largest moduli $t_+$ and $s_+$ of points of gaps on $H_1$ and $H_2$, we obtain a component $K_+$ through the right side divisors. The component $K_-$ contains no point of the right side divisors, so $K_-\neq K_+$, and both are distinct from the $g_W$ ovals found above, which lie over $H_2$ strictly between two gaps of $W$ and do not meet the toric boundary. This gives at least $g_W+2$ components, contradicting Lemma \ref{lem:Wirred}. Hence the roots of $p_W$ are real on $H_1$, and distinct since $W$ is non singular and a double root with real roots on both sides would be a singular point.

Finally we check the arcs of Definition \ref{def:harnack} for $W$. On $H_1$ the two real roots of $p_W$ never have opposite values, since their sum $-2P_2/(3P_3)$ does not vanish there, the roots of $P_2$ lying on $H_2$; so they have distinct moduli, and the root $c_1$ of smaller modulus and the root $c_2$ of larger modulus are continuous on $H_1$. The root $c_1$ vanishes exactly at the roots of $P_1$, all on $H_1$, and $c_2$ becomes infinite exactly at the roots of $P_3$, all on $H_1$. As $t\to\infty$ on $H_1$, $c_1$ and $c_2$ tend to points $p_1$, $p_2$ of the right side divisors, through which the curve passes to $H_2$, where near $t=\infty$ the two real roots of $p_W$ form the end piece, joined by the fold bounding the last gap of $W$ on $H_2$. Symmetrically on the left, with points $q_2$, $q_1$. So the component $C_W$ meeting the toric boundary is the union of the graph of $c_1$ over $H_1$, the right end piece, the graph of $c_2$ over $H_1$ and the left end piece, glued at $p_1$, $p_2$, $q_2$, $q_1$. Travelling along $C_W$, one meets the bottom divisor at the roots of $P_1$, then the right side divisors at $p_1$ and $p_2$ in the order of the edges of the right chain, then the top divisor at the roots of $P_3$, then the left side divisors at $q_2$, $q_1$; the intersection multiplicities add up to the lattice lengths, by Lemma \ref{lem:Wsides}, the intersection multiplicity at a point of the top divisor being the multiplicity of the corresponding root of $P_3$. This is the cyclic order of the edges of $\Delta_W$. Together with the count of components, $\mathbb{R}W$ is a non singular Harnack curve. The case of $R_{F_3}f$ follows by the change $y_2\mapsto1/y_2$, which exchanges $F_0$ and $F_3$.
\end{proof}

\section{Line polynomials in every direction}\label{sec:alldirections}

The proofs of Theorems \ref{thm:steep} and \ref{thm:steep} use the bound $h\leq4$ only through Lemma \ref{lem:rootingap}. They give the following statement in every width.

\begin{remark}\label{thm:conditional}
Let $\mathbb{R}V$ satisfy Definition \ref{def:harnack}, possibly with isolated double points, and let $n$ be primitive with lattice width $h$. Assume:
\begin{enumerate}
\item[(a)] for every line $k$ containing lattice points of $\Delta$, if its leftmost, respectively rightmost, lattice point is of boundary type and lies in the relative interior of an edge with height increment $m\geq2$, the edge polynomial of that edge has simple roots;
\item[(b)] for every $k$ with $o_k\geq1$, $P_k\not\equiv0$;
\item[(c)] every gap of level $k$ whose two ends have limits of $\arg\varrho$ in $\{0,\pi\}$ contains a zero of $P_k$ at which $P_k$ changes sign.
\end{enumerate}
Then, for every line $k$ with $I_k\geq1$, $q_k$ has degree $\bar\ell_k$ and $\bar\ell_k$ simple real roots of sign $\varsigma_k$, and $\supp(f)$ contains all lattice points of $\Delta$ on the lines $1\leq k\leq h-1$.
\end{remark}

\begin{proof}
Put $I_k=0$ for a line without lattice points. Fix $k$ with $o_k\geq1$. By (b), $P_k\not\equiv0$, so the line $k$ contains lattice points, and $q_k$ is defined, with $\deg q_k\leq\bar\ell_k$. As in the proof of Theorem \ref{thm:steep}, the $o_k-1$ gaps of level $k$ between consecutive objects have finite ends, with limits of $\arg\varrho$ in $\{0,\pi\}$ by Lemma \ref{lem:gaparg}, and, at an end of the line which is of boundary type, the gap adjacent to the first or last object has limits in $\{0,\pi\}$ at both ends, by Lemma \ref{lem:boundaryend}, which applies by (a). By (c) these $o_k-1+\beta_k$ disjoint gaps contain distinct zeros of $P_k$ on $H_k$, so $o_k-1+\beta_k\leq\bar\ell_k$, that is $o_k\leq I_k$. This also holds when $o_k=0$. All interior lattice points of $\Delta$ lie on the lines $1\leq k\leq h-1$, so with Lemma \ref{lem:objects}, $g\leq\sum_ko_k\leq\sum_kI_k=g$, and $o_k=I_k$ for every $k$. For a line with $I_k\geq1$ we have $o_k\geq1$, so $P_k\not\equiv0$ by (b), and $q_k$ has at least $I_k-1+\beta_k=\bar\ell_k\geq\deg q_k$ distinct real roots of sign $\varsigma_k$; thus $\deg q_k=\bar\ell_k$, the extreme exponents of $P_k$ are the extreme lattice points of the line, and Proposition \ref{cn:prop:equality} shows that all the lattice points of the line are in the support. A line with $I_k=0$ consists of at most two boundary lattice points, which are in the support by Theorem \ref{thm:boundary}.
\end{proof}

In the proof of Theorem \ref{thm:steep}, hypothesis (b) is a consequence of the local analysis of Lemma \ref{lem:rootingap} near a finite end of a gap, which uses $h\leq4$; in larger widths it is a genuine assumption, which excludes in particular objects of a level $k$ whose line contains no lattice point.

\begin{conjecture}[Line conjecture]\label{conj:lines}
For every Harnack curve, possibly with isolated double points, and every primitive direction $n$, every lattice line polynomial $q_k$ has only real roots, all of one sign $\varsigma_k$, with $\varsigma_{k+1}=-\varsigma_k$.
\end{conjecture}

By Theorems \ref{thm:width2}, \ref{thm:steep}, \ref{thm:steep} and \ref{thm:width4all}, Conjecture \ref{conj:lines} holds in every direction in which $\Delta$ has lattice width at most four, and by Corollary \ref{cor:linesigns} the one sign part holds in every direction for non singular curves, and for curves with isolated double points in the cases listed in Theorem \ref{thm:main}(ii). By Remark \ref{thm:conditional} it holds in every width as soon as the hypotheses (a), (b) and (c) of that theorem are satisfied. Conversely, the line conjecture in a direction implies that each such gap contains at most one zero of $P_k$ in many configurations, but we do not use this. The numerical evidence for the sign change property and for Conjecture \ref{conj:lines} in widths five and six is given in the supplementary material \cite{Sup}.

\section{Limits of Harnack curves, width four, and the derivative with multiple side roots}\label{sec:limits}

We now remove the simplicity conditions of Theorems \ref{thm:steep} and \ref{thm:derivative3} by approximation. Two facts are needed: Harnack polynomials with simple side roots are dense among Harnack polynomials with a given Newton polygon, and limits of Harnack polynomials with a fixed Newton polygon are Harnack, possibly with isolated double points.

\begin{lemma}\label{lem:tails}
Let $\mathcal{F}$ be a compact set of real polynomials with support in $\Delta\cap\mathbb{Z}^2$ whose coefficients at the vertices of $\Delta$ do not vanish. For every $\varepsilon>0$ there is $R>0$ such that $\Area\bigl(\Log(V(q))\setminus B_R\bigr)<\varepsilon$ for every $q\in\mathcal{F}$, where $B_R$ is the disc of radius $R$ centred at the origin.
\end{lemma}

\begin{proof}
There are $0<c\leq C$ such that $|a_w|\geq c$ at every vertex $w$ of $\Delta$ and $|a_\alpha|\leq C$ for all $\alpha$, uniformly on $\mathcal{F}$. For a unit vector $u$ let $\Delta^u$ be the face of $\Delta$ on which $\langle\cdot,u\rangle$ is maximal. If $\Delta^{u_0}$ is a vertex $w$, there are a closed arc $J$ around $u_0$ and $\delta>0$ with $\langle w,u\rangle\geq\langle\beta,u\rangle+\delta$ for $u\in J$ and $\beta\in\Delta\cap\mathbb{Z}^2\setminus\{w\}$; if $\Delta^{u_0}$ is an edge $E$, there are $J$ and $\delta$ with $\max_E\langle\cdot,u\rangle\geq\langle\beta,u\rangle+\delta$ for $u\in J$ and $\beta\in\Delta\cap\mathbb{Z}^2\setminus E$. Finitely many such arcs cover the circle, and we take $\delta$ to be the smallest of the corresponding numbers.

For $x=ru$ with $u$ in an arc of the first kind and $z\in\Log^{-1}(x)$, $|a_wz^w|\geq ce^{r\langle w,u\rangle}$ and $\sum_{\beta\neq w}|a_\beta z^\beta|\leq NCe^{r(\langle w,u\rangle-\delta)}$, $N$ being the number of lattice points of $\Delta$, so $q(z)\neq0$ when $r>\delta^{-1}\log(NC/c)$.

Let $J$ be an arc of the second kind, attached to the edge $E$ with lattice points $w+kv$, $0\leq k\leq\ell$, $v$ primitive, and let $p(t)=\sum_ka_{w+kv}t^k$. For $z\in\Log^{-1}(x)$, $x=ru$, $u\in J$, put $t=z^v$, so that $\log|t|=\langle v,x\rangle$ and $\max_{\alpha\in E}|z^\alpha|=|z^w|\max(1,|t|)^\ell$. If $q(z)=0$ then $|z^w|\,|p(t)|=|\sum_{\beta\notin E}a_\beta z^\beta|\leq NCe^{-\delta r}|z^w|\max(1,|t|)^\ell$, that is $|p(t)|\leq NCe^{-\delta r}\max(1,|t|)^\ell$. The roots $\rho_1,\dots,\rho_\ell$ of $p$ satisfy $m_0\leq|\rho_i|\leq M_0$ with constants depending only on $c$ and $C$. If $|t|\geq\max(1,2M_0)$, then $|p(t)|=|a_{w+\ell v}|\prod_i|t-\rho_i|\geq c(|t|/2)^\ell=c2^{-\ell}\max(1,|t|)^\ell$, which is impossible as soon as $NCe^{-\delta r}<c2^{-\ell}$. If $|t|\leq\min(1,m_0/2)$, then $|p(t)|=|a_w|\prod_i|1-t/\rho_i|\geq c2^{-\ell}=c2^{-\ell}\max(1,|t|)^\ell$, which is impossible for the same values of $r$. In the remaining annulus $\min(1,m_0/2)<|t|<\max(1,2M_0)$, $\max(1,|t|)^\ell$ is bounded, so $c\prod_i|t-\rho_i|\leq C'e^{-\delta r}$, hence $\min_i|t-\rho_i|\leq(C'e^{-\delta r}/c)^{1/\ell}$ and $\bigl|\langle v,x\rangle-\log|\rho_i|\bigr|\leq\kappa e^{-\delta r/\ell}$ for some $i$, with $\kappa$ uniform on $\mathcal{F}$. So the part of the amoeba in the cone over $J$ outside $B_R$ lies in the union of $\ell$ sets $\{x : |x|\geq R,\ |\langle v,x\rangle-c_i|\leq\kappa e^{-\delta|x|/\ell}\}$, with $|c_i|$ bounded. Writing $x=(\langle v,x\rangle/|v|^2)v+\sigma v^\perp/|v|$, the area of such a set is at most $\int_{|\sigma|\geq R-K}2\kappa|v|^{-1}e^{-\delta(|\sigma|)/\ell}\,d\sigma$ for a constant $K$, which tends to zero as $R\to\infty$, uniformly on $\mathcal{F}$.
\end{proof}

\begin{lemma}\label{lem:closed}
Let $f_n\to f$ be real polynomials with support in $\Delta\cap\mathbb{Z}^2$, the coefficients of $f$ at the vertices of $\Delta$ being non zero, and assume that each $\mathbb{R}V(f_n)$ satisfies Definition \ref{def:harnack} with respect to $\Delta$, possibly with isolated double points. Then $\mathbb{R}V(f)$ satisfies Definition \ref{def:harnack}, possibly with isolated double points.
\end{lemma}

\begin{proof}
Let $\mathcal{A}_n=\Log(V(f_n))$ and $\mathcal{A}=\Log(V(f))$, closed subsets of $\mathbb{R}^2$. If $x$ belongs to $\mathcal{A}_n$ for infinitely many $n$, choose $\vartheta_n$ with $f_n(e^{x+i\vartheta_n})=0$; a subsequence of $\vartheta_n$ converges to $\vartheta$ in the compact torus, and $f(e^{x+i\vartheta})=0$, so $x\in\mathcal{A}$. Hence $\limsup_n1_{\mathcal{A}_n}\leq1_{\mathcal{A}}$ pointwise, and by Fatou's lemma applied to $1_{B_R}-1_{\mathcal{A}_n\cap B_R}\geq0$, $\Area(\mathcal{A}\cap B_R)\geq\limsup_n\Area(\mathcal{A}_n\cap B_R)$. By Theorem \ref{thm:MR}, $\Area(\mathcal{A}_n)=\pi^2\Area(\Delta)$; the polynomials $f_n$, for $n$ large, together with $f$, form a compact set with vertex coefficients bounded away from zero, so by Lemma \ref{lem:tails}, $\Area(\mathcal{A}_n\cap B_R)\geq\pi^2\Area(\Delta)-\varepsilon$ for $R$ large and all $n$. Thus $\Area(\mathcal{A})\geq\pi^2\Area(\Delta)$. By the theorem of Passare and Rullg\aa rd \cite{PR}, the area of the amoeba of any curve with Newton polygon $\Delta$ is at most $\pi^2\Area(\Delta)$, and if $f$ were not reduced, the amoeba would be that of a polynomial with a strictly smaller Newton polygon, by the argument of Lemma \ref{lem:proportional}, contradicting the lower bound. So equality holds, and Corollary \ref{cor:realconverse} shows that $\mathbb{R}V(f)$ satisfies Definition \ref{def:harnack}.
\end{proof}

The closedness of the set of Harnack polynomials with a fixed Newton polygon is stated by Bocklandt \cite{Bo} as a consequence of the two to one property, and it is implicit in the compactification of the space of Harnack curves by Olarte \cite{O}; Lemma \ref{lem:closed} gives a detailed proof based on the area characterization.

The following lemma isolates the local analysis near the toric divisors which is used in Lemmas \ref{lem:density} and \ref{lem:split} and in Theorem \ref{cn:thm:g1}.

\begin{lemma}[Stability]\label{lem:stability}
Let $f$ be a real polynomial with Newton polygon $\Delta$ whose real locus satisfies Definition \ref{def:harnack}, with isolated double points $p_1,\dots,p_m$, $m\geq0$, and let $U=U_1\cup\dots\cup U_m$ be a union of pairwise disjoint small closed discs $U_k\ni p_k$ in $(\mathbb{R}^*)^2$, round in coordinates in which $f=\pm(x^2+y^2)$ near $p_k$, together with their complex neighbourhoods $\widehat U_k$ in $(\mathbb{C}^*)^2$. Let $f_n\to f$ be real polynomials with support in $\Delta\cap\mathbb{Z}^2$ and the same vertex coefficients as $f$, whose edge polynomials have only real roots. Assume that for $n$ large and every $k$, the curve of $f_n$ has in $\widehat U_k$ either no singular point and real part a circle, or exactly one singular point, an ordinary isolated real double point, and real part reduced to this point. Then, for $n$ large, $\mathbb{R}V(f_n)$ satisfies Definition \ref{def:harnack}, possibly with isolated double points, which are the singular points in $U$; in particular it is non singular if the first alternative holds for every $k$.
\end{lemma}

\begin{proof}
For an edge $E_j$, with primitive vector $v_j$ and a lattice point $w_j$ on it, we use, as in Section \ref{sec:statement}, the chart $(\mu_1,\mu_2)=(z^{v_j},z^{u_j})$, where $\langle n_j,u_j\rangle=1$, of $X_\Delta$ along the toric divisor $D_j$ minus its two fixed points, in which the closure of the curve of a polynomial $F$ with support in $\Delta\cap\mathbb{Z}^2$ has the equation $G_F=z^{-w_j}F$, a polynomial in $\mu_2$ with coefficients Laurent polynomials in $\mu_1$, whose value at $\mu_2=0$ is the edge polynomial of $F$ on $E_j$. Put $G=G_f$ and $G_n=G_{f_n}$; then $G_n\to G$ uniformly with all derivatives on compact subsets of the chart.

Let $q$ be a point of $\overline V$ on $D_j$, with $\mu_1(q)=-r$, a root of multiplicity $k\geq1$ of the edge polynomial $p_j$ of $f$. By Definition \ref{def:harnack}, $\overline V$ is non singular at $q$. If $k\geq2$, then $\partial_{\mu_1}G(q)=p_j'(-r)=0$, hence $\partial_{\mu_2}G(q)\neq0$. By the implicit function theorem there are a neighbourhood $W_q=\{|\mu_1+r|\leq\varsigma,\ |\mu_2|\leq\varsigma\}$ of $q$ and, for $n$ large, analytic functions $\phi_n\to\phi$ on $\{|\mu_1+r|\leq\varsigma\}$, real on real arguments, such that the curves of $G_n$ and of $G$ in $W_q$ are the graphs $\mu_2=\phi_n(\mu_1)$ and $\mu_2=\phi(\mu_1)$. The zeros of $\phi_n$ are the roots of the edge polynomial of $f_n$ in the disc $|\mu_1+r|\leq\varsigma$; for $n$ large there are $k$ of them counted with multiplicity, by Hurwitz's theorem, and they are real by assumption; the multiplicity of each as a zero of $\phi_n$ is the intersection multiplicity of the curve of $f_n$ with $D_j$ there. So in $W_q$ the real curve of $f_n$ is the graph of the real function $\phi_n$ over the interval $[-r-\varsigma,-r+\varsigma]$, an arc which meets $\mathbb{R}D_j$ only at real points near $q$, with intersection multiplicities adding up to $k$, and whose end points are close to those of the arc $\mathbb{R}\overline V\cap W_q$. If $k=1$, the curve of $f$ is transverse to $D_j$ at $q$, and the same description holds with one simple point, by the implicit function theorem applied to whichever partial derivative of $G$ at $q$ is non zero. Let $W$ be the union of the sets $W_q$ over the finitely many points $q$ of $\overline V$ on the toric divisors.

Since the vertex coefficients do not vanish, $\overline V$ and the curves $\overline V(f_n)$ do not pass through the fixed points of $X_\Delta$, and the compact set $K=X_\Delta\setminus\mathrm{int}(W\cup\widehat U)$ does not meet the toric divisors. On $K$ the curve $\overline V$ is non singular, and we may choose $W$ and $U$ so that $\mathbb{R}\overline V$ is transverse to $\partial W$ and $\partial U$. As $f_n\to f$ uniformly with all derivatives on $K$, for $n$ large the curve of $f_n$ is non singular on $K$, its real points in $K$ lie in a small tubular neighbourhood of $\mathbb{R}\overline V\cap K$ in which, by the implicit function theorem, they form a section of the normal bundle, close to the zero section; so there is a small isotopy of $\mathbb{R}X_\Delta$, supported near $K$ and preserving the divisors, which carries $\mathbb{R}\overline V\cap K$ onto $\mathbb{R}\overline V(f_n)\cap K$, and which can be chosen to match on $\partial W$ the end points of the arcs described above and on $\partial U$ the points of $\mathbb{R}\overline V(f_n)$, of which there are none, since $\mathbb{R}\overline V\cap\partial U=\emptyset$, the double point $p_k$ being an isolated real point.

Consequently, for $n$ large, $\mathbb{R}\overline V(f_n)$ is obtained from $\mathbb{R}\overline V$ by a small isotopy outside $W\cup U$, by the replacement in each $W_q$ of the arc through $q$ by an arc with the same end points up to the isotopy, meeting $\mathbb{R}D_j$ only near $q$ with intersection multiplicities adding up to $k$, and by the replacement of each isolated point $p_k$ by a circle or by an isolated double point in $U_k$. The singular points of $\overline V(f_n)$ are the isolated double points in $U$. The number of connected components, isolated points included, is unchanged, the component $C$ is carried to the only component meeting the divisors, and the arcs $\theta_j$ of Definition \ref{def:harnack}, enlarged inside $W$ if necessary, are carried to pairwise disjoint arcs met in the same cyclic order, meeting $\mathbb{R}D_k$ only for $k=j$, with intersection multiplicities with $D_j$ adding up to $\ell_j$, since the edge polynomial of $f_n$ on $E_j$ has degree $\ell_j$ and only real roots, all near those of $p_j$. So all the conditions of Definition \ref{def:harnack} hold for $f_n$.
\end{proof}

\begin{lemma}\label{lem:density}
Let $f$ satisfy Definition \ref{def:harnack}, possibly with isolated double points. There are real polynomials $f_n\to f$, with Newton polygon $\Delta$ and the same coefficients as $f$ at the vertices of $\Delta$, such that each $\mathbb{R}V(f_n)$ is a non singular Harnack curve and the edge polynomials $p_j$ of all the edges of $\Delta$ for $f_n$ have simple roots.
\end{lemma}

The proof uses only Definition \ref{def:harnack}, the theorem of Mikhalkin and Rullg\aa rd, the bound of Passare and Rullg\aa rd, and the adjunction formula on the toric surface; it does not use dimer models. We first record two facts.

The polynomial $f$ is irreducible. Indeed, if $f=f_1f_2$ with $f_1$, $f_2$ not units, the Newton polygons satisfy $\Delta=\Delta_1+\Delta_2$, and $\mathcal{A}(f)=\mathcal{A}(f_1)\cup\mathcal{A}(f_2)$. By the bound of Passare and Rullg\aa rd \cite{PR}, $\Area(\mathcal{A}(f_1))\leq\pi^2\Area(\Delta_1)$ and $\Area(\mathcal{A}(f_2))\leq\pi^2\Area(\Delta_2)$, where a polygon reduced to a segment has area zero, as has the amoeba of a polynomial whose Newton polygon is a segment. Since $\Delta$ is two dimensional and neither $\Delta_1$ nor $\Delta_2$ is a point, these two polygons are not parallel segments, so their mixed area $\mathrm{MA}(\Delta_1,\Delta_2)$ is positive and $\Area(\Delta)=\Area(\Delta_1)+\Area(\Delta_2)+2\,\mathrm{MA}(\Delta_1,\Delta_2)>\Area(\Delta_1)+\Area(\Delta_2)$. Hence $\Area(\mathcal{A}(f))<\pi^2\Area(\Delta)$, which contradicts the theorem of Mikhalkin and Rullg\aa rd (Theorem \ref{thm:MR}).

The isolated double points impose independent conditions on the interior polynomials. Let $p_1,\dots,p_m$ be the isolated double points, which lie in $(\mathbb{R}^*)^2$ by Definition \ref{def:harnack}, and let $\mathcal{P}^\circ$ be the real vector space of polynomials supported on the interior lattice points of $\Delta$, of dimension $g$. We claim that the evaluation map $\mathcal{P}^\circ\to\mathbb{R}^m$, $h\mapsto(h(p_1),\dots,h(p_m))$, is surjective. It suffices to prove this over $\mathbb{C}$. The curve $\overline V$ does not pass through the fixed points of $X_\Delta$, the vertex coefficients being non zero, so near $\overline V$ the surface $X_\Delta$ is smooth and $\overline V$ is a Cartier divisor in the linear system of $\Delta$. By the adjunction formula, $\omega_{\overline V}=(K_{X_\Delta}+\overline V)|_{\overline V}$, and the global sections of $K_{X_\Delta}+\overline V$ are the forms $h\,\frac{dz_1}{z_1}\wedge\frac{dz_2}{z_2}/f$ with $h$ supported on the interior lattice points of $\Delta$, see \cite{Ful,CLS}. Since $X_\Delta$ is a rational surface with rational singularities, $H^0(X_\Delta,K_{X_\Delta})=0$ and $H^1(X_\Delta,K_{X_\Delta})=0$, so the residue map gives an isomorphism of $\mathcal{P}^\circ\otimes\mathbb{C}$ onto $H^0(\overline V,\omega_{\overline V})$, a space of dimension $p_a(\overline V)=g$, in agreement with Khovanskii's formula \cite{Kh}; see \cite[Chapter II, Section 8, and Chapter III, Section 7]{Hart} for the adjunction formula and Serre duality. The points $p_i$ are ordinary nodes of the complex curve $\overline V$, its two branches at $p_i$ being complex conjugate, since $f=\pm(x^2+y^2)$ near $p_i$. For the normalization $\nu:\widetilde V\to\overline V$, the sections of $\nu_*\omega_{\widetilde V}$ are exactly the sections of $\omega_{\overline V}$ which vanish at the nodes, the conductor of a node being its maximal ideal, and $\widetilde V$ is connected, $\overline V$ being irreducible, of genus $g-m$, since each node lowers the genus by one; see \cite{Se} and \cite{GLS}. Hence the subspace of $\mathcal{P}^\circ\otimes\mathbb{C}$ of polynomials vanishing at $p_1,\dots,p_m$ has dimension $g-m$, that is codimension $m$, and the evaluation map is surjective. This is the toric form of the classical theorem of Brusotti on the independence of the conditions imposed by the nodes of a curve on its adjoint curves, and on the independent smoothing of the nodes \cite{Brus}; we have included the argument for completeness.

\begin{proof}[Proof of Lemma \ref{lem:density}]
We first remove the double points. Choose $h_1,\dots,h_m\in\mathcal{P}^\circ$ with $h_i(p_k)=\delta_{ik}$, and put $F_\delta=f+\sum_i\delta_ih_i$ for $\delta\in\mathbb{R}^m$. Near $p_k$, $f=\sigma_k(x^2+y^2)$ in real analytic coordinates, for a sign $\sigma_k$, so $p_k$ is a non degenerate critical point of $f$, as a function on $(\mathbb{C}^*)^2$ and on $(\mathbb{R}^*)^2$. By the implicit function theorem, for $\delta$ small $F_\delta$ has a unique critical point $q_k(\delta)$ near $p_k$, depending smoothly on $\delta$, real, non degenerate and of the same index; its critical value $c_k(\delta)=F_\delta(q_k(\delta))$ satisfies $c_k(0)=0$ and $\partial c_k/\partial\delta_i(0)=h_i(p_k)=\delta_{ik}$, because $\nabla f(p_k)=0$. By the inverse function theorem there is, for every small $\tau>0$, a unique small $\delta(\tau)$ with $c_k(\delta(\tau))=-\tau\sigma_k$ for all $k$, and $\delta(\tau)\to0$ as $\tau\to0$. Near $p_k$, the zero set of $F_{\delta(\tau)}$ is then, in Morse coordinates, a small circle around $q_k$, and the complex curve has no singular point near $p_k$, its only nearby critical point having a non zero value.

Since the $h_i$ are supported on interior lattice points, the edge polynomials of $F_{\delta(\tau)}$ are those of $f$, with only real roots, and the vertex coefficients are those of $f$. By Lemma \ref{lem:stability}, applied to $F_{\delta(\tau)}$ as $\tau\to0$, with the first alternative at every $p_k$, $f'=F_{\delta(\tau)}$ is, for $\tau$ small, a non singular Harnack polynomial. So $f'$ is a non singular Harnack polynomial, arbitrarily close to $f$, with the same boundary coefficients.

We then separate the roots of the edge polynomials. For each edge $E_j$ write $p_j(\mu_1)=c_j\prod_{i=1}^{\ell_j}(\mu_1-\rho_i)$, where the $\rho_i$ are real, of one sign, and possibly repeated. Choose real numbers $\rho_i'$, of the same sign, pairwise distinct, arbitrarily close to the $\rho_i$, with $\prod_i\rho_i'=\prod_i\rho_i$, which is possible by moving the roots in pairs in opposite multiplicative directions; then $p_j'=c_j\prod_i(\mu_1-\rho_i')$ has the same leading and constant coefficients as $p_j$, that is the same vertex coefficients, its other coefficients are arbitrarily close to those of $p_j$, and its roots are simple, real and of the sign of those of $p_j$. Let $f''$ be the polynomial obtained from $f'$ by replacing, for every edge, the coefficients of $p_j$ by those of $p_j'$; this is consistent, since two edges share only a vertex, whose coefficient is unchanged. As the $\rho_i'$ tend to the $\rho_i$, $f''$ tends to $f'$, with the same vertex coefficients and edge polynomials with only real roots, and Lemma \ref{lem:stability}, applied to the non singular Harnack polynomial $f'$ with $m=0$, shows that $f''$ is a non singular Harnack polynomial for choices close enough. Its edge polynomials have simple roots, and we take $f_n=f''$ for a sequence of choices tending to $f$.
\end{proof}

In particular, non singular Harnack polynomials are dense among Harnack polynomials with a given Newton polygon, possibly with isolated double points, as also follows from the description of the space of Harnack curves by Olarte \cite{O}.

\begin{lemma}\label{lem:split}
Let $f$ be a non singular Harnack polynomial, let $E$ be an edge of $\Delta$ of lattice length two whose edge polynomial $p_E=a\mu_1^2+b\mu_1+c$ has a double root, and let $\gamma$ be the lattice point in the middle of $E$, so that $b=a_\gamma$. For every real $\varepsilon$ with $\varepsilon a_\gamma>0$ and $|\varepsilon|$ small enough, $f+\varepsilon z^\gamma$ is a non singular Harnack polynomial with Newton polygon $\Delta$, whose edge polynomial on $E$ has two simple real roots of the sign of the double root of $p_E$, and whose coefficients at all the lattice points other than $\gamma$ are those of $f$.
\end{lemma}

\begin{proof}
The edge polynomial of $f+\varepsilon z^\gamma$ on $E$ is $a\mu_1^2+(b+\varepsilon)\mu_1+c$, with $b^2=4ac$ and $(b+\varepsilon)^2>b^2=4ac$ since $\varepsilon b>0$; so it has two distinct real roots, whose product $c/a$ is that of the double root and whose sum $-(b+\varepsilon)/a$ has the sign of $-b/a$, hence of the double root. The other edge polynomials are unchanged, since $\gamma$ is not a vertex and lies on no other edge, and the vertex coefficients are unchanged. So Lemma \ref{lem:stability}, applied with $m=0$ to $f$ and $f+\varepsilon z^\gamma$, $\varepsilon\to0$, shows that $f+\varepsilon z^\gamma$ is a non singular Harnack polynomial for $|\varepsilon|$ small.
\end{proof}

\begin{theorem}\label{thm:width4all}
Let $\mathbb{R}V$ satisfy Definition \ref{def:harnack}, possibly with isolated double points, and let $n$ be a primitive direction in which $\Delta$ has lattice width $h\leq4$. Then, for every lattice line $k$ containing an interior lattice point of $\Delta$ and such that $P_k\not\equiv0$, the line polynomial $q_k$ has only real roots, all of the sign $\varsigma_k$, with $\varsigma_{k+1}=-\varsigma_k$ when the lines $k$ and $k+1$ both contain interior lattice points. Moreover $P_k\not\equiv0$ and $q_k$ has degree $\bar\ell_k$, except possibly in the following exceptional configuration: $\overline V$ has isolated double points, $h=4$, and a side edge of $\Delta$ with height increment two and lattice length two has an edge polynomial with a double root; in that configuration $P_k\not\equiv0$ for the lines containing a boundary lattice point. In particular Conjecture \ref{conj:lines} holds in every direction of lattice width at most four, without the simplicity condition of Theorem \ref{thm:steep}, for the lines with $P_k\not\equiv0$.
\end{theorem}

\begin{proof}
If $h\leq3$, or if $h=4$ and every side edge of $\Delta$ with height increment two and lattice length two has an edge polynomial with simple roots, the statement is contained in Theorem \ref{thm:steep}. Assume that $h=4$ and let $E_1,\dots,E_r$, $r\in\{1,2\}$, be the side edges with height increment two and lattice length two whose edge polynomials have a double root; such an edge joins the lines $0$ and $4$, and its middle lattice point $\gamma_i$ lies on the line $2$ and on the boundary of $\Delta$.

Assume first that $\mathbb{R}V$ is non singular. Applying Lemma \ref{lem:split} successively to $E_1,\dots,E_r$, we obtain, for small $\varepsilon_i$ with $\varepsilon_ia_{\gamma_i}>0$, a non singular Harnack polynomial $f'=f+\sum_i\varepsilon_iz^{\gamma_i}$ all of whose side edge polynomials of height increment two and lattice length two have simple roots; by Theorem \ref{thm:boundary}, $a_{\gamma_i}\neq0$, so such $\varepsilon_i$ exist, and they can be taken arbitrarily small. Theorem \ref{thm:steep} applies to $f'$. The polynomials $f$ and $f'$ have the same coefficients at all the lattice points of the lines $1$ and $3$, so $q_1$ and $q_3$ are the line polynomials of $f'$, which have degree $\bar\ell_k$ and $\bar\ell_k$ simple real roots, all of the sign $\varsigma_k$. On the line $2$ the coefficients of $f$ and $f'$ differ only at the boundary points $\gamma_i$, where they are non zero for $f$ by Theorem \ref{thm:boundary}. Each extreme lattice point of the line $2$ is either one of the $\gamma_i$, or a point where $f$ and $f'$ have the same coefficient, non zero by Theorem \ref{thm:steep}. So $q_2$ has degree $\bar\ell_2$ and non zero extreme coefficients. By Theorem \ref{thm:steep}, the roots of the line polynomial of $f'$ on the line $2$ are real, of the sign $-\varsigma_1$, which does not depend on the $\varepsilon_i$ since the line $1$ is the same for $f$ and $f'$; letting the $\varepsilon_i$ tend to zero, the degree being fixed, the roots of $q_2$ are the limits of these roots, so they are real and of the sign $\varsigma_2=-\varsigma_1=-\varsigma_3$.

Assume now that $\overline V$ has isolated double points; we are then in the exceptional configuration, the other cases being covered by Theorem \ref{thm:steep}. Let $f_n$ be given by Lemma \ref{lem:density}. Theorem \ref{thm:steep} applies to $f_n$, since its edge polynomials have simple roots, and gives that, for every line $k$ with an interior lattice point, the line polynomial of $f_n$ has $\bar\ell_k$ simple real roots of a sign $\varsigma_k^{(n)}$, with $\varsigma_{k+1}^{(n)}=-\varsigma_k^{(n)}$ for consecutive such lines; passing to a subsequence, $\varsigma_k^{(n)}=\varsigma_k$ does not depend on $n$. Let $Q_k^{(n)}$ and $Q_k$ be the Laurent polynomials in $y_1$ collecting the coefficients of $f_n$ and of $f$ on the line $k$; then $Q_k^{(n)}\to Q_k=P_k$ uniformly on the compact subsets of $\mathbb{C}^*$. The coefficients of $f$ at boundary lattice points are non zero by Theorem \ref{thm:boundary}, so $P_k\not\equiv0$ when the line $k$ contains a boundary lattice point. If $P_k\not\equiv0$ and $\zeta\in\mathbb{C}^*$ is a root of $P_k$, Hurwitz's theorem gives roots $\zeta_n$ of $Q_k^{(n)}$ with $\zeta_n\to\zeta$; they are real of the sign $\varsigma_k$, so $\zeta$ is real of the sign $\varsigma_k$, being non zero. The degree of $q_k$ is $\bar\ell_k$ when the two extreme coefficients of the line $k$ are non zero, which holds when they are boundary coefficients; for an extreme coefficient at an interior lattice point of $\Delta$ we do not know it in this configuration.
\end{proof}

\begin{remark}\label{rem:width4dimers}
Lemmas \ref{lem:tails}, \ref{lem:closed}, \ref{lem:stability}, \ref{lem:density} and \ref{lem:split}, and Theorems \ref{thm:steep}, \ref{thm:width4all} and \ref{thm:derivative3all}, are proved without dimer models and without Theorem \ref{thm:main}; Lemma \ref{lem:density} uses the adjunction formula on the toric surface instead of the realization of Harnack curves by dimer models. In the exceptional configuration of Theorem \ref{thm:width4all}, namely $h=4$, a side edge of height increment two and lattice length two whose edge polynomial has a double root, and a curve with isolated double points, Theorem \ref{thm:width4all} gives the reality of the roots of the line polynomials, but not the non vanishing of the extreme coefficients of the lines which lie in the interior of $\Delta$. The obstruction is the following: the perturbations of the coefficients of that edge which split the double root, as in Lemma \ref{lem:split}, have prescribed signs and change the critical values of $f$ at the isolated double points by amounts whose signs are not controlled, so they may make an isolated double point disappear instead of opening it into an oval; the perturbations which open all the double points, given by the proof of Lemma \ref{lem:density}, change the interior coefficients, and it is not known whether they can be chosen to preserve the coefficients at these extreme lattice points. In particular, Theorem \ref{thm:steep} and the first part of the proof of Theorem \ref{thm:width4all} prove the support statement of Theorem \ref{thm:main} without dimer models for all polygons of lattice width at most three and for all polygons of lattice width four, for non singular curves and for curves with isolated double points, except in the exceptional configuration; for curves with isolated double points this is, apart from the triangles $d\Sigma$, the only proof of the support statement that we have.
\end{remark}

The roots of $q_k$ may be multiple in Theorem \ref{thm:width4all}; Theorem \ref{thm:steep} shows that they are simple when the side edges of $\Delta$ which cross the line carry polynomials with simple roots.

\begin{theorem}\label{thm:derivative3all}
Assume that $\Delta$ has lattice width three in the direction $n$, that it is unimodular in height along $n$, that $\bar\ell_1\geq2$ and $\bar\ell_2\geq2$, and that $\mathbb{R}V$ satisfies Definition \ref{def:harnack}, possibly with isolated double points; the side edge polynomials may have multiple roots. Then the real zero locus of $R_{F_0}f$ is a Harnack curve with Newton polygon $\Delta_{F_0}$, possibly with isolated real double points, and so is that of $R_{F_3}f$.
\end{theorem}

\begin{proof}
Let $f_n\to f$ be given by Lemma \ref{lem:density}; they have Newton polygon $\Delta$, unimodular in height, the same lattice lines, and side edge polynomials with simple roots, so by Theorem \ref{thm:derivative3}, the real locus of $R_{F_0}f_n$ is a non singular Harnack curve with Newton polygon $\Delta_{F_0}$. The polynomials $R_{F_0}f_n$ converge to $R_{F_0}f$, whose coefficients at the vertices of $\Delta_{F_0}$ are non zero integral multiples of coefficients of $f$, non zero by Theorem \ref{thm:steep}, since $\Delta$ is unimodular in height along $n$. Lemma \ref{lem:closed} concludes. The face $F_3$ is treated in the same way.
\end{proof}

We expect Theorem \ref{thm:derivative3all} to hold in lattice width four, for the derivatives $R_{F_0}f$ and $R_{F_4}f$ attached to the two faces orthogonal to a direction of width four; the numerical evidence is given in the supplementary material \cite{Sup}. The proof of Theorem \ref{thm:derivative3} uses the cubic structure of the fibre in two places, Lemma \ref{lem:WatP2}, where Vieta's formulas give the sign of $P_1/P_3$ at a root of $P_2$, and the count of the end pieces $K_\pm$; in width four, the fibre of $R_{F_0}f$ is a cubic whose discriminant has to be controlled on the gaps of levels one and three, and Lemma \ref{lem:WatP2} has to be replaced by a statement about the cubic $P_1+2P_2y_2+3P_3y_2^2+4P_4y_2^3$ at the roots of $P_2$ and $P_3$, which we have not been able to establish.

\section{A two dimensional Rolle principle}\label{sec:rolle}

We formulate the following principle and prove that it implies the support part of Theorem \ref{thm:main}. The name comes from one variable: if $p$ is a real polynomial with $p(0)\neq0$ whose roots are real and of one sign, then $tp'(t)$ divided by $t$ has the same property, by Rolle's theorem, and this is exactly the case of segments. For an edge $E$ of $\Delta$ with primitive inner normal $n$ and $c=\min_\Delta\langle n,\cdot\rangle$, put
$$R_E f=\sum_\alpha\big(\langle n,\alpha\rangle-c\big)a_\alpha z^\alpha .$$

\begin{conjecture}[Two dimensional Rolle principle]\label{conj:rolle}
If $\mathbb{R}V$ satisfies Definition \ref{def:harnack} and $E$ is an edge of $\Delta$, then the Newton polygon of $R_Ef$ is $\Delta_E=\conv\big((\Delta\cap\mathbb{Z}^2)\setminus E\big)$, and the real zero locus of $R_Ef$ is a Harnack curve, possibly with ordinary real isolated double points, when $\Delta_E$ is two dimensional, while the polynomial $R_Ef$, written in a variable along $\Delta_E$, has only real roots of one sign when $\Delta_E$ is a segment.
\end{conjecture}

\begin{remark}\label{thm:F}
If Conjecture \ref{conj:rolle} holds, then $\supp(f)=\Delta\cap\mathbb{Z}^2$ for every polynomial $f$ satisfying the hypothesis of Theorem \ref{thm:main}.
\end{remark}

\subsection{The operators}
Let $E$ be an edge of $\Delta$ with primitive inner normal $n$ and $c=\min_\Delta\langle n,\cdot\rangle$, and choose $u$, $v$ and $\Phi$ as in the proof of Theorem \ref{thm:D}, with $v$ along $E$. In the coordinates $y=\Phi(z)$, after multiplication by a monomial, $f=\sum_{h\geq0}B_h(y_1)y_2^h$, where $B_h$ collects the coefficients of $f$ on the lattice line $\langle n,\cdot\rangle=c+h$, and $R_Ef$ becomes $\sum_hhB_h(y_1)y_2^h=y_2\,\partial f/\partial y_2$. The support of $R_Ef$ is $\supp(f)\setminus E$, since the multiplier $\langle n,\alpha\rangle-c$ is positive off $E$ and vanishes on $E$.

\begin{remark}[Fibrewise Gauss--Lucas and Rolle properties]\label{prop:fibre}
For every $\zeta\in\mathbb{C}^*$, the zeros in $\mathbb{C}^*$ of $y_2\mapsto R_Ef(\zeta,y_2)$ lie in the convex hull of the zeros in $\mathbb{C}$ of $y_2\mapsto f(\zeta,y_2)$. If $\zeta$ is real and $\rho<\rho'$ are consecutive real zeros of $f(\zeta,\cdot)$ of the same sign, then $R_Ef(\zeta,\cdot)$ has a zero in the open interval $(\rho,\rho')$.
\end{remark}

The first assertion is a fibrewise form of the Gauss--Lucas theorem, and the second a fibrewise form of Rolle's theorem.

\begin{proof}
For fixed $\zeta$, the zeros of $R_Ef(\zeta,\cdot)$ in $\mathbb{C}^*$ are the zeros in $\mathbb{C}^*$ of the derivative of the polynomial $f(\zeta,\cdot)$, which lie in the convex hull of its zeros by the Gauss--Lucas theorem. The second assertion is Rolle's theorem applied to the real polynomial $f(\zeta,\cdot)$ on $[\rho,\rho']$, which does not contain $0$.
\end{proof}

Remark \ref{prop:fibre} says that the real curve of $R_Ef$ contains, inside each oval of $\mathbb{R}V$ and between consecutive branches of $\mathbb{R}V$ on lines parallel to the direction $u$, arcs joining the points where these lines are tangent to $\mathbb{R}V$, exactly as the critical points of a real polynomial with real roots interlace its roots. Conjecture \ref{conj:rolle} asserts that the global topology of the real curve so produced is again of Harnack type. For segments this is Rolle's theorem: if $p(t)$ has only real roots of sign $\eta$ and $p(0)\neq0$, then $p'$ has only real roots, all in the convex hull of those of $p$, hence of sign $\eta$.

\subsection{The principle implies the support statement}

\begin{proof}[Proof of Remark \ref{thm:F}]
We argue by induction on the number $N(\Delta)$ of lattice points of $\Delta$, the statement being: for every polygon $\Delta$ and every $f$ with Newton polygon $\Delta$ satisfying Definition \ref{def:harnack}, one has $\supp(f)=\Delta\cap\mathbb{Z}^2$. Let $f$ be such a polynomial and $E$ an edge of $\Delta$. By Theorem \ref{thm:boundary}, $E\cap\mathbb{Z}^2\subset\supp(f)$. Put $P=(\Delta\cap\mathbb{Z}^2)\setminus E$, which is non empty since $\Delta$ is two dimensional, and $\Delta_E=\conv(P)$. Every point of $P$ satisfies $\langle n,\alpha\rangle\geq c+1$, so $\Delta_E\cap E=\emptyset$ and $\Delta_E\cap\mathbb{Z}^2=P$. By Conjecture \ref{conj:rolle}, the Newton polygon of $R_Ef$ is $\Delta_E$, and $\supp(R_Ef)=\supp(f)\setminus E=\supp(f)\cap P$.

If $\Delta_E$ is a point, then $P$ is that point, which is a vertex of the Newton polygon of $R_Ef$, hence in its support, hence in $\supp(f)$. If $\Delta_E$ is a segment, Conjecture \ref{conj:rolle} and Proposition \ref{cn:prop:equality} show that all the lattice points of $\Delta_E$ lie in $\supp(R_Ef)$, hence $P\subset\supp(f)$. If $\Delta_E$ is two dimensional, $R_Ef$ satisfies Definition \ref{def:harnack} for the polygon $\Delta_E$, and $N(\Delta_E)=N(\Delta)-\#(E\cap\mathbb{Z}^2)<N(\Delta)$; by induction $\supp(R_Ef)=\Delta_E\cap\mathbb{Z}^2=P$, hence $P\subset\supp(f)$. In all cases $\supp(f)=P\cup(E\cap\mathbb{Z}^2)=\Delta\cap\mathbb{Z}^2$. The induction starts because the smallest values of $N(\Delta)$ are attained by triangles without lattice points besides their vertices, which lie in the support.
\end{proof}

Conjecture \ref{conj:rolle} contains, through its assertion on the Newton polygon of $R_Ef$, part of the support statement, namely that the vertices of $\Delta_E$ lie in $\supp(f)$; Remark \ref{thm:F} shows that the induction propagates this property to all the lattice points of $\Delta$, and should be read with this in mind.

\subsection{The principle in lattice width two}

\begin{theorem}\label{thm:rollewidth2}
Assume that $\mathbb{R}V$ satisfies Definition \ref{def:harnack}, that $\Delta$ has lattice width two in the direction $n$, and let $E$ be a face of $\Delta$ orthogonal to $n$ which is an edge. Then the Newton polygon of $R_Ef$ is $\conv(\supp(f)\setminus E)=\Delta_E$. If $\Delta_E$ is two dimensional, $R_Ef$ defines a non singular Harnack curve for it; if $\Delta_E$ is a segment, $R_Ef$ is, up to a monomial, a binomial in a variable along $\Delta_E$, whose root is real. So Conjecture \ref{conj:rolle} holds for the edge $E$.
\end{theorem}

\begin{proof}
We may take $E=F_0$, the case of $F_2$ following by the change $y_2\mapsto1/y_2$. In the coordinates of Section \ref{sec:slices}, $z^{-\alpha_*}R_Ef=By_2+2Cy_2^2=y_2(B+2Cy_2)$, and multiplying by a monomial does not change the Harnack property. By Theorem \ref{thm:width2} the roots of $B$ are real and of one sign $\varsigma$, and, if $B$ is not a monomial, the roots of $C$ have the sign $-\varsigma$; by Lemma \ref{lem:Broots}, $B$ and $C$ have no common root. If $B$ and $C$ are not both monomials, the converse part of Theorem \ref{thm:width1} applies to $B+2Cy_2$, which has a two dimensional Newton polygon in a strip of height one and is irreducible since $B$ and $C$ have no common root, and shows that it defines a non singular Harnack curve. If they are both monomials, $\supp(f)\setminus E$ consists of two points, $\Delta_E$ is a segment, and $y_2^{-1}z^{-\alpha_*}R_Ef=B+2Cy_2$ is a binomial with real coefficients, whose root, in a variable along $\Delta_E$, is real. The Newton polygon of $R_Ef$ is the convex hull of its support, which is $\supp(f)\setminus E$. Theorem \ref{thm:steep} gives $\supp(f)=\Delta\cap\mathbb{Z}^2$, also with isolated double points, so this convex hull is $\Delta_E$.
\end{proof}

The operators $R_E$ attached to the edges of $\Delta$ which are not orthogonal to $n$ are not covered by Theorem \ref{thm:rollewidth2}; in the experiments of the supplementary material \cite{Sup} they behave in the same way. In width $h\geq3$, the fibrewise picture is that of Remark \ref{prop:fibre} and Theorem \ref{thm:alternation}: for real $\zeta$, the real roots of the derivative interlace those of $\tilde f(\zeta,\cdot)$, and over the half lines where adjacent roots of $\tilde f$ have distinct moduli the critical points inherit distinct moduli from the interlacing. What is missing is the analogue of Lemma \ref{lem:Broots}, which in width two identifies the zeros of the middle coefficient with the coincidences of moduli; in larger widths the coincidence sets of the derivative must be compared with those of $f$, and this comparison is the remaining point in the approach to Conjecture \ref{conj:rolle} developed here.

\section{Reading the signs over the holes of the amoeba}\label{sec:reading}

In this section we show that the sign of each interior coefficient of a non singular Harnack polynomial can be read on the real curve, over the corresponding hole of the amoeba. For $\epsilon\in\{1,-1\}^2$ let $Q_\epsilon=\{z\in(\mathbb{R}^*)^2:\sgn(z_1)=\epsilon_1,\ \sgn(z_2)=\epsilon_2\}$ be the corresponding open quadrant, and write $\epsilon e^x=(\epsilon_1e^{x_1},\epsilon_2e^{x_2})$ and $\epsilon^\alpha=\epsilon_1^{\alpha_1}\epsilon_2^{\alpha_2}$. Besides Theorem \ref{thm:main}, the proof uses Viro's patchworking theorem and the description of the space of Harnack curves by Olarte \cite{O}, which extends that of Kenyon and Okounkov for the triangles $d\Sigma$ \cite{KO}.

For $x\in\mathbb{R}^2$ and $\alpha\in\mathbb{Z}^2$ let $G_x(\vartheta)=f(e^{x+i\vartheta})e^{-\langle\alpha,x+i\vartheta\rangle}$, $\vartheta\in T=(\mathbb{R}/2\pi\mathbb{Z})^2$, so that $a_\alpha=(4\pi^2)^{-1}\int_TG_x\,d\vartheta$ for every $x$. At the real points $\vartheta\in\{0,\pi\}^2$, writing $\epsilon_j=\cos\vartheta_j$, $G_x(\vartheta)=\epsilon^\alpha e^{-\langle\alpha,x\rangle}f(\epsilon_1e^{x_1},\epsilon_2e^{x_2})$, with $\epsilon^\alpha=\epsilon_1^{\alpha_1}\epsilon_2^{\alpha_2}$. The order of a component $E$ of $\mathbb{R}^2\setminus\mathcal{A}$ is the pair of winding numbers of $f$ along the two coordinate circles of $T_x=\Log^{-1}(x)$, $x\in E$; it belongs to $\Delta\cap\mathbb{Z}^2$, and distinct components have distinct orders \cite{FPT}.

\begin{lemma}[Coherence]\label{lem:coherence}
For every real polynomial $f$, every component $E$ of $\mathbb{R}^2\setminus\mathcal{A}$ of order $\alpha$ and every $x\in E$, the four real numbers $G_x(\vartheta)$, $\vartheta\in\{0,\pi\}^2$, are non zero and have the same sign $\sigma_E$, which does not depend on $x\in E$.
\end{lemma}

\begin{proof}
Since $x\notin\mathcal{A}$, $G_x$ does not vanish, and its winding numbers along the coordinate circles are those of $f$ minus $\alpha$, that is zero. For $c\in\{0,\pi\}$, the loop $\gamma(\vartheta_1)=G_x(\vartheta_1,c)$ satisfies $\gamma(2\pi-\vartheta_1)=\overline{\gamma(\vartheta_1)}$, because the coefficients are real and $-c\equiv c$. Let $A$ be a continuous argument of $\gamma$ on $[0,\pi]$; as $\gamma(\pi)$ is real, $2A(\pi)\in2\pi\mathbb{Z}$, and $B(\vartheta_1)=2A(\pi)-A(2\pi-\vartheta_1)$ is a continuous argument on $[\pi,2\pi]$ with $B(\pi)=A(\pi)$. The total variation of the argument along the loop is $2(A(\pi)-A(0))$, which is $2\pi$ times the winding number, zero; so $A(\pi)=A(0)$ and $\gamma(0)$, $\gamma(\pi)$ have the same sign. The same argument on the circles $\vartheta_2=0$, $\vartheta_2=\pi$ and $\vartheta_1=0$ relates the four real points. The sign is continuous and non vanishing on the connected set $E$.
\end{proof}

\begin{lemma}[Tropical points]\label{lem:lopsided}
If $|a_\alpha|e^{\langle\alpha,x\rangle}>\sum_{\beta\neq\alpha}|a_\beta|e^{\langle\beta,x\rangle}$, then $x$ lies in the component of order $\alpha$ and $\sigma_E=\sgn(a_\alpha)$.
\end{lemma}

The first assertion is the lopsidedness criterion of Forsberg, Passare and Tsikh \cite{FPT}, see also Purbhoo \cite{Pu}; we include the proof, which gives the second assertion at the same time.

\begin{proof}
Then $|G_x-a_\alpha|<|a_\alpha|$ on $T$, so $G_x$ takes its values in the disc of centre $a_\alpha$ and radius $|a_\alpha|$, which avoids $0$ and lies in the half plane $\{\sgn(a_\alpha)\Real>0\}$; the winding numbers of $G_x$ vanish, so the order is $\alpha$, and the real values have the sign of $a_\alpha$.
\end{proof}

Let $H^\circ$ be the set of real polynomials with Newton polygon $\Delta$ whose real zero locus is a Harnack curve without isolated double points. By Mikhalkin's description of their amoebas \cite{Mik} and by \cite{FPT}, for $f\in H^\circ$ and every interior lattice point $\alpha$ there is a unique component $E_\alpha(f)$ of $\mathbb{R}^2\setminus\mathcal{A}$ of order $\alpha$, bounded by the image of an oval $O_\alpha(f)$, which lies in a quadrant $Q_{\epsilon(\alpha)}$: indeed there are $g$ bounded components, their orders are distinct and interior, and there are $g$ interior lattice points. Write $\sigma_\alpha(f)=\sigma_{E_\alpha(f)}$.

\begin{theorem}\label{thm:readsigns}
For every $f\in H^\circ$ and every interior lattice point $\alpha$ of $\Delta$, $\sigma_\alpha(f)=\sgn(a_\alpha)$. Equivalently, if $Q_{\epsilon(\alpha)}$ denotes the quadrant which contains the oval $O_\alpha(f)$ bounding the hole $E_\alpha(f)$, for every $x\in E_\alpha(f)$ and every $\epsilon\in\{1,-1\}^2$, $\sgn f(\epsilon_1e^{x_1},\epsilon_2e^{x_2})=\epsilon^\alpha\sgn(a_\alpha)$, and the sign of $f$ inside the oval $O_\alpha(f)$ is $\epsilon(\alpha)^\alpha\sgn(a_\alpha)=\epsilon(\alpha)^\alpha s\chi(\alpha)(-1)^{\alpha_1\alpha_2}$.
\end{theorem}

\begin{proof}
On $H^\circ$, the function $f\mapsto\sgn(a_\alpha)$ is locally constant, since $a_\alpha$ is a continuous function of $f$ which never vanishes on $H^\circ$ by Theorem \ref{thm:main}. The function $f\mapsto\sigma_\alpha(f)$ is locally constant too: given $f_0\in H^\circ$ and $x_0\in E_\alpha(f_0)$, $f_0$ does not vanish on the compact torus $T_{x_0}$, so neither does $f$ for $f$ close to $f_0$, with the same winding numbers; thus $x_0$ lies in the component of order $\alpha$ of the complement of the amoeba of $f$, which is $E_\alpha(f)$, and the four real values of $G_{x_0}$ for $f$ are close to those for $f_0$, hence of the same sign. So $\sigma_\alpha\sgn(a_\alpha)$ is constant on each connected component of $H^\circ$, and it suffices to show that each connected component of $H^\circ$ contains a polynomial satisfying the hypothesis of Lemma \ref{lem:lopsided} at a point of $E_\alpha$.

Fix a unimodular lattice triangle with vertices $p$, $p+e$, $p+e'$ in $\Delta$. For $f\in H^\circ$ the coefficients at these points are non zero by Theorem \ref{thm:main}, and there is a unique $(\lambda_0,\lambda_1,\lambda_2)\in\mathbb{R}^3$ such that the polynomial $N(f)(z)=e^{\lambda_0}f(e^{\lambda_1}z_1,e^{\lambda_2}z_2)$ has coefficients of absolute value $1$ at the three points, because the system $\lambda_0+\langle\beta,\lambda'\rangle=-\log|a_\beta|$, $\beta\in\{p,p+e,p+e'\}$, $\lambda'=(\lambda_1,\lambda_2)$, has an invertible matrix, $e$ and $e'$ being a basis. The map $N$ is continuous, $N(f)$ belongs to $H^\circ$ and is joined to $f$ inside $H^\circ$ by the path $t\mapsto e^{t\lambda_0}f(e^{t\lambda_1}z_1,e^{t\lambda_2}z_2)$, $t\in[0,1]$, since positive rescalings preserve Definition \ref{def:harnack}. The finite group $\Gamma=\{\pm1\}^3$ acts on the slice $S=N(H^\circ)$ by $(\epsilon_0,\epsilon_1,\epsilon_2)\cdot f=\epsilon_0f(\epsilon_1z_1,\epsilon_2z_2)$, and freely, since a fixed point would satisfy $\epsilon_0\epsilon_1^{\beta_1}\epsilon_2^{\beta_2}=1$ at $p$, $p+e$, $p+e'$, hence $\epsilon_1^{e_1}\epsilon_2^{e_2}=\epsilon_1^{e'_1}\epsilon_2^{e'_2}=1$, which forces $\epsilon_1=\epsilon_2=1$ and $\epsilon_0=1$ because $e,e'$ generate $\mathbb{Z}^2$. The moduli space of non singular Harnack curves with Newton polygon $\Delta$ modulo the action of the real torus is the quotient of $S$ by $\Gamma$, or by a subgroup of $\Gamma$ if only positive rescalings are divided out; a free action of a finite group on a Hausdorff space is properly discontinuous, so the quotient map $S\to S/\Gamma$ is a covering map and has the path lifting property.

We use the theorem of Olarte \cite[Theorem 1]{O}, due to Kenyon and Okounkov \cite{KO} for the triangles $d\Sigma$: if $\Delta$ has $m$ edges, as in Definition \ref{def:harnack}, $g$ interior lattice points and $n$ boundary lattice points, the space of Harnack curves with Newton polygon $\Delta$, possibly with isolated double points, modulo the action of the torus, is diffeomorphic to $\mathbb{R}^{m-3}\times\mathbb{R}^{n+g-m}_{\geq0}$. The factor $\mathbb{R}^{m-3}$ records the positions of the first point of the curve on each toric divisor, modulo the action of $\mathrm{PGL}(2,\mathbb{R})$; among the $n+g-m$ other coordinates, $n-m$ are the distances between consecutive points of the curve on the same toric divisor, which may vanish, and $g$ are the areas of the holes of the amoeba, a vanishing area corresponding to an oval shrunk to an isolated double point \cite[Section 5]{O}. We use this statement in the form given in the introduction of \cite{O}, with closed half lines, which is the form consistent with \cite[Section 5]{O}. The non singular curves are those whose $g$ area coordinates are positive, and they form a convex subset of $\mathbb{R}^{m-3}\times\mathbb{R}^{n+g-m}_{\geq0}$, hence a path connected set. Let $P_t=\sum_\beta\sigma(\beta)t^{\lambda(\beta)}z^\beta$ be a polynomial obtained by Viro's patchworking with a convex function $\lambda$ inducing a primitive triangulation of $\Delta$ and the Harnack distribution of signs; for $t$ small its real locus is a non singular Harnack curve \cite{Viro84,IV,Mik}, and for every interior $\alpha$ and $x=-\log t\,\xi_\alpha$, where $\xi_\alpha$ is a point at which $\langle\beta,\xi\rangle-\lambda(\beta)$ is maximal exactly at $\beta=\alpha$ with a gap $\delta>0$, the inequality of Lemma \ref{lem:lopsided} holds as soon as $Nt^\delta<1$, $N$ the number of lattice points. Given $f\in H^\circ$, join the class of $N(f)$ to that of $N(P_t)$ by a path in the moduli space of non singular curves and lift it to $S$; the lift ends at $\epsilon\cdot N(P_t)$ for some $\epsilon\in\Gamma$. The polynomial $Q=\epsilon\cdot N(P_t)$ satisfies the inequality of Lemma \ref{lem:lopsided} at the point $x-\lambda'$, where $\lambda'$ is the rescaling used in $N(P_t)$, since multiplication by constants and the changes $z_j\mapsto\pm e^{\lambda_j}z_j$ only translate the inequality. So $f$ is joined in $H^\circ$ to $Q$, at which $\sigma_\alpha=\sgn(a_\alpha)$ by Lemma \ref{lem:lopsided}, and the identity holds at $f$. The other formulations follow from Lemma \ref{lem:coherence}, from the fact that the point of $Q_{\epsilon(\alpha)}$ over $x\in E_\alpha$ lies inside $O_\alpha$, because $\Log$ restricted to a quadrant is a diffeomorphism mapping the disc bounded by $O_\alpha$ onto the closure of $E_\alpha$, and from Theorem \ref{thm:main}.
\end{proof}

\begin{corollary}\label{cor:components}
The sign pattern of the coefficients is constant on each connected component of $H^\circ$, each of the eight patterns $s\chi(\alpha)(-1)^{\alpha_1\alpha_2}$, $s=\pm1$, $\chi$ a homomorphism to $\{1,-1\}$, occurs, and the connected components of $H^\circ$ are exactly the eight sets of polynomials of $H^\circ$ with a given pattern. The same constancy holds on the connected components of the space of polynomials with Newton polygon $\Delta$ whose real locus satisfies Definition \ref{def:harnack}, possibly with isolated double points, when $\Delta$ is one of the polygons listed in Theorem \ref{thm:main}(ii).
\end{corollary}

\begin{proof}
By Theorem \ref{thm:main}(i), and by Theorem \ref{thm:main}(ii) for the polygons listed there, no coefficient at a lattice point of $\Delta$ vanishes on the spaces considered, so the signs are locally constant. The eight patterns are obtained from one patchworked polynomial by the action of $\Gamma$. In the proof of Theorem \ref{thm:readsigns}, every $f\in H^\circ$ is joined in $H^\circ$ to an element of the orbit of $N(P_t)$ under $\Gamma$, and the eight elements of this orbit have the eight distinct patterns, since $\Gamma$ acts freely on the patterns. So every polynomial of $H^\circ$ is joined to the element of the orbit with its own pattern, and the set of polynomials of $H^\circ$ with a given pattern is connected.
\end{proof}

\section{The parametric characterization}\label{cn:sec:param}

Let $f(z)=\sum_\alpha a_\alpha z^\alpha$ be a reduced real polynomial with two dimensional Newton polygon $\Delta$, $V$ its zero set in $(\mathbb{C}^*)^2$, and use Definition \ref{def:harnack} for Harnack curves, possibly with ordinary real isolated double points. We use the notation of Section \ref{sec:dimers}: for a finite bipartite graph $G$ in the torus whose faces are discs, a Kasteleyn sign $\kappa$ and positive weights $\nu$, $P_{\kappa,\nu}=\det K_{\kappa,\nu}(z,w)$, and for $\beta\in\mathbb{Z}^2$ we put $Z_\beta(\nu)=\sum_{M:h(M)=\beta}\nu(M)$, the partition function of the perfect matchings with height change $\beta$.

The following statement is a reformulation of the realization theorems \cite{KO}, \cite[Theorem 49 and Proposition 31]{BCdT} and of the sign formula \cite[Proposition 3.1]{KOS}, combined as in Sections \ref{sec:dimers}, \ref{sec:realization} and \ref{sec:proof}; we state it because it is the exact counterpart of the third statement of Theorem \ref{cn:thm:ASW}.

\begin{theorem}[Kenyon, Okounkov; Boutillier, Cimasoni, de Tili\`ere; Kenyon, Okounkov, Sheffield]\label{cn:thm:param}
(a) If the real locus of $f$ is a non singular Harnack curve, or a Harnack curve with isolated real double points and $\Delta=d\Sigma$, then there are a finite bipartite graph $G$ in the torus whose faces are discs, positive weights $\nu$ on $G$, a sign $s$, a homomorphism $\chi:\mathbb{Z}^2\to\{1,-1\}$, a constant $C>0$ and a vector $p\in\mathbb{Z}^2$ such that, for every $\alpha\in\mathbb{Z}^2$,
$$a_\alpha=s\,\chi(\alpha)(-1)^{\alpha_1\alpha_2}\,C\,Z_{\alpha-p}(\nu).$$
The graph can be chosen minimal, with Newton polygon a translate of $\Delta$.

(b) Conversely, if such data exist, the real locus of $f$ is a Harnack curve, possibly with ordinary real isolated double points.
\end{theorem}

\begin{proof}
Assume the hypothesis of (a). By the realization theorem (Theorem \ref{thm:realization}) and Lemma \ref{lem:proportional}, $f(az_1,bz_2)=c\,z^{-m}P_{\kappa,\nu}(z)$ for a minimal graph $G$, positive weights $\nu$, $(a,b)\in(\mathbb{R}^*)^2$ and $c\in\mathbb{R}^*$. By Corollary \ref{cor:suppP}, the coefficient of $P_{\kappa,\nu}$ at $c'+\beta$ is $s'\chi'(\beta)(-1)^{\beta_1\beta_2}Z_\beta(\nu)$. Hence $a_\alpha a^{\alpha_1}b^{\alpha_2}=c\,s'\chi'(\alpha-p)(-1)^{(\alpha_1-p_1)(\alpha_2-p_2)}Z_{\alpha-p}(\nu)$ with $p=c'-m$. The positive factor $|a|^{\alpha_1}|b|^{\alpha_2}$ can be absorbed into the weights: multiplying the weight of every edge $e$ by $|a|^{-e\cdot\gamma_1}|b|^{-e\cdot\gamma_2}$ multiplies $\nu(M)$ by $|a|^{-e_1(M)}|b|^{-e_2(M)}$, with $e(M)=h(M)+e(M_0)$, that is $Z_\beta$ by $|a|^{-\beta_1}|b|^{-\beta_2}$ times a constant; and the remaining signs combine, as in the proof of Theorem \ref{thm:main}, into $s\chi(\alpha)(-1)^{\alpha_1\alpha_2}$. This gives the formula with $C>0$.

Conversely, assume the formula, as in (b). The polynomial $g(z)=\sum_\beta s'\chi'(\beta)(-1)^{\beta_1\beta_2}Z_\beta(\nu)z^\beta$, where $s'$ and $\chi'$ are attached to a Kasteleyn sign $\kappa$ by Corollary \ref{cor:suppP}, is a monomial times $P_{\kappa,\nu}$, and its real locus is a Harnack curve by the theorem of Kenyon, Okounkov and Sheffield \cite[Theorem 5.1]{KOS}. The formula says that $f$ is obtained from $g$ by a translation of the exponents, a change of variables $z_j\mapsto\pm z_j$ and multiplication by a non zero constant, because two sign functions of the form $s\chi(\alpha)(-1)^{\alpha_1\alpha_2}$ differ by a constant times a homomorphism. Since $f$ is reduced, by the standing assumption of this section, so are $g$ and $P_{\kappa,\nu}$; the support of $g$ is $\supp(f)-p$ up to the sign changes, so the Newton polygon of $P_{\kappa,\nu}$ is a translate of $\Delta$, and Definition \ref{def:harnack} applies to $g$. These operations preserve the Harnack property.
\end{proof}

In one variable the polynomial $\prod_{i=1}^d(1+\rho_it)$ is the partition function of the subsets of $\{1,\dots,d\}$ weighted by the products of the $\rho_i$, counted by their size; Theorem \ref{cn:thm:param} replaces subsets by perfect matchings and size by height change. Kenyon and Okounkov compare their parametrization of Harnack curves by positive dimer weights to the classical parametrization of totally positive matrices \cite{KO}. Theorem \ref{cn:thm:param} is the counterpart of the third statement of Theorem \ref{cn:thm:ASW}; the question is whether the second one, a condition on the coefficient array itself, has a counterpart.

\section{Polygons of lattice width one}

If $\Delta$ has lattice width one, after an affine automorphism of $\mathbb{Z}^2$ we may assume that $\Delta$ lies in the strip $0\leq\alpha_2\leq1$, so that $f=p_0(z_1)+z_2p_1(z_1)$, with $p_0$ and $p_1$ Laurent polynomials in one variable, the polynomials of the bottom and top faces when these are edges.

The following theorem is a reformulation, in the language of P\'olya frequency sequences, of the description of rational Harnack curves, compare \cite{KO}, and Brugall\'e \cite{Bru} and Lang \cite{La} for the characterization of rational simple Harnack curves by the cyclic order of their points on the toric divisors.

\begin{theorem}\label{thm:width1}
Let $f=p_0(z_1)+z_2p_1(z_1)$ be reduced, with two dimensional Newton polygon in the strip $0\leq\alpha_2\leq1$. Then the real locus of $f$ is a Harnack curve if and only if all the roots of $p_0$ in $\mathbb{C}^*$ are real of one sign $\eta$ and all the roots of $p_1$ in $\mathbb{C}^*$ are real of the opposite sign $-\eta$; it is then non singular. Equivalently, the coefficient sequences of $p_0$ and $p_1$ are P\'olya frequency sequences after normalization of the signs, with the sign patterns $(-\eta)^k$ and $\eta^k$ respectively.
\end{theorem}

\begin{proof}
Write $p_0=z_1^{i_0}\tilde p_0$ and $p_1=z_1^{i_1}\tilde p_1$ with $\tilde p_j$ polynomials with non zero constant terms, of degrees $\ell_0,\ell_1\geq0$, not both zero since $\Delta$ is two dimensional. Since $f$ has degree one in $z_2$, it is irreducible if and only if $\tilde p_0$ and $\tilde p_1$ have no common root in $\mathbb{C}^*$. Under the condition on the roots there is no common root, since the roots of $\tilde p_0$ and of $\tilde p_1$ have opposite signs. If the curve is Harnack, there is no common root either: if $f=(z_1-r)f'$ with $r$ a common real root, then $f'=p_0'(z_1)+z_2p_1'(z_1)$ still has degree one in $z_2$, and $p_0'(r)$, $p_1'(r)$ do not both vanish since $f$ is reduced; so the closure of the vertical line $\{z_1=r\}$ meets the closure of the curve of $f'$ at the real point where $z_2=-p_0'(r)/p_1'(r)\in\mathbb{R}\cup\{\infty\}$, which lies in $(\mathbb{R}^*)^2$ or on the bottom or top divisor. At this point $\overline V$ has two real branches, so it is a singular point which is either on a toric divisor or a non isolated real singular point of $\mathbb{R}V$, both excluded by Definition \ref{def:harnack}; and a common non real root $\zeta$ would give the two lines $\{z_1=\zeta\}$ and $\{z_1=\bar\zeta\}$ in $V$, each meeting the closure of the graph at a non real point, which would be a non real singular point of $\overline V$, excluded by the same definition. So in both directions $p_0$ and $p_1$ are coprime. The curve is the graph $z_2=-p_0(z_1)/p_1(z_1)$, of genus zero, $g=0$, non singular in the torus, and its closure in $X_\Delta$ is the closure of the graph of a rational function of $z_1$, a smooth rational curve whose real part is a circle parametrized by $z_1\in\mathbb{RP}^1$.

The edges of $\Delta$ are the bottom face, which is an edge when $\ell_0\geq1$, with polynomial $\tilde p_0$, the top face, an edge when $\ell_1\geq1$, with polynomial $\tilde p_1$, and two side edges of height increment one, which are primitive, met by the curve at the limits $z_1\to0$ and $z_1\to\infty$. Along the real circle parametrized by $z_1\in\mathbb{RP}^1$ the curve meets the bottom divisor at the real roots of $\tilde p_0$, the top divisor at the real roots of $\tilde p_1$, the left side divisor at $z_1=0$ and the right side divisor at $z_1=\infty$.

If the roots of $\tilde p_0$ are real of sign $\eta$ and those of $\tilde p_1$ real of sign $-\eta$, then, travelling along the circle from $z_1=0$ through the half line $\{\eta z_1>0\}$ to $z_1=\infty$ and back through $\{\eta z_1<0\}$, one meets the left divisor, all the points of the bottom divisor, the right divisor, all the points of the top divisor, which is the cyclic order of the edges of $\Delta$, the intersection multiplicities on each divisor adding up to its lattice length because all the roots are real. The curve has $g+1=1$ component and is non singular, so it satisfies Definition \ref{def:harnack}, the arcs $\theta_j$ being disjoint closed arcs around the groups of points on each divisor.

Conversely, if the curve is Harnack, Theorem \ref{thm:boundary}, the boundary theorem, shows that the roots of $\tilde p_0$ are real of one sign $\eta_0$ and those of $\tilde p_1$ real of one sign $\eta_1$, all met by the unique component, which is the real circle, inside arcs $\theta_j$ met in the cyclic order bottom, right side, top, left side. On the circle the points $z_1=0$ and $z_1=\infty$ separate the two half lines; if both faces are edges and $\eta_1=\eta_0$, all the points of the bottom and top divisors lie on the same open half line, so between the arc of the bottom edge and the arc of the top edge one of the two arcs of the circle contains no side divisor point, which contradicts the cyclic order, in which the bottom and top arcs are separated on both sides by a side divisor. Hence $\eta_1=-\eta_0$. The last statement follows from Theorem \ref{cn:thm:ASW} applied to $\tilde p_0(-\eta t)$ and $\tilde p_1(\eta t)$, up to their signs.
\end{proof}

So for polygons without interior lattice point and of lattice width one, Harnack polynomials are characterized by the total nonnegativity of the Toeplitz matrices of their two rows, after normalization of the signs, exactly as in one variable. By the classical classification of lattice polygons without interior lattice points, due to Arkinstall, Khovanskii, Koelman and Schicho, see \cite{BN}, such a polygon has lattice width at most one, except the triangle $2\Sigma=\conv\{(0,0),(2,0),(0,2)\}$, up to affine automorphisms of $\mathbb{Z}^2$; for $2\Sigma$ the Harnack curves are the real conics in maximal position with respect to the three coordinate lines, a case covered by the dimer proof, see Remark \ref{rem:width2complete}.

\section{Interior lattice points: no condition on lines suffices}

We show by the simplest example that, as soon as $\Delta$ has an interior lattice point, the conditions of Corollary \ref{cor:linesigns} and the real rootedness of the line polynomials do not characterize Harnack polynomials.

\begin{theorem}\label{thm:circuit}
Let $\Delta$ be the triangle with vertices $(-1,-1)$, $(1,0)$, $(0,1)$, whose lattice points are its vertices and the interior point $(0,0)$, and let
$$f_c(z_1,z_2)=\frac{1}{z_1z_2}+z_1+z_2+c,\qquad c\in\mathbb{R}^* .$$
Every lattice line meets $\Delta$ in at most two lattice points, $f_c$ has full support, and it satisfies the sign rule $\sgn(a_\alpha)=s\chi(\alpha)(-1)^{\alpha_1\alpha_2}$ if and only if $c<0$. Its real locus is a Harnack curve if and only if $c\leq-3$, with an isolated real double point at $(1,1)$ when $c=-3$. In particular, for $-3<c<0$, $f_c$ has full support and the signs predicted by Theorem \ref{thm:main}, but it is not Harnack.
\end{theorem}

\begin{proof}
The area of $\Delta$ is $|\det((2,1),(1,2))|/2=3/2$, its edges $(2,1)$, $(-1,1)$, $(-1,-2)$ are primitive, so it has three boundary lattice points and, by Pick's formula, one interior lattice point, $(0,0)$. No three of the four lattice points are collinear, which gives the statement on lines. The sign rule, applied to the triangle $(0,0)$, $(1,0)$, $(0,1)$ of area $1/2$, gives $s=\sgn(c)$, $\chi(1,0)=\chi(0,1)=\sgn(c)$, and then requires $\sgn(a_{(-1,-1)})=s\chi(-1,-1)(-1)^{1}=-\sgn(c)\cdot\sgn(c)^2=-\sgn(c)$; since $a_{(-1,-1)}=1$, this holds if and only if $c<0$. There is no lattice parallelogram of area one in $\Delta$, so the sign rule is exactly this condition.

If $c>0$, the sign rule fails, so $f_c$ is not Harnack by Theorem \ref{thm:main}, which applies in both its parts since $\Delta$ has lattice width two in the direction $(1,-1)$. If $c<0$, then $f_c=\mathcal{B}-|c|$ with $\mathcal{B}=z_1^{-1}z_2^{-1}+z_1+z_2$, whose boundary coefficients are positive and whose edge polynomials are linear, hence real rooted; the minimum of $e^{-x_1-x_2}+e^{x_1}+e^{x_2}$ is $m(b)=3$, attained only at $x=0$, by the inequality between arithmetic and geometric means. By Theorem \ref{cn:thm:charg1}, $f_c$ is Harnack if and only if $|c|\geq3$, and by Theorem \ref{cn:thm:g1} its curve has an isolated real double point, at $e^{x_*(b)}=(1,1)$, exactly when $c=-3$.
\end{proof}

The condition $c\leq-3$ for the coefficients $(1,1,1,c)$ is, by homogeneity under rescalings of the variables and of $f$, the inequality
$$|a_{(0,0)}|^3\geq27\,|a_{(-1,-1)}a_{(1,0)}a_{(0,1)}|$$
together with the sign rule. It is the condition that the discriminant of the circuit, whose zero set in the space of coefficients is the image of the singular curves, is crossed on the correct side. This agrees with the description of the amoebas of polynomials supported on a simplex with one interior lattice point by Theobald and de Wolff \cite{TdW}, according to which the hole of order $(0,0)$ exists exactly when the interior coefficient lies outside a region bounded by a hypocycloid determined by the discriminant, and with the circuit number of Iliman and de Wolff \cite{IdW}, which here equals $3(|a_{(-1,-1)}a_{(1,0)}a_{(0,1)}|)^{1/3}$; that the orders of the components of the complement of the amoeba are distinct lattice points of $\Delta$ is due to Forsberg, Passare and Tsikh \cite{FPT}. In one variable, the analogous condition for $c_0+c_1t+c_2t^2$ is $c_1^2\geq4c_0c_2$, which is the positivity of a minor; the condition above is cubic, and it is not a minor of a matrix built from the coefficients by a Toeplitz type construction.

So neither full support with the sign rule, nor these together with the real rootedness of all the line polynomials, which is the line by line counterpart of the theorem of Aissen, Schoenberg, Whitney and Edrei, characterize Harnack polynomials when $\Delta$ has interior lattice points. The missing conditions concern the existence of the holes of the amoeba attached to the interior lattice points, and in the simplest case of Theorem \ref{thm:circuit} they take the form of a discriminant inequality.

\section{One interior lattice point}\label{cn:sec:g1}

\subsection{Setting}

We use Definition \ref{def:harnack}, Theorem \ref{thm:main}, which we call the main theorem, and Theorem \ref{thm:readsigns}, which we call the reading theorem: for a non singular Harnack polynomial $f$ and an interior lattice point $\alpha$, if $x$ lies in the hole of order $\alpha$ of the amoeba, then $\sgn f(\epsilon_1e^{x_1},\epsilon_2e^{x_2})=\epsilon^\alpha\sgn(a_\alpha)$ for all $\epsilon\in\{1,-1\}^2$. The reading theorem rests on the connectedness of the space of non singular Harnack curves with a given Newton polygon, due to Kenyon and Okounkov for the triangles $d\Sigma$ \cite{KO} and to Olarte in general \cite{O}. It is used only in the necessity part of Theorem \ref{cn:thm:g1}, through which it enters Theorem \ref{cn:thm:charg1}, and in Remark \ref{cn:prop:necessary}; in lattice width two the connectedness is not needed, by Proposition \ref{cn:prop:holes}.

Let $\Delta$ be a lattice polygon with exactly one interior lattice point, which we place at the origin. It is classical that every edge of $\Delta$ then lies at lattice distance one from the origin, that is $\Delta$ is reflexive \cite{PRV}. Let $\beta_1,\dots,\beta_N$ be the boundary lattice points in counterclockwise order, indices modulo $N$. Since consecutive points lie on a common edge at lattice distance one from $0$, $\det(\beta_i,\beta_{i+1})=1$; so the triangles $\conv\{0,\beta_i,\beta_{i+1}\}$ have area $1/2$ and form a unimodular triangulation of $\Delta$.

\subsection{Normalization of the signs}

\begin{lemma}\label{cn:lem:normalize}
Let $f(z)=a_0+\sum_ib_iz^{\beta_i}$ be a real polynomial with Newton polygon $\Delta$ and full support, whose signs satisfy $\sgn(a_\alpha)=s\chi(\alpha)(-1)^{\alpha_1\alpha_2}$ for a sign $s$ and a homomorphism $\chi$, as Harnack polynomials do. Then there is a unique $\epsilon\in\{1,-1\}^2$ such that $\sgn\bigl(b_i\epsilon^{\beta_i}\bigr)=-\sgn(a_0)$ for every $i$. Consequently $\tilde f(z)=-\sgn(a_0)f(\epsilon_1z_1,\epsilon_2z_2)$ has positive boundary coefficients and a negative constant coefficient.
\end{lemma}

\begin{proof}
Translating the exponents only multiplies the sign function by a constant and a character, so we may use the formula with the origin at the interior point; then $\sgn(a_0)=s$. Put $\psi=\chi\cdot\epsilon$, where $\epsilon$ is viewed as the homomorphism $\alpha\mapsto\epsilon^\alpha$, and $q(\alpha)=\alpha_1\alpha_2$. Then $\sgn(b_i\epsilon^{\beta_i})=s\,G(\beta_i)$ with $G(\beta)=(-1)^{q(\beta)}\psi(\beta)$, and we want $G(\beta_i)=-1$ for all $i$. Since $\beta_1,\beta_2$ is a basis of $\mathbb{Z}^2$, the homomorphism $\psi$ can be chosen, in a unique way, with $\psi(\beta_1)=-(-1)^{q(\beta_1)}$ and $\psi(\beta_2)=-(-1)^{q(\beta_2)}$, that is $G(\beta_1)=G(\beta_2)=-1$; this determines $\epsilon=\psi\chi$.

We show by induction that $G(\beta_{i+1})=-1$ when $G(\beta_{i-1})=G(\beta_i)=-1$. From $\det(\beta_{i-1},\beta_i)=\det(\beta_i,\beta_{i+1})=1$ we get $\det(\beta_{i-1}+\beta_{i+1},\beta_i)=0$, so $\beta_{i-1}+\beta_{i+1}=k\beta_i$ for an integer $k$, because $\beta_i$ is primitive. With $q(a+b)=q(a)+q(b)+a_1b_2+a_2b_1$, $q(k\beta_i)=k^2q(\beta_i)\equiv kq(\beta_i)$, $q(-\beta_{i-1})=q(\beta_{i-1})$, and the cross term $-k\bigl((\beta_i)_1(\beta_{i-1})_2+(\beta_i)_2(\beta_{i-1})_1\bigr)\equiv k\det(\beta_i,\beta_{i-1})\equiv k$ modulo two, we find $q(\beta_{i+1})\equiv kq(\beta_i)+q(\beta_{i-1})+k$. Since $\psi(\beta_{i+1})=\psi(\beta_i)^k\psi(\beta_{i-1})$, we get $G(\beta_{i+1})=G(\beta_i)^kG(\beta_{i-1})(-1)^k=(-1)^k\cdot(-1)\cdot(-1)^k=-1$. Going around the boundary proves the claim. Uniqueness: any $\epsilon'$ with the property gives $\psi'$ with $G'(\beta_1)=G'(\beta_2)=-1$, hence $\psi'=\psi$ on a basis.
\end{proof}

From now on, $f(z)=\mathcal{B}(z)-c$ with $\mathcal{B}(z)=\sum_ib_iz^{\beta_i}$, $b_i>0$, and $c>0$. On the positive quadrant, in logarithmic coordinates, $\mathcal{B}(e^x)=\sum_ib_ie^{\langle\beta_i,x\rangle}$ is strictly convex, since the $\beta_i$ span $\mathbb{R}^2$, and it tends to $+\infty$ at infinity, since $0$ is interior to $\conv\{\beta_i\}$: for every unit vector $u$ some $\beta_i$ has $\langle\beta_i,u\rangle>0$. So it has a unique minimum point $x_*(b)$ and minimum value $m(b)$.

By the duality of geometric programming \cite{DPZ}, $m(b)=\max\prod_i(b_i/\lambda_i)^{\lambda_i}$, the maximum being over the vectors $\lambda$ with $\lambda_i\geq0$, $\sum_i\lambda_i=1$ and $\sum_i\lambda_i\beta_i=0$; for circuits, $m(b)$ is the circuit number of Iliman and de Wolff \cite{IdW}. We only use the definition of $m(b)$ as a minimum. For the triangle with vertices $\beta_1=(-1,-1)$, $\beta_2=(1,0)$, $\beta_3=(0,1)$, the inequality between arithmetic and geometric means gives $m(b)=3(b_1b_2b_3)^{1/3}$, since the product of the three terms $b_ie^{\langle\beta_i,x\rangle}$ is $b_1b_2b_3$.

\subsection{Necessity, and the structure of the Harnack set}

\begin{lemma}\label{cn:lem:isotopy}
Let $b$ have positive entries, and assume that every edge polynomial of $\mathcal{B}$ has only real roots. For $c>m(b)$ the image $O_c$ under $x\mapsto e^x$ of the boundary of $\{x:\mathcal{B}(e^x)<c\}$ is an oval of the real curve of $\mathcal{B}-c$ in the positive quadrant, and for $c=m(b)$ the point $e^{x_*(b)}$ is an ordinary isolated real double point of that curve. If $\mathcal{B}-c$ is irreducible, then for $c>m(b)$ the curve $\overline V_c$ of $\mathcal{B}-c$ is non singular and $\mathbb{R}\overline V_c$ consists of $O_c$ and of one component $C_c$ containing all the points on the toric divisors, and for $c=m(b)$ the point $e^{x_*(b)}$ is the only singular point of $\overline V_c$. If moreover the edge polynomials have simple roots and $\mathcal{B}-c$ is irreducible for every $c>m(b)$, then either $\mathcal{B}-c$ is Harnack for every $c>m(b)$, or for none.
\end{lemma}

\begin{proof}
For $c>m(b)$, the set $\{x:\mathcal{B}(e^x)<c\}$ is a non empty bounded convex open set, by the strict convexity and the properness of $\mathcal{B}(e^x)$, and its boundary is a smooth closed curve, because $c$ is not a critical value of $\mathcal{B}(e^x)$; its image under $x\mapsto e^x$ is an oval $O_c$ of the real curve $\mathbb{R}V_c$ of $f_c=\mathcal{B}-c$ in the positive quadrant. For $c=m(b)$ the point $e^{x_*}$ is an isolated real point of $\mathbb{R}V_c$ at which the Hessian of $f_c$ is positive definite, an ordinary isolated real double point. Each edge polynomial has only real roots, so the closure of $\mathbb{R}V_c$ meets every real toric divisor, at points which are not on $O_c$; so $\mathbb{R}\overline V_c$ has at least two connected components. For an irreducible real curve whose closure in $X_\Delta$ has arithmetic genus $p_a$, the number of connected components of the real part, isolated points included, is at most $p_a+1$ minus the total $\delta$-invariant of the singular points which are not isolated real points, by Harnack's inequality \cite{Har} applied to the normalization; here $p_a=1$ by Khovanskii's theorem \cite{Kh}. For $c>m(b)$, this forces $V_c$ to be non singular and $\mathbb{R}\overline V_c$ to consist of exactly two components, the oval $O_c$ and a component $C_c$ containing all the points on the toric divisors; for $c=m(b)$ it forces the double point to be the only singular point.

The edge polynomials do not depend on $c$ and have simple roots, so the closures $\overline V_c$, $c>m(b)$, form a smooth family of non singular curves in $X_\Delta$, meeting the toric divisors transversally at points which do not depend on $c$, and avoiding the fixed points of $X_\Delta$. By the isotopy lemma of Thom \cite{Thom} applied to the real parts, the pairs $(\mathbb{R}X_\Delta,\mathbb{R}\overline V_c)$, $c>m(b)$, are isotopic through homeomorphisms preserving each real divisor. Definition \ref{def:harnack} is invariant under such isotopies, so either all $\mathcal{B}-c$ with $c>m(b)$ are Harnack, or none is.
\end{proof}

The necessity part of the following theorem uses the reading theorem.

\begin{theorem}\label{cn:thm:g1}
Let $\Delta$ have exactly one interior lattice point $0$, and let $f$ be a real irreducible polynomial with Newton polygon $\Delta$.

If the real locus of $f$ is a Harnack curve, possibly with an isolated real double point, then, after the normalization of Lemma \ref{cn:lem:normalize}, $f=\mathcal{B}-c$ with all $b_i>0$ and $c>0$, every edge polynomial has only real roots, which are negative, equivalently its coefficient sequence is a P\'olya frequency sequence, and $c\geq m(b)$, with equality exactly when the curve has an isolated real double point, which is then $e^{x_*(b)}$.
\end{theorem}

\begin{proof}
Assume first that $f$ is Harnack. By Theorem \ref{thm:main}, $f$ has full support and the sign pattern of Lemma \ref{cn:lem:normalize}: by part (i) if the curve is non singular, and by part (ii) if it has an isolated double point, since a polygon with exactly one interior lattice point has lattice width at most three, by the classification of the sixteen reflexive polygons \cite{PRV}; so after the normalization $f=\mathcal{B}-c$ with $b_i>0$ and $c>0$; these operations preserve the Harnack property. By Theorem \ref{thm:boundary}, the boundary theorem, each edge polynomial has only real roots of one sign; its coefficients being positive, the roots are negative, and by the theorem of Aissen, Schoenberg, Whitney and Edrei this is equivalent to the P\'olya frequency property \cite{ASW,Ed}.

Assume moreover that the curve is non singular. Since $g=1$, the amoeba has one hole, of order $0$, by Mikhalkin's description of Harnack amoebas \cite{Mik} and by the theorem of Forsberg, Passare and Tsikh \cite{FPT}. For $x$ in the hole, the reading theorem gives $\sgn f(e^{x_1},e^{x_2})=\sgn(a_0)=-1$, that is $\mathcal{B}(e^x)<c$, so $c>m(b)$. Assume now that the curve has a singular point $p$. By Definition \ref{def:harnack} the singular points of $\overline V$ are isolated real double points lying in the torus, each of them a component of $\mathbb{R}\overline V$; since there are $g+1=2$ components and one of them meets the divisors, $p$ is the only singular point of $\overline V$, and $\mathbb{R}\overline V=C\cup\{p\}$. The point $p$ is a real critical point of $f$, hence of $\mathcal{B}$, with $\mathcal{B}(p)=c$, and near $p$ there are real analytic coordinates $(u,w)$ in which $f=\sigma(u^2+w^2)$ for a sign $\sigma$. For $\delta>0$ put $c_\delta=c+\sigma\delta$, so that $\mathcal{B}-c_\delta=f-\sigma\delta=\sigma(u^2+w^2-\delta)$ near $p$. We show that $\mathcal{B}-c_\delta$ is a non singular Harnack polynomial for $\delta$ small.

Let $U$ be a small closed disc around $p$ in the coordinates $(u,w)$. Inside $U$ the real curve of $\mathcal{B}-c_\delta$ is the circle $u^2+w^2=\delta$, and its complex curve is non singular near $p$, the only critical point of $f-\sigma\delta$ near $p$ being $p$, with the non zero value $-\sigma\delta$. The polynomials $\mathcal{B}-c_\delta$ have the same edge polynomials and vertex coefficients as $f$, so Lemma \ref{lem:stability}, applied as $\delta\to0$ with the first alternative at $p$, shows that $\mathcal{B}-c_\delta$ is a non singular Harnack polynomial for $\delta$ small.

By the non singular case, $c_\delta>m(b)$, and, by Lemma \ref{cn:lem:isotopy}, the curve of $\mathcal{B}-c_\delta$ has an oval $O_{c_\delta}$ in the positive quadrant, the boundary of the image of $\{x:\mathcal{B}(e^x)<c_\delta\}$. Since a non singular Harnack curve with $g=1$ has exactly one oval, $O_{c_\delta}$ is the small oval around $p$; letting $\delta\to0$ we get that $p$ lies in the positive quadrant. There $p$ is a critical point of the strictly convex function $\mathcal{B}(e^x)$, written in logarithmic coordinates, hence its minimum point $e^{x_*(b)}$, and $c=\mathcal{B}(p)=m(b)$.
\end{proof}

\subsection{A direct gluing for a large interior coefficient}

Let $\mathcal{R}$ be the set of vectors $b=(b_1,\dots,b_N)$ of positive numbers such that, for every edge $E$ of $\Delta$, the edge polynomial of $\mathcal{B}(z)=\sum_ib_iz^{\beta_i}$ along $E$ has only real simple roots. Fix $b\in\mathcal{R}$ and put $f_c=\mathcal{B}-c$. We show directly, by a gluing argument in the spirit of Viro's patchworking but without using the patchworking theorem, that $f_c$ is a non singular Harnack curve for $c$ large.

The edges are $E_1,\dots,E_m$, in counterclockwise order, $E_j$ going from the vertex $w_j$ to the vertex $w_{j+1}=w_j+\ell_jv_j$, with $v_j$ primitive and indices modulo $m$. Since $E_j$ lies at lattice distance one from $0$, its primitive outer normal $\nu_j$ satisfies $\langle\beta,\nu_j\rangle=1$ for the lattice points $\beta$ of $E_j$ and $\langle\beta,\nu_j\rangle\leq0$ for the other lattice points of $\Delta$, these numbers being integers smaller than one. The triangle with vertices $0$, $w_j$, $w_j+v_j$ is one of the triangles of area $1/2$ of the fan triangulation, so $(w_j,v_j)$ is a basis of $\mathbb{Z}^2$, and so is $(w_{j+1},v_j)$. We write $p_j(s)=\sum_{k=0}^{\ell_j}b_{w_j+kv_j}s^k$ for the edge polynomial, whose roots are $-r_{j,1},\dots,-r_{j,\ell_j}$ with $0<r_{j,1}<\dots<r_{j,\ell_j}$. Let $K$ be an integer larger than the absolute values of the coordinates of all lattice points of $\Delta$ in all the bases $(w_j,v_j)$, larger than $|\langle\beta,\nu_{j-1}+\nu_j\rangle|$ for all $\beta$ and $j$, and larger than $\max_j\ell_j$.

\begin{lemma}\label{cn:lem:parity}
No boundary lattice point of $\Delta$ lies in $2\mathbb{Z}^2$. Consequently, for every boundary lattice point $\beta$ there is exactly one $\epsilon(\beta)\in\{1,-1\}^2$ different from $(1,1)$ with $\epsilon(\beta)^\beta=1$. Moreover $\epsilon(w_j)^{v_j}=\epsilon(w_{j+1})^{v_j}=-1$ for every $j$, and an element $\epsilon\neq(1,1)$ of $\{1,-1\}^2$ with $\epsilon^{v_j}=-1$ satisfies either $\epsilon^{w_j}=1$, in which case $\epsilon=\epsilon(w_j)$, or $\epsilon^{w_j}=-1$.
\end{lemma}

\begin{proof}
If $\beta=2\beta'$ with $\beta'\in\mathbb{Z}^2$, then $\beta'$ is the midpoint of the segment from the interior point $0$ to the point $\beta$ of $\Delta$, hence lies in the interior of $\Delta$, and $\beta'\neq0$; this contradicts the uniqueness of the interior lattice point. So the homomorphism $\epsilon\mapsto\epsilon^\beta$ from $\{1,-1\}^2$ to $\{1,-1\}$ is not trivial, and its kernel has two elements, $(1,1)$ and one other element $\epsilon(\beta)$. If $\epsilon(w_j)^{v_j}=1$, then $\epsilon(w_j)$ is trivial on the basis $(w_j,v_j)$, hence equal to $(1,1)$, which is excluded; the same argument applies to $(w_{j+1},v_j)$. The last assertion is the definition of $\epsilon(w_j)$.
\end{proof}

For $\epsilon\in\{1,-1\}^2$ and $x\in\mathbb{R}^2$ write $\epsilon e^x=(\epsilon_1e^{x_1},\epsilon_2e^{x_2})$, put $R=\log c$, and consider
$$F_\epsilon(x)=\frac{f_c(\epsilon e^x)}{c}=\sum_ib_i\epsilon^{\beta_i}e^{\langle\beta_i,x\rangle-R}-1,$$
whose zero set $Z_\epsilon$ is the image under $\Log$ of the part of the real curve lying in the open quadrant $\epsilon$. For $\epsilon=(1,1)$ the zero set is the boundary of the convex set $\{x:\mathcal{B}(e^x)<c\}$, the oval $O_c$ of Lemma \ref{cn:lem:isotopy}, as soon as $c>m(b)$. We now study the three other quadrants.

Near the edge $E_j$ we use the unimodular linear coordinates $\sigma=\langle v_j^*,x\rangle$ and $\tau=\langle w_j^*,x\rangle$ defined by the dual basis, that is by $\langle w_j+kv_j,x\rangle=\tau+k\sigma$ for the points of the edge; a lattice point $\beta=aw_j+kv_j$ of $\Delta$ satisfies $a=\langle\beta,\nu_j\rangle$, because $\langle w_j,\nu_j\rangle=1$ and $\langle v_j,\nu_j\rangle=0$, so $a\leq0$ unless $\beta\in E_j$, and $\langle\beta,x\rangle=a\tau+k\sigma$. Putting $t=\tau-R$, we get
$$F_\epsilon=e^tg_{j,\epsilon}(\sigma)-1+\mathcal{E}_{j,\epsilon},\qquad g_{j,\epsilon}(\sigma)=\epsilon^{w_j}p_j\bigl(\epsilon^{v_j}e^\sigma\bigr),\qquad\mathcal{E}_{j,\epsilon}=\sum_{\beta\notin E_j\cup\{0\}}b_\beta\epsilon^\beta e^{a\tau+k\sigma-R}.$$
In the affine chart of the toric surface $X_\Delta$ attached to $E_j$, with coordinates $\mu_1=z^{v_j}$ and $\mu_2=z^{-w_j}$, the divisor $D_j$ of the edge is $\{\mu_2=0\}$, since $\langle -w_j,\nu_j\rangle=-1$, and the point $\epsilon e^x$ has the coordinates $\mu_1=\epsilon^{v_j}e^\sigma$, $\mu_2=\epsilon^{w_j}e^{-\tau}$. So $\tau\to+\infty$ with $\sigma$ bounded means approaching $D_j$ at the point $\mu_1=\epsilon^{v_j}e^\sigma$, and the sign of $\mu_2$ distinguishes the two quadrants having the same sign of $\mu_1$.

We fix the constants as follows. Let $S_0>0$ be such that $|\log r_{j,k}|<S_0$ for all $j,k$, let $C_0=1+\max_i|\log b_i|$, let $N$ be the number of boundary lattice points, and put $L=\log(4NK)+K(S_0+1+2C_0)$, $S=L+2C_0+1$ and $T_0=\log(2N)+C_0+2SK+1$. For every vertex $w$ define
$$D_w=\bigl\{x:\log b_w+\langle w,x\rangle>\log b_\beta+\langle\beta,x\rangle+L\ \text{for every boundary lattice point}\ \beta\neq w\bigr\},$$
an open convex polyhedral set, and for every edge the window $W_j=\{x:|\sigma|\leq2S,\ \tau\geq R-T_0\}$, in the coordinates of $E_j$. Finally let $M(x)=\max_i\bigl(\log b_i+\langle\beta_i,x\rangle\bigr)$.

\begin{lemma}\label{cn:lem:cover}
There is $R_0$ such that, for $R\geq R_0$, the following holds. Every zero of $F_\epsilon$, for every $\epsilon$, satisfies $M(x)\geq R-\log(2N)$. Every point $x$ with $M(x)\geq R-\log(2N)$ lies in the union of the windows $W_j$ and of the sets $D_w$; more precisely it lies in $W_j$, or in $D_{w_j}$ with $\sigma<-2S$, or in $D_{w_{j+1}}$ with $\sigma>2S$, for some $j$. In each window, $|\mathcal{E}_{j,\epsilon}|+|\partial_\sigma\mathcal{E}_{j,\epsilon}|+|\partial_t\mathcal{E}_{j,\epsilon}|\leq C_1e^{-R}$, where $C_1=3KNe^{2C_0+2SK}$ does not depend on $R$.
\end{lemma}

\begin{proof}
If $M(x)<R-\log(2N)$, then $|F_\epsilon(x)+1|\leq Ne^{M(x)-R}<1/2$, so $F_\epsilon(x)\neq0$. Now let $M(x)\geq R-\log(2N)$. Since $0$ is interior to $\Delta$, the function $u\mapsto\max_\beta\langle\beta,u\rangle$ is positive on the unit circle, with a positive minimum $\kappa$, so $M(x)\leq C_0+K'|x|$ and $M(x)\geq\kappa|x|-C_0$, where $K'$ is the maximal norm of a lattice point of $\Delta$; hence $|x|\geq(R-\log(2N)-C_0)/K'$ tends to infinity with $R$. Write $x=|x|u$. There is $\delta>0$ such that for every unit vector $u$ the boundary lattice points $\beta$ with $\langle\beta,u\rangle\geq\max_{\Delta}\langle\cdot,u\rangle-\delta$ lie on a common edge, possibly reduced to one vertex. Indeed, for every unit vector $u_0$ there are $\delta(u_0)>0$ and a neighbourhood $U$ of $u_0$ such that, for $u\in U$, the lattice points $\beta$ with $\langle\beta,u\rangle\geq\max_\Delta\langle\cdot,u\rangle-\delta(u_0)$ lie in the face of $\Delta$ maximizing $\langle\cdot,u_0\rangle$ if this face is an edge, and are equal to $w$ if this face is a vertex $w$ and $u_0$ is interior to its normal cone, because the other lattice points have $\langle\beta,u_0\rangle$ smaller by a positive amount; every unit vector is of one of these two kinds, and by the compactness of the unit circle a uniform $\delta$ exists. Consequently, if $|x|\delta>\Lambda+2C_0$ with $\Lambda=L+4SK+2C_0$, the boundary lattice points $\beta$ with $\log b_\beta+\langle\beta,x\rangle\geq M(x)-\Lambda$ lie on a common edge $E_j$, and the maximum $M(x)$ is attained on $E_j$; we take $R_0$ so large that this holds whenever $M(x)\geq R_0-\log(2N)$, and moreover $R_0>\log m(b)$, $C_1e^{-R_0}\leq1/4$ and $R_0>T_0+L+2C_0+2SK$. The condition $R_0>T_0$ gives $\tau>0$ in the windows, the condition $C_1e^{-R_0}\leq1/4$ is used in Lemma \ref{cn:lem:window}, and the last one ensures that in a window the points outside $E_j$ are dominated by $w_j$ by more than $L$, since there $\log b_\beta+a\tau+k\sigma\leq C_0+2SK$ while $\log b_{w_j}+\tau\geq R-T_0-C_0$.

In the coordinates of $E_j$, every boundary point $\beta$ outside $E_j$ satisfies $\log b_\beta+\langle\beta,x\rangle<M(x)-\Lambda$. Suppose $\sigma<-2S$. For $k\geq1$ we have $\log b_{w_j}+\tau-\bigl(\log b_{w_j+kv_j}+\tau+k\sigma\bigr)\geq-2C_0+2Sk>L$, so $w_j$ dominates the other points of $E_j$ by more than $L$; in particular $M(x)$ is attained at $w_j$, which then dominates the points outside $E_j$ by more than $\Lambda\geq L$; so $x\in D_{w_j}$. Symmetrically, if $\sigma>2S$ then $x\in D_{w_{j+1}}$. If $|\sigma|\leq2S$, then $R-\log(2N)\leq M(x)\leq\tau+C_0+2SK$, so $\tau\geq R-T_0$ and $x\in W_j$.

In $W_j$, every term of $\mathcal{E}_{j,\epsilon}$ has $a\leq0$ and $\tau\geq R-T_0>0$ for $R$ large, hence $e^{a\tau+k\sigma-R}\leq e^{2SK-R}$; the derivatives with respect to $\sigma$ and $t$ multiply each term by $k$ or $a$, of absolute value at most $K$. Summing over at most $N$ terms gives the bound.
\end{proof}

\begin{lemma}\label{cn:lem:vertexarc}
Let $R\geq R_0$ and let $w=w_j$ be a vertex, between the edges $E_{j-1}$ and $E_j$, and $d=\nu_{j-1}+\nu_j$. In $D_w$, the function $F_\epsilon$ has no zero unless $\epsilon^w=1$, and if $\epsilon^w=1$ its derivative in the direction $d$ is positive at every point of $D_w$. Moreover $D_w$ is invariant under the translations $x\mapsto x+sd$, $s\geq0$, and the intersection of $D_w$ with any strip $\{x:|\langle w,x\rangle-y|\leq1\}$ is bounded.
\end{lemma}

\begin{proof}
For a boundary lattice point $\beta\neq w$ we have $\langle\beta,\nu_{j-1}\rangle\leq1$ and $\langle\beta,\nu_j\rangle\leq1$, with equality in both only if $\beta$ lies on $E_{j-1}\cap E_j=\{w\}$; so $\langle\beta,d\rangle\leq1<2=\langle w,d\rangle$, and the defining inequalities of $D_w$ are preserved, and even improved, by the translations $x\mapsto x+sd$ with $s\geq0$. In $D_w$ write
$$F_\epsilon=\epsilon^wb_we^{\langle w,x\rangle-R}(1+\theta)-1,\qquad\partial_dF_\epsilon=\epsilon^wb_we^{\langle w,x\rangle-R}(2+\theta'),$$
with $|\theta|\leq Ne^{-L}\leq1/4$ and $|\theta'|\leq NKe^{-L}\leq1/4$, by the definition of $D_w$ and of $L$. If $\epsilon^w=-1$, then $F_\epsilon<-1$ in $D_w$. If $\epsilon^w=1$, then $\partial_dF_\epsilon>0$ everywhere in $D_w$. For the boundedness, the recession cone of the closure of $D_w$ is the set of directions $u$ with $\langle w,u\rangle\geq\langle\beta,u\rangle$ for all boundary $\beta$, that is the normal cone of $\Delta$ at the vertex $w$; for $u\neq0$ in that cone, $\langle w,u\rangle=\max_\Delta\langle\cdot,u\rangle>0$ because $0$ is interior; so the recession cone of the strip, the line $w^\perp$, meets it only at $0$, and the intersection is bounded.
\end{proof}

\begin{lemma}\label{cn:lem:window}
Let $R\geq R_0$, $j$ fixed and $\epsilon\neq(1,1)$. If $\epsilon^{v_j}=1$, then $F_\epsilon$ has no zero in $W_j$. If $\epsilon^{v_j}=-1$, then $g=g_{j,\epsilon}$ has the simple zeros $\sigma_k=\log r_{j,k}$, $1\leq k\leq\ell_j$, its sign is $\epsilon^{w_j}$ on $(-\infty,\sigma_1)$, $\epsilon^{w_{j+1}}$ on $(\sigma_{\ell_j},\infty)$, and alternates from one interval between consecutive zeros to the next. The zero set $Z_\epsilon\cap W_j$ is the union, over the connected components $I$ of $\{\sigma\in[-2S,2S]:g(\sigma)>0\}$, of the graphs $t=h(\sigma)=-\log g(\sigma)+\log\bigl(1-\mathcal{E}_{j,\epsilon}\bigr)$, $\sigma\in I$, which are smooth arcs along which $\partial_tF_\epsilon\geq1/2$. An arc over an interval ending at a zero $\sigma_k$ has $t\to+\infty$ at that end, and in the chart of $E_j$ its closure reaches the divisor $D_j$ at the point $\mu_1=-r_{j,k}$, transversally.
\end{lemma}

\begin{proof}
If $\epsilon^{v_j}=1$, then $\epsilon^{w_j}=-1$ since $\epsilon\neq(1,1)$ and $(w_j,v_j)$ is a basis, so $g(\sigma)=-p_j(e^\sigma)<0$ and $F_\epsilon\leq-1+C_1e^{-R}<0$ in $W_j$. Let $\epsilon^{v_j}=-1$, so that $g(\sigma)=\epsilon^{w_j}p_j(-e^\sigma)$. The zeros of $s\mapsto p_j(-s)$ for $s>0$ are the $r_{j,k}$, simple, so the zeros of $g$ are the $\sigma_k$, simple, the sign alternates, and $g(\sigma)\to\epsilon^{w_j}b_{w_j}$ as $\sigma\to-\infty$, while $g(\sigma)e^{-\ell_j\sigma}\to\epsilon^{w_j}(-1)^{\ell_j}b_{w_{j+1}}=\epsilon^{w_{j+1}}b_{w_{j+1}}$ as $\sigma\to+\infty$, since $\epsilon^{w_{j+1}}=\epsilon^{w_j}(\epsilon^{v_j})^{\ell_j}$. By the choice of $S_0$, all the $\sigma_k$ lie in $(-S_0,S_0)\subset(-2S,2S)$.

Fix $\sigma\in[-2S,2S]$. If $g(\sigma)\leq0$, then $F_\epsilon\leq-1+C_1e^{-R}<0$ for all $t\geq-T_0$, so there is no zero on this line. If $g(\sigma)>0$, the function $t\mapsto F_\epsilon(\sigma,t)$ satisfies $F_\epsilon\leq-1/2$ where $e^tg(\sigma)\leq1/4$, and $\partial_tF_\epsilon=e^tg(\sigma)+\partial_t\mathcal{E}\geq1/4-C_1e^{-R}>0$ where $e^tg(\sigma)\geq1/4$, and it tends to $+\infty$; so it has exactly one zero, at which $e^tg=1-\mathcal{E}$ and $\partial_tF_\epsilon=1-\mathcal{E}+\partial_t\mathcal{E}\geq1/2$. At $t=-T_0$ we have $e^tg(\sigma)\leq e^{-T_0}Ne^{C_0+2SK}<1/4$, so the zero lies in the window. By the implicit function theorem the zeros form a smooth graph $t=h(\sigma)$ over the open set $\{g>0\}$, with the stated formula; it tends to $+\infty$ exactly at the zeros of $g$.

Near a zero $\sigma_k$ we solve instead for $\sigma$: the equation reads $g(\sigma)=e^{-t}\bigl(1-\mathcal{E}\bigr)$, and since $g'(\sigma_k)\neq0$ while $\partial_\sigma\bigl(e^{-t}(1-\mathcal{E})\bigr)=O(e^{-t})$, the implicit function theorem gives, for $t$ large, a unique solution $\sigma(t)$ near $\sigma_k$, with $\sigma(t)-\sigma_k=O(e^{-t})$ and $\sigma'(t)=O(e^{-t})$. In the chart, $\mu_2=\epsilon^{w_j}e^{-R-t}$ and $\mu_1=-e^{\sigma(t)}$; so the arc converges to $(-r_{j,k},0)$ and $d\mu_1/d\mu_2=-e^{\sigma}\sigma'(t)\,dt/d\mu_2$ stays bounded, since $dt/d\mu_2=-1/\mu_2$ and $\sigma'(t)=O(|\mu_2|)$. The closure of the curve in $X_\Delta$ is non singular at this point, because the edge polynomial has a simple root there, and the arc is the half of the real branch lying on the side of $D_j$ where $\mu_2$ has the sign $\epsilon^{w_j}$.
\end{proof}

\begin{proposition}\label{cn:prop:large}
For every $b\in\mathcal{R}$ and every $c$ large enough, the real locus of $f_c=\mathcal{B}-c$ is a non singular Harnack curve.
\end{proposition}

\begin{proof}
Take $R=\log c\geq R_0$ with $c>m(b)$. In the positive quadrant the real curve is the oval $O_c$, which does not meet the toric divisors since it is compact in the torus. We describe the real curve in the three other quadrants.

Fix an edge $E_j$, and let $\epsilon=\epsilon(w_j)$ and $\epsilon'$ be the two elements different from $(1,1)$ with $\epsilon^{v_j}=\epsilon'^{v_j}=-1$, as in Lemma \ref{cn:lem:parity}; they satisfy $\epsilon^{w_j}=1$ and $\epsilon'^{w_j}=-1$, so that $g_{j,\epsilon'}=-g_{j,\epsilon}$, and they are the two quadrants adjacent, in the chart of $E_j$, to the half $\{\mu_1<0\}$ of the real divisor $D_j$. By Lemma \ref{cn:lem:window} the zeros in $W_j$ of the third quadrant $\epsilon''$, the one with $\epsilon''^{v_j}=1$, are absent, and the zeros of $\epsilon$ and $\epsilon'$ in $W_j$ are arcs over the intervals $[-2S,\sigma_1)$, $(\sigma_2,\sigma_3)$, $(\sigma_4,\sigma_5)$, and so on, for $\epsilon$, and over $(\sigma_1,\sigma_2)$, $(\sigma_3,\sigma_4)$, and so on, for $\epsilon'$, the last interval $(\sigma_{\ell_j},2S]$ belonging to the quadrant in which $z^{w_{j+1}}$ is positive, which is $\epsilon(w_{j+1})$ by Lemma \ref{cn:lem:parity}. At each zero $\sigma_k$ the two arcs ending there, one in each of the quadrants $\epsilon$ and $\epsilon'$, are the two halves of the real branch through $(-r_{j,k},0)\in D_j$. Hence the closure of $\bigcup_\epsilon Z_\epsilon\cap W_j$, read in $\mathbb{R}X_\Delta$, is a single arc $\Theta_j$: it starts at the point of the window with $\sigma=-2S$ in the quadrant $\epsilon(w_j)$, crosses $D_j$ successively at the points $\mu_1=-r_{j,1},\dots,-r_{j,\ell_j}$, transversally, passing alternately into the quadrants $\epsilon'$ and $\epsilon$, and ends at the point of the window with $\sigma=2S$ in the quadrant $\epsilon(w_{j+1})$.

Now fix a vertex $w=w_j$ and the quadrant $\epsilon(w)$, the only quadrant other than $(1,1)$ in which zeros can lie in $D_w$, by Lemma \ref{cn:lem:vertexarc}. Let $Y$ be the set of zeros of $F_{\epsilon(w)}$ in $D_w$. It lies in the strip $|\langle w,x\rangle-R+\log b_w|\leq1$, since $F$ has the sign of $b_we^{\langle w,x\rangle-R}(1+\theta)-1$ with $|\theta|\leq1/4$, so $Y$ is bounded by Lemma \ref{cn:lem:vertexarc}; it is a smooth curve, since $\partial_dF\neq0$; and each line parallel to $d$ meets it at most once, since $F$ is increasing along the part of the line contained in $D_w$, a half line by the invariance. So $Y$ has no closed component, and every component of $Y$ is an arc whose two ends lie on the boundary of $D_w$. At a point $x$ of $\partial D_w$ with $F_{\epsilon(w)}(x)=0$ we have $M(x)\geq R-\log(2N)$, and some boundary point $\beta\neq w$ satisfies $\log b_\beta+\langle\beta,x\rangle=\log b_w+\langle w,x\rangle-L\geq M(x)-\Lambda$; by the proof of Lemma \ref{cn:lem:cover}, $\beta$ and $w$ lie on a common edge, $E_{j-1}$ or $E_j$; say $E_j$, so $\beta=w+kv_j$ with $1\leq k\leq\ell_j$, and the equality gives $k\sigma=\log b_w-\log b_\beta-L$, whence $-2S<\sigma\leq-(L-2C_0)/K<-S_0-1$, while $\tau\geq R-T_0$. So $x\in W_j$, with $\sigma<\sigma_1$, and $x$ lies on the arc of $\Theta_j$ over $[-2S,\sigma_1)$. Along that arc, as $\sigma$ increases, the differences $\log b_w+\tau-(\log b_{w+kv_j}+\tau+k\sigma)$ decrease strictly, while the points outside $E_j$ stay dominated by more than $L$ because $\tau$ is large; so the arc meets $\partial D_w$ in exactly one point, which separates its part in $D_w$, of smaller $\sigma$, from the rest. The same holds on the side of $E_{j-1}$. Therefore $Y\cap\partial D_w$, more precisely the set of ends of $Y$, consists of exactly two points, one in $W_{j-1}$ and one in $W_j$. Since $Y$ is bounded and closed in $D_w$, the limit set of each end of an arc of $Y$ is a connected subset of these two points, hence one point $p$; near $p$ the zero set is the single arc of $\Theta_{j-1}$ or $\Theta_j$ crossing $\partial D_w$ once, so exactly one end of $Y$ converges to each of the two points. An arc of $Y$ cannot have both ends at the same point, so $Y$ is a single arc $A_w$, joining the end of $\Theta_{j-1}$ to the beginning of $\Theta_j$; the parts of $\Theta_{j-1}$ and $\Theta_j$ inside $D_w$ are pieces of $A_w$, and outside the windows and the sets $D_w$ there are no zeros, by Lemma \ref{cn:lem:cover}.

Therefore the closure of the real curve outside the positive quadrant is the single closed curve $C=A_{w_1}\cup\Theta_1\cup A_{w_2}\cup\Theta_2\cup\dots\cup A_{w_m}\cup\Theta_m$, which meets the real divisors $D_1,\dots,D_m$ in this cyclic order, all the points of $D_j$ lying on $\Theta_j$, with $\ell_j$ transverse intersection points on $D_j$, which is the lattice length of $E_j$. The arcs $\Theta_j$, slightly shortened so as to contain only the points of $D_j$, are disjoint closed arcs met in the cyclic order of the edges. The curve is non singular: the zeros are transverse in the windows and in the sets $D_w$, the oval $O_c$ is smooth, and the closure is smooth at the points of the divisors. It has the two components $O_c$ and $C$, that is $g+1$ components with $g=1$. So it satisfies Definition \ref{def:harnack}: it is a non singular Harnack curve.
\end{proof}

\begin{theorem}\label{cn:thm:nonempty}
For every $b\in\mathcal{R}$, the polynomial $\mathcal{B}-c$ is Harnack if and only if $c\geq m(b)$.
\end{theorem}

\begin{proof}
First, $\mathcal{B}-c$ is irreducible for $c>m(b)$. Let $O_c$ be the oval of the positive quadrant of Lemma \ref{cn:lem:isotopy}, along which $\mathcal{B}-c$ vanishes to the first order. Suppose $\mathcal{B}-c=f_1f_2$ with non units $f_1,f_2$, and let $f_1$ be the factor vanishing on $O_c$. The hole $E=\{x:\mathcal{B}(e^x)<c\}$ of the amoeba of $\mathcal{B}-c$ has its boundary $\Log(O_c)$ in the amoeba of $f_1$ and does not meet the amoeba of $f_1$, so it is a bounded component of the complement of the amoeba of $f_1$, whose order $o_1$ is an interior point of the Newton polygon $\Delta_1$ by \cite{FPT}; it also lies in a component of the complement of the amoeba of $f_2$, of order $o_2\in\Delta_2$, and $o_1+o_2=0$, the order of $E$ for $\mathcal{B}-c$. Since $o_1$ is interior to $\Delta_1$, the points $o_1+\gamma$, $\gamma\in\Delta_2\cap\mathbb{Z}^2$, are distinct interior lattice points of $\Delta=\Delta_1+\Delta_2$; as $\Delta$ has only one interior lattice point, $\Delta_2$ has only one lattice point, and $f_2$ is a unit, a contradiction. So $\mathcal{B}-c$ is irreducible for every $c>m(b)$. By Lemma \ref{cn:lem:isotopy}, either all $\mathcal{B}-c$ with $c>m(b)$ are Harnack or none is; by Proposition \ref{cn:prop:large} they are Harnack for $c$ large, hence for all $c>m(b)$. For $c=m(b)$, the polynomial $\mathcal{B}-m(b)$ is the limit of the Harnack polynomials $\mathcal{B}-c$, $c\downarrow m(b)$, with the same Newton polygon, so it is Harnack, possibly with isolated double points, by the closedness lemma (Lemma \ref{lem:closed}, whose proof uses the real form of the converse of the theorem of Mikhalkin and Rullg\aa rd \cite{MR}, Corollary \ref{cor:realconverse}), its only singular point being the isolated double point $e^{x_*(b)}$ by Lemma \ref{cn:lem:isotopy}, $\mathcal{B}-m(b)$ being irreducible as every Harnack polynomial, as shown at the end of this proof. Finally a polynomial defining a Harnack curve is irreducible: by the theorem of Mikhalkin and Rullg\aa rd \cite{MR} its amoeba has area $\pi^2\Area(\Delta)$, while the amoeba of a product $f_1f_2$ of non units is the union of the amoebas of $f_1$ and $f_2$, of area at most $\pi^2\bigl(\Area(\Delta_1)+\Area(\Delta_2)\bigr)<\pi^2\Area(\Delta_1+\Delta_2)$, the mixed area being positive when both polygons are two dimensional, and the amoeba of a factor with a segment as Newton polygon having area zero. So the first part of Theorem \ref{cn:thm:g1} applies to every Harnack polynomial $\mathcal{B}-c$, which excludes $c<m(b)$; so the set of $c$ for which $\mathcal{B}-c$ is Harnack is $[m(b),\infty)$.
\end{proof}

The proof of Proposition \ref{cn:prop:large} does not use the patchworking theorem, nor an open and closed argument over the connected set $\mathcal{R}$: every $b\in\mathcal{R}$ is treated directly, the only asymptotic input being the implicit function theorem in the windows and the monotonicity in the vertex regions. The parity Lemma \ref{cn:lem:parity} is what makes the gluing so rigid: each vertex monomial is positive in exactly one quadrant other than the positive one, so each vertex carries exactly one arc, and each edge carries the alternating zigzag dictated by the real roots of its edge polynomial.

\begin{theorem}\label{cn:thm:charg1}
Let $\Delta$ have exactly one interior lattice point, placed at $0$, and let $f$ be a real polynomial with Newton polygon $\Delta$. Then the real locus of $f$ is a Harnack curve, possibly with an isolated real double point, if and only if, after a reflection $z_j\mapsto\epsilon_jz_j$ and multiplication by a non zero constant, $f=\mathcal{B}-c$ where all the boundary coefficients $b_i$ of $\mathcal{B}$ are positive, every edge row of $\mathcal{B}$ is a P\'olya frequency sequence, that is every edge polynomial has only real roots, and
$$c\geq m(b)=\min_{x\in\mathbb{R}^2}\sum_ib_ie^{\langle\beta_i,x\rangle} .$$
\end{theorem}

The necessity uses the reading theorem, through Theorem \ref{cn:thm:g1}; the sufficiency uses neither the reading theorem nor the connectedness of the space of Harnack curves.

\begin{proof}
The necessity is the first part of Theorem \ref{cn:thm:g1}. Conversely, let $b$ have positive entries and edge polynomials with real roots, possibly multiple, and $c\geq m(b)$. The edge polynomials can be approximated by polynomials with real simple roots and the same vertex coefficients, by moving the roots apart while keeping their product, so $b$ is a limit of $b_n\in\mathcal{R}$. Put $c_n=\max(c,m(b_n))+1/n$; then $c_n\to c$ by continuity of $m$, and $\mathcal{B}_n-c_n$ is Harnack by Theorem \ref{cn:thm:nonempty}. By the closedness of the Harnack property under limits with a fixed Newton polygon, proved from the semicontinuity of the area of amoebas and the theorem of Mikhalkin and Rullg\aa rd \cite{MR} in the real form of Corollary \ref{cor:realconverse} (Lemma \ref{lem:closed}), $\mathcal{B}-c$ is Harnack, possibly with isolated double points. The normalizing operations preserve the Harnack property.
\end{proof}

For the triangle with vertices $(-1,-1)$, $(1,0)$, $(0,1)$, $m(b)=3(b_1b_2b_3)^{1/3}$, so Theorem \ref{cn:thm:charg1} says that $b_1z_1^{-1}z_2^{-1}+b_2z_1+b_3z_2-c$, with $b_1,b_2,b_3>0$, is Harnack if and only if $c^3\geq27b_1b_2b_3$, in agreement with Theorem \ref{thm:circuit}, with the results of Theobald and de Wolff \cite{TdW} and with the circuit number of Iliman and de Wolff \cite{IdW}.

So, for polygons with one interior lattice point, Harnack polynomials are characterized exactly by the P\'olya frequency property of their edge rows and one inequality of discriminant type, after a normalization which exists by the sign rule. The proof uses the main theorem, the reading theorem, the closedness lemma, convexity, Harnack's inequality, Thom's isotopy lemma and the direct gluing of Proposition \ref{cn:prop:large}, and no longer Mikhalkin's patchworking criterion. This is the complete two variable analogue, for such polygons, of the theorem of Aissen, Schoenberg, Whitney and Edrei.

Theorem \ref{cn:thm:charg1} can be compared with the description of the space of Harnack curves by Kenyon and Okounkov \cite{KO} and by Olarte \cite{O}, in which the curves with a given Newton polygon and given points on the toric divisors form a space homeomorphic to $\mathbb{R}_{\geq0}^g$, the coordinates being the areas of the holes of the amoeba, the boundary corresponding to the curves with isolated double points. For $g=1$ and fixed $b\in\mathcal{R}$, which fixes the points on the divisors, the theorem identifies this half line explicitly with $[m(b),\infty)$, the end point $m(b)$ being the curve with an isolated double point at $e^{x_*(b)}$. It can also be compared with the work of Theobald and de Wolff on amoebas of genus at most one \cite{TdW}, which describes the existence of the hole for polynomials supported on a simplex with one interior lattice point.

\section{Polygons of lattice width two: the coupled inequalities}\label{cn:sec:two}

\subsection{The functions $\varphi_\alpha$}

For an interior lattice point $\alpha$ of the Newton polygon of a non singular Harnack polynomial $f$, let $O_\alpha$ be the oval bounding the hole $E_\alpha$ of order $\alpha$ of the amoeba, $\epsilon(\alpha)$ the quadrant containing it, and define, for $x\in\mathbb{R}^2$,
$$\varphi_\alpha(x)=-\sgn\bigl(a_\alpha\epsilon(\alpha)^\alpha\bigr)\sum_{\beta\neq\alpha}a_\beta\,\epsilon(\alpha)^\beta e^{\langle\beta-\alpha,x\rangle},$$
so that $\sgn(a_\alpha\epsilon(\alpha)^\alpha)\,f(\epsilon(\alpha)e^x)e^{-\langle\alpha,x\rangle}=|a_\alpha|-\varphi_\alpha(x)$, where $\epsilon e^x=(\epsilon_1e^{x_1},\epsilon_2e^{x_2})$. In $\varphi_\alpha$, a monomial enters with a positive coefficient when its sign in the quadrant $\epsilon(\alpha)$ is opposite to that of $a_\alpha z^\alpha$. For one interior lattice point, $\epsilon(\alpha)$ is the quadrant of Lemma \ref{cn:lem:normalize}, all coefficients of $\varphi_\alpha$ are positive, $\varphi_\alpha=\mathcal{B}$ after normalization, and the condition of Theorem \ref{cn:thm:charg1} reads $|a_\alpha|\geq\min\varphi_\alpha$.

\begin{remark}\label{cn:prop:necessary}
Let $f$ be a non singular Harnack polynomial and $\alpha$ an interior lattice point. By Theorem \ref{thm:readsigns}, and, in lattice width two, by Proposition \ref{cn:prop:holes} below without the connectedness of the space of Harnack curves, the sign of $f(\epsilon(\alpha)e^x)$ for $x$ in the hole $E_\alpha$ is $\epsilon(\alpha)^\alpha\sgn(a_\alpha)$. Then $\varphi_\alpha<|a_\alpha|$ on $E_\alpha$ and $\varphi_\alpha=|a_\alpha|$ on its boundary. Consequently $E_\alpha$ is a bounded connected component of the open set $\{x:\varphi_\alpha(x)<|a_\alpha|\}$, and $\varphi_\alpha$ has a local minimum at a point of $E_\alpha$, with value strictly smaller than $|a_\alpha|$.
\end{remark}

\begin{proof}
By the sign recalled in the statement, $|a_\alpha|-\varphi_\alpha(x)>0$ on $E_\alpha$. The logarithmic map restricted to the quadrant $\epsilon(\alpha)$ maps the closed disc bounded by $O_\alpha$ onto the closure of $E_\alpha$, and $f$ vanishes on $O_\alpha$, so $\varphi_\alpha=|a_\alpha|$ on $\partial E_\alpha$. The set $E_\alpha$ is open, connected, contained in $\{\varphi_\alpha<|a_\alpha|\}$, and its boundary lies outside that set; so it is a connected component of it, bounded since $E_\alpha$ is a hole. The continuous function $\varphi_\alpha$ on the compact closure of $E_\alpha$ attains its minimum, which is smaller than $|a_\alpha|$, hence at an interior point, which is a local minimum.
\end{proof}

\subsection{Setting}

Let $\Delta$ be a lattice polygon of lattice width two in the direction $(0,1)$, placed in the strip $0\leq\beta_2\leq2$ and meeting both lines $\beta_2=0$ and $\beta_2=2$. Its lattice points on the three rows are $[p_0,q_0]\times\{0\}$, $[p_1,q_1]\times\{1\}$ and $[p_2,q_2]\times\{2\}$, the brackets denoting integer intervals, and we write
$$f(z_1,z_2)=A(z_1)+B(z_1)z_2+C(z_1)z_2^2,\qquad A=\sum_{k=p_0}^{q_0}a_{k0}z_1^k,\quad B=\sum_{k=p_1}^{q_1}a_{k1}z_1^k,\quad C=\sum_{k=p_2}^{q_2}a_{k2}z_1^k,$$
Laurent polynomials in $z_1$. The interior lattice points of $\Delta$ lie on the middle row, and their number is $g$. Each of the two sides of $\Delta$, that is the part of $\partial\Delta$ joining the bottom row to the top row on the left, and on the right, is of one of three types. The left side is of type I if it is a single edge passing through the lattice point $(p_1,1)$, which happens when $p_2-p_0$ is even and $p_1=(p_0+p_2)/2$; it is then an edge of lattice length two with primitive vector $(d,1)$, $d=p_1-p_0$. It is of type II if it consists of two edges, from $(p_0,0)$ to $(p_1,1)$ and from $(p_1,1)$ to $(p_2,2)$, which happens when $p_1<(p_0+p_2)/2$; both edges are primitive. It is of type III if it is a single edge from $(p_0,0)$ to $(p_2,2)$ containing no lattice point of the middle row, which happens when $p_2-p_0$ is odd and $p_1=(p_0+p_2+1)/2$; then $(p_1,1)$ is an interior point. When $p_2-p_0$ is odd and $p_1=(p_0+p_2-1)/2$ the side is of type II. The right side has the same three types, with $q$ in place of $p$ and the inequalities reversed; in particular a right side of type III has $q_1=(q_0+q_2-1)/2$. The rectangles $\Delta_n=[0,n]\times[0,2]$ have two sides of type I, and so have all trapezoids whose two non horizontal edges have primitive vectors $(d,1)$; a trapezoid $\conv\{(0,0),(n,0),(n+d',2),(d,2)\}$ with $d$ odd has a left side of type III.

After a reflection and a change of the global sign, a polynomial with the sign pattern of the main theorem satisfies $\sgn(a_\beta)=(-1)^{\beta_1\beta_2}$. We say that $f$ satisfies the hypothesis $(\mathrm{H})$ if it has full support, $\sgn(a_\beta)=(-1)^{\beta_1\beta_2}$ for every lattice point $\beta$ of $\Delta$, and all its edge polynomials have only real simple roots. Under $(\mathrm{H})$, the coefficients of $A$ and $C$ are positive, so that $A(s)>0$ and $C(s)>0$ for $s>0$ and the roots of $A$ and $C$ in $\mathbb{R}^*$ are negative; the coefficient of $z_1^k$ in $B$ has the sign $(-1)^k$, so that $B(r)>0$ for $r<0$, every term $a_{k1}r^k$ being positive. On the sides, the hypothesis $(\mathrm{H})$ only restricts the sides of type I, through the condition $a_{p_1,1}^2>4a_{p_0,0}a_{p_2,2}$, and similarly on the right; the edge polynomials of the sides of types II and III have two non zero terms, so their roots are automatically real and simple. The real rootedness of $A$ and $C$ is a separate condition. For a sign $\pm$ we put
$$S_\pm=\{x\in\mathbb{R}^2: f(e^{x_1},\pm e^{x_2})<0\},$$
the logarithmic images of the negativity sets of $f$ in the two quadrants with $z_1>0$.

Let $X_\Delta$ be the toric surface of $\Delta$ and $\overline V$ the closure of the curve of $f$. The function $z_1$ restricts to a regular map $\pi:\overline V\to\mathbb{P}^1$ whenever $\overline V$ avoids the fixed points of $X_\Delta$, which holds when the vertex coefficients are not zero; its degree is the lattice width two of $\Delta$ in the direction $(0,1)$, the number of intersection points of $\overline V$ with a generic curve $\{z_1=r\}$. The divisor of the monomial $z_1$ on $X_\Delta$ is $\sum_E\langle(1,0),n_E\rangle D_E$, the sum running over the edges $E$ of $\Delta$ with primitive inner normals $n_E$; so $z_1$ has zeros only along the divisors of the left side and poles only along those of the right side.

\begin{lemma}\label{cn:lem:sides}
Let $f$ satisfy $(\mathrm{H})$. If the left side of $\Delta$ is of type I or II, the fibre of $\pi$ over $0$ consists of two distinct real points of $\overline V$, at which $\pi$ is not ramified; for type II they lie on the divisors of the two left edges, and as $r\to0$ through real values the root of smaller modulus of $f(r,\cdot)$ tends to the point on the divisor of the lower edge. If the left side is of type III, the fibre of $\pi$ over $0$ is one real point, at which $\pi$ has a simple ramification, and the real points of $\overline V$ near it have $z_1<0$. The same holds over $\infty$ for the right side, the root of smaller modulus tending, for type II, to the point on the divisor of the lower right edge, and the real points near the point of a side of type III having again $z_1<0$.
\end{lemma}

\begin{proof}
All the points of $\overline V$ with $z_1=0$ lie on the divisors of the left side, and $\overline V$ meets each of them transversally at the real simple roots of its edge polynomial, so the order of $\pi$ at such a point is the order of vanishing of $z_1$ along the divisor, that is the first coordinate of the primitive inner normal of the edge. For type I the edge has primitive vector $(d,1)$, inner normal $(1,-d)$, and length two, so there are two distinct real points, simple roots of the edge polynomial, at which $\pi$ has order one. For type II the two edges have primitive vectors $(p_1-p_0,1)$ and $(p_2-p_1,1)$, inner normals with first coordinate one, and length one, so there is one point on each, of order one. For type III the edge has primitive vector $(p_2-p_0,2)$, inner normal $(2,p_0-p_2)$, and length one, so there is one point, of order two, a simple ramification point. In type II, for $r$ real and small, the two roots of $f(r,\cdot)$ are asymptotic to $-(a_{p_0,0}/a_{p_1,1})r^{p_0-p_1}$ and to $-(a_{p_1,1}/a_{p_2,2})r^{p_1-p_2}$, the zeros of the two edge polynomials written in the coordinates $z_1^{p_1-p_0}z_2$ and $z_1^{p_2-p_1}z_2$, and since $p_1<(p_0+p_2)/2$ we have $p_0-p_1>p_1-p_2$, so the first one, which tends to the point of the lower edge, has the smaller modulus. In type III, near $r=0$ the equation reads $a_{p_0,0}r^{p_0}+a_{p_2,2}r^{p_2}z_2^2\bigl(1+o(1)\bigr)=0$ in the relevant range, since on that range $|z_2|$ is of the order of $|r|^{(p_0-p_2)/2}$, the term $a_{p_1,1}r^{p_1}z_2$ is of the order of $|r|^{p_0+1/2}$ and the other terms are of higher order in $|r|$, so $z_2^2\sim-(a_{p_0,0}/a_{p_2,2})r^{p_0-p_2}$; the coefficients are positive and $p_0-p_2$ is odd, so real solutions exist only for $r<0$. The right side is treated in the same way, the convexity at the vertex $(q_1,1)$ in type II giving $q_0-q_1<q_1-q_2$, so that the root asymptotic to $-(a_{q_0,0}/a_{q_1,1})r^{q_0-q_1}$, which tends to the lower right edge, has the smaller modulus as $|r|\to\infty$, and the exponent $q_0-q_2$ being odd in type III.
\end{proof}

\subsection{The characterization}

\begin{theorem}\label{cn:thm:width2pencil}
Let $\Delta$ be a lattice polygon of lattice width two in the direction $(0,1)$, with $g\geq1$ interior lattice points, and let $f$ satisfy $(\mathrm{H})$. If the open sets $S_+$ and $S_-$ have together at least $g$ bounded connected components whose boundaries contain no critical point of $x\mapsto f(e^{x_1},\pm e^{x_2})$, then $f$ is a non singular Harnack polynomial. Conversely, if $f$ is a non singular Harnack polynomial and the middle row of $\Delta$ contains at least two lattice points, then $S_+$ and $S_-$ have together exactly $g$ bounded components, which are the holes of the amoeba, discs bounded by the logarithmic images of the ovals, with boundaries free of critical points; more precisely the hole of order $(k,1)$ is a component of $S_{(-1)^{k+1}}$.
\end{theorem}

The counting part of the hypothesis, the existence of $g$ bounded components with regular boundaries, amounts to the existence of $g$ ovals in the half plane $\{z_1>0\}$; the content of Theorem \ref{cn:thm:width2pencil} is that, under $(\mathrm{H})$, the position of the real curve with respect to the toric divisors required by Definition \ref{def:harnack}, in particular the cyclic order, is then automatic. When the middle row consists of one lattice point, $g=1$ and $\Delta$ has one interior lattice point, a case covered by Theorem \ref{cn:thm:charg1}. For the rectangles $\Delta_n=[0,n]\times[0,2]$, $g=n-1$, and the theorem reads as follows.

\begin{remark}\label{cn:rem:rect}
For the rectangles $\Delta_n=[0,n]\times[0,2]$, $n\geq2$, we have $g=n-1$ and the middle row has $n+1\geq3$ lattice points, so Theorem \ref{cn:thm:width2pencil} says that a polynomial with Newton polygon $\Delta_n$ satisfying $(\mathrm{H})$ defines a non singular Harnack curve if and only if $S_+$ and $S_-$ have together at least $n-1$ bounded connected components whose boundaries contain no critical point; they then have exactly $n-1$ bounded components, the holes of the amoeba, the hole of order $(k,1)$ lying in $S_{(-1)^{k+1}}$.

For $n=3$, the monomials having in the positive quadrant the sign of $a_{\alpha_1}z^{\alpha_1}$, $\alpha_1=(1,1)$, are those with $\beta_1\beta_2$ odd, that is $(1,1)$ and $(3,1)$, and in the quadrant $\{z_1>0,z_2<0\}$, where the sign of $a_\beta z^\beta$ is $(-1)^{\beta_2(\beta_1+1)}$, the monomials having the sign of $a_{\alpha_2}z^{\alpha_2}$, $\alpha_2=(2,1)$, are $(0,1)$ and $(2,1)$. With $\epsilon(\alpha_1)=(1,1)$ and $\epsilon(\alpha_2)=(1,-1)$,
$$\varphi_{\alpha_1}=\sum_{\beta\neq(1,1),(3,1)}|a_\beta|e^{\langle\beta-\alpha_1,x\rangle}-|a_{31}|e^{2x_1},\qquad\varphi_{\alpha_2}=\sum_{\beta\neq(2,1),(0,1)}|a_\beta|e^{\langle\beta-\alpha_2,x\rangle}-|a_{01}|e^{-2x_1},$$
and $S_+=\{\varphi_{\alpha_1}<|a_{\alpha_1}|\}$, $S_-=\{\varphi_{\alpha_2}<|a_{\alpha_2}|\}$. Each function has exactly one negative term and contains the other interior coefficient with a positive sign.

Since a regular value of $\varphi_{\alpha_j}$ at the level $|a_{\alpha_j}|$ is the same as a non critical zero of $f$ in the corresponding quadrant, for $n=3$ the polynomial $f$ is a non singular Harnack polynomial if and only if, for $j=1,2$, the sublevel set $\{\varphi_{\alpha_j}<|a_{\alpha_j}|\}$ has a bounded component on whose boundary $|a_{\alpha_j}|$ is a regular value of $\varphi_{\alpha_j}$, that is $|a_{\alpha_j}|>M_{\alpha_j}$ for the corresponding local minimum value $M_{\alpha_j}$ of $\varphi_{\alpha_j}$; the hole of order $\alpha_1$ then lies in the positive quadrant and the hole of order $\alpha_2$ in the quadrant $\{z_1>0,z_2<0\}$. This is a system of coupled inequalities between the interior coefficients and local minima of functions which are not bounded below.
\end{remark}

So the inequalities $|a_\alpha|>M_\alpha$ are read with a local minimum, $M_\alpha$ being the minimum of $\varphi_\alpha$ on the closure of the bounded component, and not with a global one: under $(\mathrm{H})$ neither function is bounded below, since the terms of $\varphi_{\alpha_1}$ with $\beta_1=3$ add up to $e^{2x_1}h(x_2)$ with $h(y)=|a_{30}|e^{-y}-|a_{31}|+|a_{32}|e^{y}$, which is negative for some $y=y_0$ because the right edge polynomial has two distinct real roots, while the other terms are $O(e^{x_1})$ on the line $x_2=y_0$, and similarly for $\varphi_{\alpha_2}$ as $x_1\to-\infty$; the regions where $\varphi_{\alpha_1}$ is very negative are the logarithmic images of the branches of the real curve which, in the positive quadrant, go to the right divisor. The rest of this subsection proves Theorem \ref{cn:thm:width2pencil}. Throughout, $\mathcal{U}$ denotes a family of $g$ distinct bounded components of $S_+\cup S_-$, each contained in $S_+$ or in $S_-$, with boundaries free of critical points.

\begin{lemma}\label{cn:lem:rectovals}
Let $f$ satisfy $(\mathrm{H})$ and let $U\in\mathcal{U}$, say $U\subset S_\pm$. Then $\partial U$ is a non empty finite union of disjoint smooth circles, each of which is the logarithmic image of a connected component of the real curve contained in the quadrant $\{z_1>0,\pm z_2>0\}$ and consisting of non singular points of $\overline V$. Distinct elements of $\mathcal{U}$ have disjoint boundaries.
\end{lemma}

\begin{proof}
Put $F(x)=f(e^{x_1},\pm e^{x_2})$. The boundary $\partial U$ is compact and non empty, since $U$ is a non empty bounded open set, and $F=0$ on $\partial U$, because $F<0$ on $U$ and $U$ is a component of $\{F<0\}$. By hypothesis $\nabla F\neq0$ on $\partial U$, so $\{F=0\}$ is near $\partial U$ a smooth curve, and near each of its points one side of it is in $\{F<0\}$ and the other in $\{F>0\}$; the side in $\{F<0\}$ meets $U$, hence lies in $U$. So every point of $\{F=0\}$ near a point of $\partial U$ is in $\partial U$, the set $\partial U$ is open and closed in $\{F=0\}$, hence a union of connected components of $\{F=0\}$, and it is a compact one dimensional submanifold, a finite union of circles. Since $\nabla F\neq0$, the gradient of $f$ does not vanish at the corresponding points, which are therefore non singular points of $V$. A circle of $\partial U$ is the boundary, on its negative side, of exactly one component of $\{F<0\}$, so distinct components have disjoint boundaries.
\end{proof}

\begin{lemma}\label{cn:lem:rectirred}
Let $f$ satisfy $(\mathrm{H})$ and admit a family $\mathcal{U}$ as above. Then $f$ is irreducible over $\mathbb{C}$.
\end{lemma}

\begin{proof}
Write $f=\prod_if_i$ with real irreducible non constant factors, up to monomials, with Newton polygons $\Delta_i$, so that $\sum_i\Delta_i=\Delta$; the lattice widths in the direction $(0,1)$ add up, so they are $2$ for one factor and $0$ for the others, or at most $1$ for all. The edge polynomials of $f$ are the products of the corresponding edge polynomials of the factors.

No $f_i$ is reducible over $\mathbb{C}$. Otherwise $f_i=\lambda h\bar h$ with $h$ not real, and $\Delta_i$ has an edge $E$ of positive length; the edge polynomial of $f_i$ along $E$ is $\lambda h_E\bar h_E$, whose roots are roots of an edge polynomial of $f$, hence real; a real root of $h_E$ is a root of $\bar h_E$, so it is a double root of the edge polynomial of $f$, contradicting the simplicity in $(\mathrm{H})$.

By Lemma \ref{cn:lem:rectovals} the circles of the boundaries of the elements of $\mathcal{U}$ are at least $g$ in number, pairwise disjoint, compact in the torus, made of non singular points of $\overline V$; such a point lies on exactly one curve $\overline V_i$, so each circle is a connected component of $\mathbb{R}\overline V_i$ for one $i$, made of non singular points of $\overline V_i$, and it lifts to a component of the real part of the normalization $\widetilde V_i$. A factor whose Newton polygon is a segment defines a union of translates of a one dimensional subtorus, whose real part contains no circle compact in the torus. A factor with two dimensional Newton polygon $\Delta_i$ has a normalization of genus at most the number $g_i$ of interior lattice points of $\Delta_i$, by Khovanskii's theorem, and its curve meets the toric divisors at real points, since its edge polynomials divide those of $f$, which are non singular points of $\overline V$ not on the circles; so $\mathbb{R}\widetilde V_i$ has a further component, and Harnack's inequality $b_0(\mathbb{R}\widetilde V_i)\leq g_i+1$ shows that $\overline V_i$ carries at most $g_i$ of the circles. If there are at least two factors, either all the factors have lattice width at most one in the direction $(0,1)$, and then $g_i=0$ for all of them, or one factor has width two and the others are horizontal segments of total length $k\geq1$; in the latter case the middle row of $\Delta_i$ is shorter by $k$ than that of $\Delta$ while the boundary lattice points of the two middle rows correspond, so $g_i=g-k\leq g-1$. In both cases the total number of circles is at most $g-1$, a contradiction. So $f$ is irreducible over $\mathbb{R}$, hence over $\mathbb{C}$ by the previous paragraph.
\end{proof}

\begin{lemma}\label{cn:lem:rectM}
Let $f$ satisfy $(\mathrm{H})$ and admit a family $\mathcal{U}$. Then $\overline V$ is non singular, and $\mathbb{R}\overline V$ has exactly $g+1$ connected components, namely $g$ ovals $O_1,\dots,O_g$ in the quadrants $\{z_1>0\}$, one in the boundary of each element of $\mathcal{U}$, and one component $C$ containing all the points of $\mathbb{R}\overline V$ on the toric divisors; each element of $\mathcal{U}$ is the open disc bounded by the logarithmic image of its oval.
\end{lemma}

\begin{proof}
By Lemma \ref{cn:lem:rectirred} and Khovanskii's theorem, $\overline V$ is irreducible of arithmetic genus $g$, and Harnack's inequality for its normalization gives $b_0(\mathbb{R}\widetilde V)\leq g-\sum_p\delta_p+1$, the sum running over the singular points. The circles of Lemma \ref{cn:lem:rectovals} give at least $g$ components of $\mathbb{R}\widetilde V$, compact in the torus. The edge polynomials have only simple real roots, so $\mathbb{R}\overline V$ meets the toric divisors at as many points as $\partial\Delta$ has lattice points, transversally, avoiding the fixed points since the vertex coefficients are not zero; these lie on a further component. Hence $g+1\leq g+1-\sum_p\delta_p$, so $\overline V$ is non singular, and $\mathbb{R}\overline V$ has exactly $g+1$ components. Consequently each $\partial U$, $U\in\mathcal{U}$, is a single circle, all the divisor points lie on the remaining component $C$, and a bounded connected open set whose boundary is a circle is the open disc bounded by it, by the Jordan curve theorem.
\end{proof}

\begin{lemma}\label{cn:lem:rectpencil}
Let $f$ satisfy $(\mathrm{H})$, and assume that $\overline V$ is non singular and that $\mathbb{R}\overline V$ consists of $g$ ovals, compact in the torus, and one component $C$ containing all the points on the toric divisors. Then $\pi|_{\mathbb{R}\overline V}$ has exactly two critical points on each component, all of them folds; the image $J=\pi(C)$ is a closed arc of $\mathbb{R}\mathbb{P}^1$, which has $0$, respectively $\infty$, as an end point if the left, respectively right, side of $\Delta$ is of type III, and in its interior otherwise; the ovals project to pairwise disjoint closed intervals contained in the complement $K=\mathbb{R}\mathbb{P}^1\setminus J$, an open arc containing neither $0$ nor $\infty$; and $C$ has exactly two points over each interior point of $J$. If $K$ meets $(0,\infty)$, then $K\subset(0,\infty)$, all the ovals lie in the quadrants $\{z_1>0\}$, and $(-\infty,0)$ is contained in the interior of $J$.
\end{lemma}

\begin{proof}
The map $\pi:\overline V\to\mathbb{P}^1$ has degree $2$, and by the Riemann--Hurwitz formula its ramification has total multiplicity $2g+2$. Since the degree is $2$, every ramification point has index exactly $2$, so that in a real local parameter $t$ at a real ramification point $p$ we have $z_1-z_1(p)=t^2h(t)$ with $h(0)\neq0$, a fold at which $z_1$ has a strict local extremum on $\mathbb{R}\overline V$; conversely a critical point of $\pi|_{\mathbb{R}\overline V}$ has a vertical tangent, or is a point of a side of type III, and is a ramification point. Each oval $O_k$ is a circle compact in the torus, so $z_1$ has a maximum and a minimum on it, at two distinct ramification points; these account for $2g$ of the multiplicity. Let $I_k=\pi(O_k)$, a compact interval of $\mathbb{R}^*$; for $r$ in its interior the curve $\{z_1=r\}$ meets $O_k$ in at least two points, hence in exactly two, the fibre having at most two points, and it meets no other component. So the intervals $I_k$ have disjoint interiors, and $C$ does not meet the fibres over their interiors; in particular $\pi|_C$ is not surjective. A map from a circle to a circle which is not surjective has an arc as image, and the ends of the arc are local extrema of $\pi|_C$, hence ramification points; so $C$ carries at least two of the ramification multiplicity, hence exactly two, which are the two ends of the arc $J=\pi(C)$, and the ovals carry exactly two each. Two intervals $I_k$ cannot share an end, since the fibre over a common end would contain two ramification points, and likewise an end of $I_k$ cannot be an end of $J$; as the interior of $I_k$ does not meet $J$, we get $I_k\subset K$. Between its two critical points $\pi|_C$ is monotone on each of the two arcs of $C$, so $C$ has exactly two points over each interior point of $J$. By Lemma \ref{cn:lem:sides}, the fibre over $0$ is contained in $C$, consisting of two distinct points if the left side is of type I or II, so that $0$ is an interior point of $J$, and of one ramification point if it is of type III, so that $0$ is an end of $J$; the same holds for $\infty$. In all cases $0,\infty\in J$, so $K$ is an open arc of $\mathbb{R}\mathbb{P}^1\setminus\{0,\infty\}$, contained in $(0,\infty)$ or in $(-\infty,0)$. If it meets $(0,\infty)$ it is contained in it, the intervals $I_k\subset K$ are positive, and $J\supset[-\infty,0]$; the points $0$ and $\infty$ can be ends of $J$ only from the negative side, consistently with Lemma \ref{cn:lem:sides}, so $(-\infty,0)$ lies in the interior of $J$.
\end{proof}

\begin{lemma}\label{cn:lem:roottrack}
Let $f$ satisfy $(\mathrm{H})$ and assume that $D(r)=B(r)^2-4A(r)C(r)>0$ for every $r<0$. Then for every $r<0$ the two roots of $z_2\mapsto f(r,z_2)$ in $\mathbb{R}\mathbb{P}^1$ have distinct moduli, in $[0,\infty]$. Let $v(r)$ be the root of smaller modulus and $u(r)$ the root of larger modulus. They are continuous on $(-\infty,0)$; $v$ vanishes exactly at the roots of $A$ and is never $\infty$; $u$ is infinite exactly at the roots of $C$ and never vanishes; and $\sgn u(r)=-\sgn C(r)$ whenever $C(r)\neq0$.
\end{lemma}

\begin{proof}
Since $D>0$ on $(-\infty,0)$, the two roots are real and distinct in $\mathbb{R}\mathbb{P}^1$, a root being $\infty$ exactly when $C(r)=0$ and $0$ exactly when $A(r)=0$, and they depend continuously on $r$. If $C(r)\neq0$ and the two roots were finite with equal moduli, being real and distinct they would be opposite, and their sum $-B(r)/C(r)$ would vanish; but $B(r)>0$ for $r<0$. If $C(r)=0$, one root is $\infty$ and the other is $-A(r)/B(r)$, finite; if $A(r)=0$, one root is $0$ and the other is $-B(r)/C(r)$ or $\infty$, not zero. So the moduli are always distinct, and the root of smaller modulus and the root of larger modulus are continuous functions of $r$. A root equal to $0$ is the one of smaller modulus, a root equal to $\infty$ the one of larger modulus, which proves the statements on $v$ and $u$. Finally, if $C(r)\neq0$ and both roots are finite, $|u|>|v|$ gives $\sgn u=\sgn(u+v)=-\sgn\bigl(B(r)/C(r)\bigr)=-\sgn C(r)$; if $A(r)=0$ then $u=-B/C$, with the same sign.
\end{proof}

The point of this lemma is the following: once one observes that the two roots never have opposite values over the negative half line, because the middle polynomial is positive there by the sign rule, the labelling by the modulus is continuous, and it separates the roots which can vanish from those which can become infinite.

\begin{proposition}\label{cn:prop:holes}
Let $f$ satisfy $(\mathrm{H})$ and define a non singular Harnack curve, and assume that $\mathbb{R}\overline V$ is as in Lemma \ref{cn:lem:rectpencil} with $K\subset(0,\infty)$. Order the ovals $O_1,\dots,O_g$ by their projections, $\pi(O_1)<\dots<\pi(O_g)$, and the interior lattice points as $(k_1,1),\dots,(k_g,1)$ with $k_1<\dots<k_g$. Then the logarithmic image of $O_j$ bounds the hole of order $(k_j,1)$ of the amoeba, the oval $O_j$ lies in the quadrant $\{z_1>0,(-1)^{k_j+1}z_2>0\}$, and for $x$ in that hole and every $\epsilon\in\{1,-1\}^2$, $\sgn f(\epsilon e^x)=\epsilon^{(k_j,1)}\sgn(a_{(k_j,1)})$.
\end{proposition}

\begin{proof}
By the theorem of Mikhalkin \cite{Mik}, the logarithmic map is injective on $\mathbb{R}V$, the boundary of the amoeba $\mathcal{A}$ is $\Log(\mathbb{R}V)$, and $\Log$ is a fold along $\mathbb{R}V$, so that near each point of $\Log(\mathbb{R}V)$ the amoeba lies on one side. The image of an oval is a smooth Jordan curve contained in $\partial\mathcal{A}$, and the component of the complement of $\mathcal{A}$ adjacent to it is convex, hence lies inside it, and it is the open disc $E_j$ bounded by it. Conversely the boundary of a hole is a compact connected convex curve contained in $\Log(\mathbb{R}V)$, and the images of the arcs of $C$ are not compact, so it is the image of one oval. Hence there are exactly $g$ holes $E_1,\dots,E_g$, and by Forsberg, Passare and Tsikh \cite{FPT}, their orders are distinct interior lattice points, hence they are the $g$ points $(k,1)$. For $x\in\mathbb{R}^2$ outside the amoeba, the order $\nu(x)$ of the component of $x$ is the gradient at $x$ of the Ronkin function $N_f$, which is convex \cite{FPT}; so for $x\in E$ and $x'\in E'$, two components of orders $\nu$ and $\nu'$, the two inequalities $N_f(x')\geq N_f(x)+\langle\nu,x'-x\rangle$ and $N_f(x)\geq N_f(x')+\langle\nu',x-x'\rangle$ give $\langle\nu'-\nu,x'-x\rangle\geq0$. For two holes $\nu_2=\nu'_2=1$, so $(\nu'_1-\nu_1)(x'_1-x_1)\geq0$. The first coordinates of the points of $E_j$ fill the interior of the interval $\log\pi(O_j)$, and these intervals are disjoint and increasing with $j$; so the orders $\nu_1$ of the holes increase with $j$, which gives $\nu(E_j)=(k_j,1)$.

Let $E=E_j$, $\nu=(k,1)$ with $k=k_j$, and $x\in E$. By Lemma \ref{lem:coherence}, the four real numbers $f(\epsilon e^x)\epsilon^{\nu}e^{-\langle\nu,x\rangle}$, $\epsilon\in\{1,-1\}^2$, have one sign $\sigma_E$; that is, $\sgn f(\epsilon e^x)=\epsilon^\nu\sigma_E$ for all $\epsilon$.

We compute $\sigma_E$ at a point with negative first coordinate. Choose $x\in E$ such that $r=-e^{x_1}$ is not a root of $A$ or $C$. The second coordinate of the order is the number of roots of $f(z_1,\cdot)$ of modulus smaller than $e^{x_2}$, for any $z_1$ with $|z_1|=e^{x_1}$, the count being constant on that circle because $T_x\cap V=\emptyset$; with $z_1=r$ it is one. By Lemma \ref{cn:lem:rectpencil} the hypothesis of Lemma \ref{cn:lem:roottrack} holds, so the roots $v(r)$ and $u(r)$ are real and $|v(r)|<e^{x_2}<|u(r)|$. For $y=\eta e^{x_2}$, $\eta=\pm1$, we have $f(r,y)=C(r)(y-v)(y-u)$, where $y-v$ has the sign $\eta$ and $y-u$ the sign $-\sgn u=\sgn C(r)$ by Lemma \ref{cn:lem:roottrack}; so $\sgn f(r,\eta e^{x_2})=\eta$. On the other hand $\sgn f(r,\eta e^{x_2})=(-1)^k\eta\,\sigma_E$. Hence $\sigma_E=(-1)^k=\sgn(a_{(k,1)})$, which is the last assertion. Finally the oval $O_j$ lies in a quadrant $\{z_1>0,\eta z_2>0\}$, and inside it, over a point $s$ of the interior of $\pi(O_j)$, the two roots of $f(s,\cdot)$ lie on $O_j$ and $f(s,\cdot)$ has between them the sign opposite to $C(s)>0$; so $f(e^{x_1},\eta e^{x_2})<0$ for $x\in E$, while the formula gives the sign $\eta\sigma_E=\eta(-1)^k$. So $\eta=(-1)^{k+1}$.
\end{proof}

The proof of the last assertion uses neither the connectedness of the space of Harnack curves nor dimer models: in lattice width two, the reading theorem follows from the convexity of the Ronkin function, the symmetry of $f$ under complex conjugation and the positivity of the middle polynomial over the negative half line. Lemma \ref{lem:coherence}, which gives $\sgn f(\epsilon e^x)=\epsilon^\nu\sigma_E$, holds for every real polynomial and every component of order $\nu$ of the complement of its amoeba; only the computation of $\sigma_E$ uses lattice width two, and it replaces, in that case, the connectedness argument of Theorem \ref{thm:readsigns}. In Lemma \ref{lem:facesigns} and Theorem \ref{thm:width2signs} the compatibility of the signs of the rows in lattice width two is obtained by a related argument over the half line $H$ of Section \ref{sec:lines}.

\begin{proof}[Proof of Theorem \ref{cn:thm:width2pencil}]
Assume that $S_+\cup S_-$ has $g$ bounded components as in the statement, forming a family $\mathcal{U}$. By Lemma \ref{cn:lem:rectM}, $\overline V$ is non singular, and $\mathbb{R}\overline V$ consists of $g$ ovals in the quadrants $\{z_1>0\}$ and one component $C$ containing all the points on the toric divisors. By Lemma \ref{cn:lem:rectpencil}, applied with $K\supset\pi(O_1)\subset(0,\infty)$, the component $C$ is a double cover of the arc $J\supset[-\infty,0]$, folded at its two end points, and $D=B^2-4AC>0$ on $(-\infty,0)$, the fibres there consisting of two distinct real points of $C$. Since $K\subset(0,\infty)$, the end points of $J$ are $a\in[0,\infty)$ and $b\in(0,\infty]$, where $a=0$ exactly when the left side is of type III and $b=\infty$ exactly when the right side is of type III, and $J=[b,\infty]\cup[-\infty,0]\cup[0,a]$ read through $\infty$ and the negative half line. The points of $C$ on the bottom and top divisors have their first coordinate among the roots of $A$ and $C$, which are negative; the points on the divisors of the left and right sides lie over $0$ and $\infty$.

Follow $C$ from its fold point over $a$ along one of its two arcs, on which $z_1$ decreases from $a$: it meets no toric divisor while $z_1\in(0,a)$; it meets the left side at $z_1=0$, at one of the two points of Lemma \ref{cn:lem:sides} when the side is of type I or II, the fold point itself being the point of the side when it is of type III; then it runs over $(-\infty,0)$, where the two arcs of $C$ are two disjoint continuous sections of $\pi$, hence each equal to one of $v$, $u$ of Lemma \ref{cn:lem:roottrack} throughout; it meets the right side at $z_1=\infty$, and reaches the fold point over $b$ while $z_1$ decreases from $\infty$ to $b$, without meeting another divisor; then it comes back along the other arc. By Lemma \ref{cn:lem:roottrack}, the arc carried by $v$ meets the bottom divisor at all its points and never meets the top divisor, and the arc carried by $u$ meets the top divisor at all its points and never the bottom one. Moreover, by Lemma \ref{cn:lem:sides}, when a side is of type II the arc carried by $v$, the root of smaller modulus, reaches the divisor of the lower edge of that side, and the arc carried by $u$ the divisor of the upper edge. So, along $C$, the points on the divisors come in the cyclic order: the points of the left side, the points of the lower left edge last when the side is of type II; then all the points of the bottom divisor; then the points of the right side, those of the lower right edge first; then all the points of the top divisor; and back to the left side, those of the upper left edge first. Each divisor has its points consecutive along $C$, and the divisors appear in the cyclic order of the edges of $\Delta$, up to orientation. Choosing disjoint closed arcs of $C$ around the groups of points of each divisor, we see that $\mathbb{R}\overline V$ satisfies Definition \ref{def:harnack}: it is a non singular Harnack curve.

Conversely, let $f$ satisfy $(\mathrm{H})$, define a non singular Harnack curve, and assume that the middle row has at least two lattice points. By Definition \ref{def:harnack}, $\mathbb{R}\overline V$ has $g+1$ components, one of which, $C$, contains all the divisor points, the others being ovals compact in the torus, so Lemma \ref{cn:lem:rectpencil} applies. By Theorem \ref{thm:D}, applied in the direction $(0,1)$ of lattice width two, the middle polynomial $B$ has only real roots; it has at least two terms by full support, and its coefficients alternate in sign, so it has a positive root $r_0$, at which $D(r_0)=-4A(r_0)C(r_0)<0$; there is no real point of $\overline V$ over $r_0$, so $r_0\in K$, and by Lemma \ref{cn:lem:rectpencil} all the ovals lie in the quadrants $\{z_1>0\}$. By Proposition \ref{cn:prop:holes}, the hole of order $(k,1)$ is the open disc bounded by the image of an oval in the quadrant $\{z_1>0,(-1)^{k+1}z_2>0\}$, on which $f<0$; it is a component of $S_{(-1)^{k+1}}$, its boundary consisting of non critical zeros. Finally, the curve being non singular, the argument of Lemma \ref{cn:lem:rectovals} shows that the boundary of any bounded component of $S_\pm$ is a compact union of components of the logarithmic image of the real curve in the corresponding quadrant; these are the ovals and the arcs of $C$, and the latter are not compact since they go to the divisors; so the boundary is a union of ovals, the component is one of the $g$ discs, and there are exactly $g$ bounded components.
\end{proof}

The cyclic order, which is the part of Definition \ref{def:harnack} that is not a counting statement, thus comes from two facts: the vertical pencil, of degree two, is folded only twice on $C$ by the Riemann--Hurwitz count once the $g$ ovals are known, the folds being at the points of the sides of type III when there are such sides; and over the negative half line, where the middle polynomial is positive by the sign rule, the two roots of $f(r,\cdot)$ never have opposite values, which keeps the points of the bottom divisor on one sheet and those of the top divisor on the other.

\subsection{The patchworking regime, by a direct gluing}

We now prove that, for every choice of boundary coefficients satisfying $(\mathrm{H})$, Harnack polynomials are obtained by letting the interior coefficients grow together along a ray, which is the analogue of Proposition \ref{cn:prop:large} for the rectangles $\Delta_n$. The proof is a direct gluing in the boxes between the roots of the middle polynomial, followed by Theorem \ref{cn:thm:width2pencil}.

\begin{theorem}\label{cn:thm:rectlarge}
Let $n\geq2$, fix real boundary coefficients $a_\beta$, $\beta\in\partial\Delta_n$, with $\sgn(a_\beta)=(-1)^{\beta_1\beta_2}$ and edge polynomials with only real simple roots, and fix real numbers $m_1,\dots,m_{n-1}$ with $\sgn(m_k)=(-1)^k$ such that $\mu(s)=\sum_{k=1}^{n-1}m_ks^{k-1}$ has $n-2$ simple positive roots $\rho_1<\dots<\rho_{n-2}$. For $c>0$ let $f_c$ be the polynomial with these boundary coefficients and the interior coefficients $a_{k1}=cm_k$, $1\leq k\leq n-1$. Then there is $c_0$ such that $f_c$ is a non singular Harnack polynomial for every $c\geq c_0$.
\end{theorem}

For $n=3$ the hypothesis on $\mu(s)=m_1+m_2s$ is empty: with $m_1=-1$ and $m_2=\kappa>0$, the interior coefficients $a_{11}=-c$ and $a_{21}=\kappa c$ may grow along any ray of the open quadrant of admissible signs. This agrees with the numerical observations: multiplying both interior coefficients of a Harnack polynomial by the same factor kept the Harnack property for all the factors larger than one that we tried, while multiplying only one of them by a large factor destroys it; the theorem proves the first statement for large factors only.

\begin{proof}
Write $f_c=A+B_cz_2+Cz_2^2$, with $B_c(s)=a_{01}+c\,s\,\mu(s)+a_{n1}s^n$. We first locate the positive roots of $B_c$. On a compact interval $[\delta,1/\delta]$ the function $B_c/c$ converges uniformly with its derivative to $s\mu(s)$, whose positive roots $\rho_j$ are simple; so for $c$ large $B_c$ has exactly one root near each $\rho_j$ and no other root in $[\delta,1/\delta]$, if $\delta$ is smaller than $\rho_1/2$ and $1/(2\rho_{n-2})$. Near $0$, with $s=\sigma/c$, $B_c(\sigma/c)=a_{01}+m_1\sigma+O(1/c)$ uniformly for $\sigma$ bounded, and $|B_c(s)|\geq c|m_1|s/2$ for $K/c\leq s\leq\delta$ if $\delta$ is small and $K$ large; so $B_c$ has exactly one root $t_0\sim a_{01}/(c|m_1|)$ in $(0,\delta]$. Symmetrically, for $s\geq1/\delta$ the polynomial $B_c$ is dominated by $c\,m_{n-1}s^{n-1}+a_{n1}s^n=s^{n-1}(cm_{n-1}+a_{n1}s)$, whose two coefficients have opposite signs, the other terms being smaller by a factor $O(1/s)$ relative to $c\,m_{n-1}s^{n-1}$ or to $a_{n1}s^n$, and $B_c$ has exactly one root $t_{n-1}\sim c|m_{n-1}|/|a_{n1}|$ in $[1/\delta,\infty)$. So $B_c$ has exactly $n$ positive roots $t_0<t_1<\dots<t_{n-1}$, all simple, which is also the maximum allowed by Descartes' rule of signs, the coefficients of $B_c$ having $n$ sign changes, with $t_j\to\rho_j$ for $1\leq j\leq n-2$; when $n=2$ there are only $t_0$ and $t_1$.

For $1\leq i\leq n-1$, the sign of $B_c$ on $(t_{i-1},t_i)$ is $(-1)^i$, since $B_c(0)=a_{01}>0$ and the roots are simple. Let $\eta_i=(-1)^{i+1}$, and consider $F_i(x)=f_c(e^{x_1},\eta_ie^{x_2})=A(e^{x_1})+\eta_iB_c(e^{x_1})e^{x_2}+C(e^{x_1})e^{2x_2}$. On the vertical lines $x_1=\log t_{i-1}$ and $x_1=\log t_i$ the middle term vanishes, and $F_i=A+Ce^{2x_2}>0$. On the compact interval $[t_{i-1},t_i]$ the functions $A$ and $C$ are positive and $B_c$ is bounded, so there are $Y_-<Y_+$ with $F_i>0$ on the horizontal segments $x_2=Y_\pm$, $x_1\in[\log t_{i-1},\log t_i]$: it suffices that $Ce^{Y_+}>|B_c|$ and $A>|B_c|e^{Y_-}$ on the interval. So $F_i>0$ on the boundary of the box $Q_i=(\log t_{i-1},\log t_i)\times(Y_-,Y_+)$. Inside the box, at a point $s_i\in(t_{i-1},t_i)$ with $|B_c(s_i)|\geq\kappa_0c$ for a constant $\kappa_0>0$, which exists for $c$ large (take $s_i$ the midpoint of $(\rho_{i-1},\rho_i)$, or $\rho_1/2$ and $2\rho_{n-2}$ for the extreme boxes, or $s_1=1$ when $n=2$), we have $\eta_iB_c(s_i)=-|B_c(s_i)|$, and with $e^{x_2}=1$ the value $F_i=A(s_i)-|B_c(s_i)|+C(s_i)$ is negative for $c$ large. Hence the component of $\{F_i<0\}$ containing $(\log s_i,0)$ is contained in $Q_i$; it is a bounded component of $S_{\eta_i}$, and the $n-1$ components so obtained are distinct, the boxes being disjoint.

It remains to show that their boundaries contain no critical point of $F_i$, and we show more: for $c$ large, the real curve of $f_c$ has no singular point in the quadrants $\{z_1>0\}$. Write $f_c(s,y)=C(s)\bigl(y-h(s)\bigr)^2-D_c(s)/(4C(s))$, with $h=-B_c/(2C)$ and $D_c=B_c^2-4AC$. At a point with $f_c=\partial_yf_c=0$ and $s>0$ we have $y=h(s)$ and $D_c(s)=0$, and then $\partial_sf_c=-D_c'(s)/(4C(s))$; so a singular point over $s>0$ gives a multiple positive root of $D_c$. At a positive root of $D_c$ we have $|B_c|=2\sqrt{AC}$, and a multiple root requires moreover $2B_cB_c'=4(AC)'$, that is, with $u=\log s$,
$$\frac{d}{du}\log|B_c|=\frac12\,\frac{d}{du}\log(AC).$$
The right hand side lies in $[0,n]$, since $A$ and $C$ are polynomials of degree $n$ with positive coefficients, for which $sA'/A\in[0,n]$. We show that the left hand side is outside $[0,n]$, or is bounded away from the right hand side, at every positive root of $D_c$, for $c$ large. On $[\delta,1/\delta]$ a root of $D_c$ has $|B_c|\leq C_\delta$ while $|B_c|\geq c\,|s\mu(s)|/2$ away from the $\rho_j$, so the root is within $O(1/c)$ of some $\rho_j$, where $|sB_c'|\geq c\rho_j|\mu(\rho_j)+\rho_j\mu'(\rho_j)|/2=c\rho_j^2|\mu'(\rho_j)|/2$; the left hand side is then of absolute value at least $c\rho_j^2|\mu'(\rho_j)|/(4C_\delta)$, larger than $n$ for $c$ large. On $(0,\delta]$, a root of $D_c$ has $|B_c|\leq2\sqrt{A C}\leq3\sqrt{a_{00}a_{02}}$, which forces $s\leq K/c$; with $s=\sigma/c$ and $\sigma$ bounded, $B_c=a_{01}+m_1\sigma+O(1/c)$, $sB_c'=m_1\sigma+O(1/c)$, $AC=a_{00}a_{02}+O(1/c)$ and $(AC)'s/(AC)=O(1/c)$. The roots of $D_c$ are near the two values of $\sigma$ with $a_{01}+m_1\sigma=\pm2\sqrt{a_{00}a_{02}}$, where the left hand side tends to $m_1\sigma/(a_{01}+m_1\sigma)=(\pm2\sqrt{a_{00}a_{02}}-a_{01})/(\pm2\sqrt{a_{00}a_{02}})$, which is not $0$ because $a_{01}^2>4a_{00}a_{02}$, while the right hand side tends to $0$. On $[1/\delta,\infty)$, similarly, a root of $D_c$ has $s\geq c/K$, and with $s=c\tau$, $B_c=s^n\bigl(a_{n1}+m_{n-1}/\tau+O(1/c)\bigr)$, $AC=s^{2n}\bigl(a_{n0}a_{n2}+O(1/c)\bigr)$; the left hand side tends to $n-1+a_{n1}/(a_{n1}+m_{n-1}/\tau)=n-1+a_{n1}/(\pm2\sqrt{a_{n0}a_{n2}})$ at the roots, and the right hand side to $n$; they differ because $a_{n1}^2>4a_{n0}a_{n2}$. So, for $c$ large, $D_c$ has only simple positive roots, and the real curve of $f_c$ is non singular in $\{z_1>0\}$. In fact $D_c$, a polynomial of degree $2n$, has then exactly $2n$ simple positive roots, two near $0$, two near each $\rho_j$ and two near $\infty$, which are the projections of the folds of the $n-1$ ovals and of $C$; for the example with $n=4$ of the supplementary material \cite{Sup}, a direct computation gives $8$ simple positive roots for $c=10^3,10^4,10^5$ and only $6$ for $c=100$, so that $c_0>100$ there.

So the hypothesis of Theorem \ref{cn:thm:width2pencil} holds for $c\geq c_0$, and $f_c$ is a non singular Harnack polynomial.
\end{proof}

The boxes $Q_i$ have a tropical meaning. As $c\to\infty$, the subdivision of $\Delta_n$ dual to the tropical limit of the amoeba of $f_c$ is obtained by lifting the interior lattice points to the common height $\log c$ and the boundary points to height $0$, and taking the upper convex hull: its cells are the two triangles $\conv\{(0,0),(0,2),(1,1)\}$ and $\conv\{(n,0),(n,2),(n-1,1)\}$ over the vertical edges, and the two trapezoids $\conv\{(0,0),(n,0),(n-1,1),(1,1)\}$ and $\conv\{(0,2),(n,2),(n-1,1),(1,1)\}$, of lattice width one, joined along the middle segment $[\alpha_1,\alpha_{n-1}]$. The truncation of $f_c$ to the lower trapezoid is $A(z_1)+c\,z_1\mu(z_1)z_2$, whose two rows have real roots of opposite signs, so it is a Harnack polynomial by Theorem \ref{thm:width1}, and similarly for the upper trapezoid; the $n-2$ positive roots of $\mu$ are invisible in the subdivision but are seen by the truncations, and they produce the walls $x_1=\log t_j$ between the boxes, on which the middle row vanishes and $f_c=A+Cz_2^2$ is positive in the quadrants $\{z_1>0\}$. These walls replace, in the gluing, the windows and the vertex regions of Proposition \ref{cn:prop:large}, and the remaining work, the cyclic order, is done once for all by Theorem \ref{cn:thm:width2pencil}.

\section{Where the analogy stops}\label{cn:sec:stops}

Descartes' rule is an inequality valid for every real polynomial, while Theorem \ref{thm:main} is only the counterpart of its equality case. None of the multivariate results of Descartes type recalled in the introduction \cite{IR,LW,BD,FT} contains Theorem \ref{thm:main}, which concerns the topology of the whole real locus in all quadrants and its position with respect to the toric boundary, not only the positive orthant.

The contrapositive of Theorem \ref{thm:main} has the flavour of a Descartes rule: if a real polynomial with two dimensional Newton polygon has a vanishing coefficient at a lattice point of $\Delta$, or a lattice parallelogram of area one on which the product of the signs is $+1$, then its real locus is not a Harnack curve, that is, it has fewer than $g+1$ components, or it is not in maximal position with respect to the axes; in one variable, a vanishing coefficient or two consecutive coefficients of the same sign forbid $d$ positive roots. A quantitative version would bound a measure of the defect of the real curve with respect to the Harnack topology by a measure of the defect of the sign pattern with respect to the parallelogram rule. We formulate this as a question, since we do not know a precise statement which is true.

\begin{question}\label{cn:question:quant}
Let $f$ be a real polynomial with two dimensional Newton polygon $\Delta$. Is there a function of the support and of the signs of the coefficients of $f$, equal to $g$ when the support is full and the parallelogram rule holds, which bounds from above the number of ovals of $\mathbb{R}V$ in maximal position, for instance the number of ovals whose images under $\Log$ bound holes of the amoeba?
\end{question}

The number of holes of the amoeba of any curve is at most the number of interior lattice points of $\Delta$, by the theorem of Forsberg, Passare and Tsikh that distinct components of the complement have distinct orders \cite{FPT}. This bound does not see the signs, and the signs alone do not determine the number of holes: for the circuit of Theorem \ref{thm:circuit}, all the polynomials $f_c$ with $c<0$ have the same signs, while the amoeba has a hole of order $(0,0)$ for $c<-3$ and none for $-3\leq c<0$, by the description of these amoebas by Theobald and de Wolff \cite{TdW}, the existence of the hole for $c<-3$ following also from Theorem \ref{thm:circuit} and Mikhalkin's description of Harnack amoebas \cite{Mik}; so a bound of the kind asked can only be an inequality, attained under additional conditions such as those of Sections \ref{cn:sec:g1} and \ref{cn:sec:two}. In one variable the analogous quantity, the number of positive roots, is bounded by the number of sign changes, and the equality case is Proposition \ref{cn:prop:equality}.

\section{Conclusion and open questions}\label{sec:conclusion}

The analogy between Harnack polynomials and real polynomials with roots of one sign is exact at the level of the statements, where full support and the sign pattern $(-1)^{\alpha_1\alpha_2}$ replace full support and alternation (Theorem \ref{thm:main}), at the level of the proofs, where each one variable proof has a two variable counterpart (Section \ref{sec:analogy}), and at the level of parametrizations, where perfect matchings replace subsets (Theorem \ref{cn:thm:param}). At the level of coefficient arrays it is exact for polygons of lattice width one (Theorem \ref{thm:width1}), it requires one additional inequality of discriminant type for polygons with one interior lattice point (Theorem \ref{cn:thm:charg1}), and it requires coupled inequalities beyond, which we determined for the polygons of lattice width two (Theorem \ref{cn:thm:width2pencil}).

Several questions remain open. The line conjecture, Conjecture \ref{conj:lines}, asserts that all the line polynomials of a Harnack polynomial have only real roots; it is proved here in every direction of lattice width at most four (Theorem \ref{thm:width4all}), and by Remark \ref{thm:conditional} it reduces in general to a sign change property of the line polynomials along the gaps, which holds on all the Harnack curves we computed. The two dimensional Rolle principle, Conjecture \ref{conj:rolle}, is proved for the faces orthogonal to a direction of lattice width two, or of lattice width three with unimodular height when the two intermediate lines contain at least three lattice points, and is supported by the experiments of the supplementary material \cite{Sup} in lattice width four; in one variable it is Rolle's theorem. The determination of the signs of all the coefficients by the isotopy type of the real curve and the sign of one coefficient is proved when the primitive edge vectors of $\Delta$ span $\mathbb{Z}^2$ modulo two (Theorem \ref{thm:main}) and in lattice width two (Theorem \ref{thm:middlesign} and Remark \ref{rem:middlesignother}), and is open in the remaining cases; the example of Remark \ref{rem:middlesignother} and Theorem \ref{thm:readsigns} suggest that the quadrants containing the ovals carry the missing information. A proof of the support statement independent of dimer models, for instance by the geometry of the coamoeba, is known in lattice width at most three, and in lattice width four except for curves with isolated double points whose Newton polygon has a side edge of height increment two and lattice length two carrying a double root (Theorems \ref{thm:steep} and \ref{thm:width4all}, Remark \ref{rem:width4dimers}); beyond lattice width four it is open. For curves with isolated double points these dimer-free results are, apart from the triangles $d\Sigma$, the only proof of the support statement that we have: the support statement for such curves is open in lattice width at least five and in the exceptional configuration of lattice width four, and it would follow from a realization of these curves by dimer models with positive weights for arbitrary polygons. A quantitative form of Theorem \ref{thm:main}, in the spirit of Descartes' inequality, is asked in Question \ref{cn:question:quant}. Finally, the coupled inequalities of Section \ref{cn:sec:two} are explicit only in lattice width two; for polygons of lattice width three and more, where the holes are not ordered along one line, a description of the Harnack polynomials with given boundary rows by inequalities on the interior coefficients is open.

\end{document}